\RequirePackage{iftex}
\ifpdf
  \documentclass[10pt,a4paper]{article}
\else
  \ifXeTeX
    \documentclass[10pt,a4paper]{article}
  \else
    \documentclass[dvipdfmx,10pt,a4paper]{article}
  \fi
\fi

\usepackage[T1]{fontenc}
\usepackage{lmodern}
\usepackage{amsmath,amssymb,amsfonts,amsthm,mathtools}
\usepackage{xcolor}
\usepackage{mathrsfs}
\usepackage{enumitem}
\usepackage{needspace}
\usepackage{geometry}
\usepackage{microtype}
\usepackage{booktabs}
\usepackage{graphicx}
\usepackage{url}
\usepackage[hidelinks]{hyperref}
\newtheorem{theorem}{Theorem}[section]
\newtheorem{lemma}[theorem]{Lemma}
\newtheorem{corollary}[theorem]{Corollary}
\theoremstyle{definition}
\newtheorem{definition}[theorem]{Definition}
\newtheorem{assumption}[theorem]{Assumption}
\newtheorem{example}[theorem]{Example}
\theoremstyle{remark}
\newtheorem{remark}[theorem]{Remark}

\newcommand{\R}{\mathbb{R}}

\newcommand{\E}{E}
\newcommand{\PP}{P}
\newcommand{\F}{\mathcal{F}}
\newcommand{\T}{\mathcal{T}}
\newcommand{\Sset}{\mathcal{S}}
\newcommand{\Cset}{\mathcal{C}}
\newcommand{\Lcal}{\mathcal{L}}
\newcommand{\1}{\mathbf{1}}
\newcommand{\esssup}{\operatorname*{ess\,sup}}
\newcommand{\dd}{\,\mathrm{d}}
\newcommand{\e}{\mathrm{e}}
\newcommand{\Ps}{\mathcal{P}}
\title{Multiple Stopping Problems for One-Dimensional It\^o Diffusions}
\author{Katsunori Ano\thanks{Department of Human-centered Data Science, Bunkyo Gakuin University. \texttt{k-ano@bgu.ac.jp}}}
\date{December 26, 2026}
\begin{document}
\maketitle

\begin{abstract}
We study finite-horizon multiple stopping for one-dimensional
    time-homogeneous It\^o diffusions with a nonnegative, nonincreasing,
    globally Lipschitz reward function $g$, at most $m$ stopping rights,
    a deterministic refractory period $\delta>0$, and optional exercise
    of the rights.
We show that, under an additional sign single-crossing condition
    at each exercise level, the stopping sets are lower intervals.
When both the stopping and continuation sets are nonempty, they
    are separated by a unique optimal stopping boundary for each
    number of remaining rights, and these boundaries are ordered
    by the number of remaining rights. 
An optimal sequence of stopping times is obtained recursively
    by exercising upon first entry at or below the boundary
    corresponding to the number of remaining rights and
    repeating this rule after each refractory period,
    with exercise at maturity if no earlier boundary entry occurs.
Under the respective regularity and boundary-trace hypotheses,
    we also establish smooth fit, a stripwise quasi-variational
    inequality and free-boundary formulation, a verification theorem,
    and an early-stopping-premium representation with deadline atoms.
\end{abstract}




\section{Introduction}
Optimal stopping asks when a stochastic system should be stopped to maximize an expected reward; 
        basic references include Chow, Robbins and Siegmund~\cite{ChowRobbinsSiegmund} 
        and Peskir and Shiryaev~\cite{PeskirShiryaev}.  
Multiple stopping replaces the single decision by finitely many stopping opportunities.  
In continuous time, a positive waiting constraint between consecutive stops is usually 
        called a \emph{refraction period}; throughout this paper we use the term \emph{refractory period} 
        and denote its deterministic length by $\delta>0$.

The recursive reduction of multiple stopping to ordinary stopping problems is classical 
	and is not claimed as new here. 
It appears already in the discrete-time work of Haggstrom~\cite{Haggstrom}.  
Carmona and Touzi~\cite{CarmonaTouzi} developed a general Snell-envelope formulation 
	motivated by swing options, 
        while Kobylanski, Quenez and Rouy-Mironescu~\cite{Kobylanski} treated 
        general multiple-stopping reward families 
        and their reduction to one-stopping problems.  
For one-dimensional diffusions, recursive solution methods were developed by 
        Carmona and Dayanik~\cite{CarmonaDayanik} and Stockbridge and Zhu~\cite{StockbridgeZhu}.  
Bender~\cite{Bender2011} studied finite-horizon multiple-exercise options 
        with a deterministic refraction period and allowed right-hand discontinuities of the value process.  
Random refraction times have also been considered; 
        see, for example, Christensen, Irle and J\"urgens~\cite{ChristensenIrleJurgens}.  
Sofronov and Szajowski~\cite{SofronovSzajowski} provide a recent broad account of 
	multiple-stopping problems,  principally in discrete time.

We focus on a finite-horizon, time-homogeneous one-dimensional It\^o diffusion 
        with a nonnegative, nonincreasing, globally Lipschitz Markovian reward $g$, 
        at most $m$ stopping rights, and a deterministic refractory period.  
The effective number of rights changes at the feasibility deadlines
	$d_j=T-j\delta\ge0$. 
With at least $j+1$ rights available, stopping at $d_j$ permits $j$ further stops, 
	whereas delaying the first stop leaves at most $j$ in total. 
The value can therefore jump to the right \cite{Bender2011}. 
A max-type transmission condition links adjacent time strips.

Let $V^{[m]}$ be the value with $m$ rights and $\Psi_\delta^{[m-1]}$
	the discounted expected value of the remaining rights after the refractory period.
The marginal-right value $f_\delta^{[m]}=V^{[m]}-\Psi_\delta^{[m-1]}$
	equals $g$ precisely at contact with the recursive reward.
Theorem~\ref{thm:optimal-hitting} proves that first contact is optimal,
	including at deadlines. 
Repeating the rule after each feasible wait of
	length $\delta$ gives an optimal sequence (Corollary~\ref{cor:optimal-sequence}).
A boundary representation requires more. Under sign single crossing
	(Assumption~\ref{ass:SC}), positivity of $f_\delta^{[k]}(t,x)-g(x)$
	persists as $x$ increases. 
The stopping set is then a lower interval,
	with a unique boundary when both regions are nonempty
	(Theorem~\ref{thm:threshold}). 
At a deadline the transmission condition
	determines the contact set, which may differ from its right limit.
Theorem~\ref{prop:slope-SC} gives a local slope criterion for single crossing.
A common lower bound on the slopes of $f_\delta^{[k]}$ and $g$ alone
	does not order their increments. For put-type rewards, the affine part of
	the payoff permits this comparison using Theorem~\ref{thm:berm-slope-transfer},
	provided further contact above the kink is excluded
	(Theorem~\ref{thm:optimal-threshold-put}).
Contract terms also affect the geometry. 
De Angelis and Kitapbayev~\cite{DeAngelisKitapbayev}
	study a swing put under geometric Brownian motion
	in which all exercise rights must be exercised by maturity.
They establish two exercise boundaries for each
	exercise right except the last.
In contrast, our formulation allows unused rights
	to expire, and the corresponding American put
	has a single lower exercise boundary at each exercise level.
The optional-right put studied in~\cite{AnoPut}
	has a single lower exercise boundary.
That study extends the geometric random walk framework
	of~\cite{AnoGRW} to continuous time under the
	Black--Scholes model.
Inspired by~\cite{AnoPut}, the present article
	develops a more general framework for multiple stopping
	problems involving one-dimensional It\^o diffusions.
It builds on Chapter~2 of the Japanese lecture notes
	\cite{AnoJapanese}, providing new proofs and explicit
	sufficient conditions for one-sided stopping regions
	and stripwise boundary regularity.

The deadline-aligned Bermudan approximation in Section~\ref{sec:bermudan}
	establishes the equivalence of the direct and recursive formulations
	and the marginal-right supermartingale property.
Sections~\ref{sec:geometry}--\ref{sec:hitting} treat stopping geometry and optimality.
Sections~\ref{sec:finite-regularity}--\ref{sec:qvi} give the regularity,
verification and premium results applied in Section~\ref{sec:GBM-example}.
Section~\ref{sec:discussion} summarizes the assumptions for each result.

\section{Model and multiple-stopping framework}\label{sec:model}
\subsection{It\^o diffusion and one-stopping preliminaries}
Let $(\Omega,\F,\mathbb{F},\PP)$ be a filtered probability space on which 
        $B$ is a one-dimensional Brownian motion, and let $\mathbb{F}=(\F_t)_{t\ge0}$ 
        be the usual augmentation of the natural filtration generated by $B$.  
We consider the time-homogeneous It\^o diffusion
        \begin{align}\label{eq:sde}
                    \dd X_s=\mu(X_s)\dd s+\sigma(X_s)\dd B_s, \qquad X_t=x\in I,
        \end{align}
        where $I\subseteq\R$ is an interval and $\mu,\sigma:\R\to\R$ are Borel functions.  
We write $X^{t,x}$ when the initial state must be emphasized.
\begin{assumption}[Basic diffusion and reward assumptions]\label{ass:basic}
There is a constant $L>0$ such that, for all $x,y\in\R$,
        \begin{align*}
                    |\mu(x)-\mu(y)|+|\sigma(x)-\sigma(y)|&\le L|x-y|,\\
                    |\mu(x)|+|\sigma(x)|&\le L(1+|x|).
        \end{align*}
For every initial state $x\in I$, the solution of \eqref{eq:sde} remains in $I$ up to time $T$ almost surely. 
 (One may simply take $I=\R$; the invariance assumption is included only 
         to allow common diffusion state spaces such as $(0,\infty)$.)

The reward $g:I\to[0,\infty)$ is continuous and has polynomial growth: for some $C>0$ and $p\ge0$,
        \begin{align*}
                    0\le g(x)\le C(1+|x|^p).
        \end{align*}
The horizon $T<\infty$ and discount rate $r>0$ are fixed.
\end{assumption}
Under Assumption~\ref{ass:basic}, \eqref{eq:sde} has a unique nonexplosive strong solution, 
        the solution is a strong Markov process, and for every $q\ge2$ and $H<\infty$ 
        there is $C_{q,H}<\infty$ such that
        \begin{align}\label{eq:moment}
                    \E_{t,x}\!\left[\sup_{t\le s\le t+H}|X_s|^q\right] \le C_{q,H}(1+|x|^q).
        \end{align}
The infinitesimal generator is
        \begin{align*}
                    \Lcal\phi(x)=\mu(x)\phi'(x)+\frac12\sigma^2(x)\phi''(x).
        \end{align*}
For later use, define the discounted transition semigroup
        \begin{align}\label{eq:semigroup}
                    (\Ps_h\phi)(x):=\E_x\!\left[\e^{-rh}\phi(X_h)\right],\qquad h\ge0.
        \end{align}
For $t\le T$, let $\T^t_{[0,T-t]}$ denote the stopping times of the shifted filtration 
        $(\F_{t+s})_{s\ge0}$ with values in $[0,T-t]$.  The one-stop value is
        \begin{align}\label{eq:one-stop}
                    V^{[1]}(t,x) :=\sup_{\tau\in\T^t_{[0,T-t]}}
                              \E_{t,x}\!\left[\e^{-r\tau}g(X_{t+\tau})\right].
        \end{align}

\begin{theorem}\label{prop:snell}
Under Assumption~\ref{ass:basic}, let
        \begin{align*}
                    U^t_s:=\e^{-rs}g(X_{t+s}),\qquad 0\le s\le T-t,
        \end{align*}
        and let
        \begin{align*}
                    Z^t_s:=\esssup_{\tau\in\T^t_{[s,T-t]}}
                            \E\!\left[U^t_\tau\mid\F_{t+s}\right].
        \end{align*}
Then $Z^t$ is the smallest strong supermartingale dominating $U^t$, and
        \begin{align*}
                    Z^t_s=\e^{-rs}V^{[1]}(t+s,X_{t+s})
        \end{align*}
        up to indistinguishability.  
If the reward process is continuous, the first contact time
        \begin{align*}
                    \tau^{[1]*}_t:=\inf\{s\in[0,T-t]:Z^t_s=U^t_s\}
        \end{align*}
        is the minimal optimal stopping time, and the stopped Snell envelope is a martingale.
\end{theorem}
\noindent These facts are standard; see \cite{ElKaroui,PeskirShiryaev}.

\begin{remark}[Restarting at a stopping time]\label{rem:restart}
Several arguments below restart the diffusion at a stopping time $\rho$ 
	(or at a deterministic time with a 	random state) and then evaluate a value function 
	at the random restart point.  
Since $X$ is a strong solution, $X_{t+\rho+\cdot}$ is a measurable functional of $X_{t+\rho}$ 
	and of $W:=B_{t+\rho+\cdot}-B_{t+\rho}$, 
	and $W$ is a Brownian motion independent of $\F_{t+\rho}$.  
For almost every history up to $t+\rho$, a stopping rule for $(\F_{t+\rho+s})_{s\ge0}$
	reduces, after fixing that history, to a stopping rule for the augmented filtration of $W$.
Indeed, one may take measurable versions of the stopping events at rational times,
	fix the past outside a common null set and use right continuity.
Thus the conditional expected discounted payoff of any admissible rule is bounded
	by the value at $(t+\rho,X_{t+\rho})$. Equality holds if the rule is selected
	by a Borel feedback map that is optimal at the restart point.
This \emph{freezing argument} uses the Borel measurability of the recursive values
	from Theorem~\ref{prop:recursive-wellposed}.
\end{remark}

For the spatial monotonicity and Lipschitz results we use the following order structure.
\begin{assumption}[Monotone Lipschitz reward]\label{ass:shape}
        The reward $g$ is nonincreasing and globally Lipschitz on $I$.
\end{assumption}

For the separate convexity statement we impose one additional condition.
\begin{assumption}[Convexity preservation]\label{ass:convexity}
The reward $g$ is convex, and for every $h>0$ and every convex function $\phi$ of polynomial growth,
        \begin{align*}
                    x\longmapsto \E_x[\phi(X_h)]
        \end{align*}
        is convex.
\end{assumption}
Convexity preservation holds for many linear diffusions, including geometric Brownian motion 
	and Ornstein--Uhlenbeck-type models.

\subsection{Multiple-stopping formulations}\label{sec:recursive}
Fix a deterministic refractory period $\delta>0$.  
The decision maker may stop at most $m$ times, 
        and two consecutive stops must be separated by at least $\delta$.
\begin{definition}[Admissible stopping sequence]\label{def:admissible}
For an initial time $t$, let $\T^{t,(m)}_\delta$ be the set of vectors $(\tau_1,\ldots,\tau_m)$ 
        with $\tau_i\in\T^t_{[0,T-t]}$, $i=1,\ldots,m$, such that
        \begin{align*}
                    0\le\tau_1\le\cdots\le\tau_m\le T-t, \qquad
                    \tau_{i+1}-\tau_i\ge\delta\ \text{ on }\{\tau_i+\delta\le T-t\},
                    \quad i=1,\ldots,m-1.
        \end{align*}
The feasibility events of the successive rights are
        \begin{align}\label{eq:feasibility-events}
                    A_1:=\Omega,\qquad A_i:=\bigcap_{k=1}^{i-1}\{\tau_k+\delta\le T-t\},\quad i=2,\ldots,m.
        \end{align}
The $i$th stop contributes to the payoff only on $A_i$.
Off $A_i$, the time $\tau_i$ must still satisfy the admissibility conditions.
\end{definition}
The direct $m$-right value is
        \begin{align}\label{eq:direct-value}
            V^{[m]}_{\mathrm{dir}}(t,x) :=\sup_{(\tau_1,\ldots,\tau_m)\in\T^{t,(m)}_\delta}
              \E_{t,x}\!\left[\sum_{i=1}^{m}\e^{-r\tau_i}g(X_{t+\tau_i})\1_{A_i}\right],
        \end{align}
        with $V^{[0]}_{\mathrm{dir}}\equiv0$.
Thus the number of stops that are counted is random, and rights that no longer fit before $T$ expire.  
This formulation has the same value as the one in which unused rights are assigned
	time $+\infty$ and earn zero. Indeed, capping such a sequence at $T-t$ adds at most
	one terminal payoff, which is nonnegative since $g\ge0$. 
Conversely, setting $\tau_i=+\infty$ off $A_i$ preserves the payoff in \eqref{eq:direct-value}
	and gives stopping times since $A_i\in\F_{t+\tau_i}$.
Thus a feasible stop at maturity earns the terminal payoff even if it replaces an unused right.
The restriction of the separation constraint to $\{\tau_i+\delta\le T-t\}$ is essential.  
If the separation were imposed without it, a rule with two stops would have to satisfy 
        $\tau_1\le T-t-\delta$ almost surely, and the resulting value would in general be strictly 
        smaller than the recursive value defined below.

The recursive formulation is built from the value that remains after one immediate exercise 
        and the compulsory waiting period.
\begin{definition}[Delayed residual-right value and recursive obstacle]\label{def:psi-obstacle}
Set $V^{[0]}\equiv0$.  For $k\ge1$, define
        \begin{align}\label{eq:Psi}
                    \Psi^{[k]}_\delta(t,x):=\1_{\{t+\delta\le T\}}
                      \E_{t,x}\!\left[\e^{-r\delta}V^{[k]}(t+\delta,X_{t+\delta})\right].
        \end{align}
For $m\ge1$, define the recursive stopping reward
        \begin{align*}
                    g^{[m]}_\delta(t,x):=g(x)+\Psi^{[m-1]}_\delta(t,x),
        \end{align*}
        and then define
        \begin{align}\label{eq:recursive-value}
                    V^{[m]}(t,x) :=\sup_{\tau\in\T^t_{[0,T-t]}}
                               \E_{t,x}\!\left[\e^{-r\tau} g^{[m]}_\delta(t+\tau,X_{t+\tau})\right].
        \end{align}
The associated \emph{marginal-right value} is
        \begin{align}\label{eq:marginal-right-value}
                    f_\delta^{[m]}(t,x):=V^{[m]}(t,x)-\Psi_\delta^{[m-1]}(t,x).
        \end{align}
\end{definition}
Thus the $m$-right problem is represented recursively as a one-stop problem 
        whose reward consists of the current payoff plus the optimally managed value 
        of the remaining $m-1$ rights after the refractory period.

\begin{theorem}\label{prop:recursive-wellposed}
Under Assumption~\ref{ass:basic}, for every finite $m$ the recursively defined obstacle 
        $g_\delta^{[m]}$ has a Borel version of polynomial growth, the reward process
        \begin{align*}
                    \left(\e^{-rs}g_\delta^{[m]}(t+s,X_{t+s})\right)_{0\le s\le T-t}
        \end{align*}
        is of class $(D)$, and $V^{[m]}$ is finite and admits a Borel Markovian version.  
The Snell-envelope dynamic-programming principle is therefore available at every level.  
In particular, for $0<h\le T-t$,
        \begin{align}\label{eq:DPP}
                V^{[m]}(t,x)&=\sup_{\tau\in\T^t_{[0,h]}}
                \E_{t,x}\!\Big[\e^{-r\tau}g^{[m]}_\delta(t+\tau,X_{t+\tau})\1_{\{\tau<h\}}
                +\e^{-rh}V^{[m]}(t+h,X_{t+h})\1_{\{\tau=h\}}\Big].
        \end{align}
Consequently,
        \begin{align}\label{eq:DPP-lower}
                    V^{[m]}(t,x)\ge\max\Big\{g^{[m]}_\delta(t,x),
                            \E_{t,x}[\e^{-rh}V^{[m]}(t+h,X_{t+h})]\Big\}.
        \end{align}
\end{theorem}
\begin{proof}
We argue by induction on $m$.  
At level $m=1$, continuity and polynomial growth of $g$, 
        together with the moment estimate \eqref{eq:moment}, imply
        \begin{align*}
                    \E_{t,x}\left[\sup_{0\le s\le T-t}\e^{-rs}g(X_{t+s})\right]<\infty.
        \end{align*}
Hence the one-stop reward is of class $(D)$, and the standard Markovian Snell-envelope construction 
        \cite{ElKaroui,PeskirShiryaev} gives a finite Borel value and the dynamic-programming principle.

Assume the assertions hold at level $m-1$.  
If $t+\delta\le T$, then
        \begin{align*}
                    \Psi_\delta^{[m-1]}(t,x) =\E_{t,x}\left[\e^{-r\delta}V^{[m-1]}(t+\delta,X_{t+\delta})\right].
        \end{align*}
The transition kernel of a Lipschitz diffusion is Borel in the initial state, 
        so the induction hypothesis gives a Borel version of $\Psi_\delta^{[m-1]}$.  
The moment estimate and the polynomial-growth bound for $V^{[m-1]}$ show that $\Psi_\delta^{[m-1]}$, 
        hence $g_\delta^{[m]}$, again has polynomial growth.  
When $t+\delta>T$, the delayed term is zero.  
Thus, for a sufficiently large exponent $q$, there is a constant $C_m$ such that
        \begin{align*}
                    0\le \e^{-rs}g_\delta^{[m]}(t+s,X_{t+s})\le C_m\left(1+\sup_{t\le u\le T}|X_u|^q\right),
                    \qquad 0\le s\le T-t,
        \end{align*}
        and the right-hand side is integrable by \eqref{eq:moment}.  
The level-$m$ reward is therefore of class $(D)$.  
Applying the same Snell-envelope construction once more yields a finite Markovian value $V^{[m]}$, 
        a Borel version of that value, and the deterministic-time DPP \eqref{eq:DPP}.  
The two choices $\tau=0$ and $\tau=h$ give \eqref{eq:DPP-lower}.  
This closes the induction.

Only measurability and the class-$(D)$ property of the reward are used here.  
The reward process may have downward right-hand jumps 
        at the feasibility deadlines (Subsection~\ref{sec:deadlines}); 
        this affects neither the existence of the Snell envelope nor \eqref{eq:DPP}.  
Upper semicontinuity of the reward along paths, 
        which holds under Assumption~\ref{ass:shape} by Theorem~\ref{thm:basic-properties}, 
        is needed only in Section~\ref{sec:hitting}, where optimal times are constructed strip by strip.
\end{proof}
\begin{theorem}\label{prop:direct-upper}
Under Assumption~\ref{ass:basic}, for every finite $m$,
        \begin{align}\label{eq:direct-upper}
                    V^{[m]}_{\mathrm{dir}}(t,x)\le V^{[m]}(t,x).
        \end{align}
\end{theorem}
\begin{proof}
The proof is by induction on $m$.  
For $m=1$ the two definitions agree.  
Assume the assertion at level $m-1$, fix an admissible direct sequence $(\tau_1,\ldots,\tau_m)$, and put
        \begin{align*}
                    \vartheta:=\tau_1+\delta.
        \end{align*}
On $A_2=\{\vartheta\le T-t\}$, the shifted later stopping times $(\tau_2-\vartheta,\ldots,\tau_m-\vartheta)$ 
        form an admissible rule for the $(m-1)$-right problem started from $(t+\vartheta,X_{t+\vartheta})$, 
        and on $A_2$ its feasibility events are $A_2,\ldots,A_m$.  
Off $A_2$ one has $\1_{A_i}=0$ for every $i\ge2$, so no later stop is counted.  
On $A_2$, the conditional expected remaining payoff given $\F_{t+\vartheta}$ is bounded by
\begin{align*}
   \e^{-r\vartheta} V^{[m-1]}(t+\vartheta,X_{t+\vartheta}).
\end{align*}
Off $A_2$ the bound is zero. Indeed, by Remark~\ref{rem:restart}, for almost every
	history on $A_2$ the shifted rule is admissible at the fixed restart point.
The induction hypothesis then bounds its expected payoff by the Borel recursive value,
	without requiring measurability of $V^{[m-1]}_{\mathrm{dir}}$.
Conditioning one step earlier, at $\F_{t+\tau_1}$, and using the strong Markov property 
        over the deterministic lag $\delta$, we obtain
        \begin{align*}
                    \E_{t,x}\!\left[\sum_{i=1}^{m}\e^{-r\tau_i}g(X_{t+\tau_i})\1_{A_i}\right]
                    &\le \E_{t,x}\!\left[\e^{-r\tau_1} \left(g(X_{t+\tau_1})+
                            \Psi^{[m-1]}_\delta(t+\tau_1,X_{t+\tau_1})\right)\right]\\
                    &= \E_{t,x}\!\left[\e^{-r\tau_1}g^{[m]}_\delta(t+\tau_1,X_{t+\tau_1})\right]\\
                    &\le V^{[m]}(t,x).
        \end{align*}
Taking the supremum over direct rules proves \eqref{eq:direct-upper}.
\end{proof}

The reverse inequality requires turning an optimal or nearly optimal recursive first-stop rule 
        into a full admissible multiple-stop sequence.  
One can do this by measurable selection.  
In this paper we instead use the deadline-aligned Bermudan approximation of Section~\ref{sec:bermudan}.  
This has two advantages: it gives a constructive feedback policy and, at the same time, 
        produces the marginal-right inequalities needed later.

\subsection{Feasibility deadlines and value-function structure}\label{sec:deadlines}
Define
        \begin{align*}
                    d_j:=T-j\delta,\qquad j=0,1,2,\ldots,
        \end{align*}
        and
        \begin{align*}
                    q(t):=1+\left\lfloor\frac{T-t}{\delta}\right\rfloor,\qquad
                    q_m(t):=\min\{m,q(t)\}.
        \end{align*}
Thus $q_m(t)$ is the maximum number of stopping times that can still be fitted into $[t,T]$ 
        with separation $\delta$.
\begin{theorem}\label{prop:stagewise}
Under Assumption~\ref{ass:basic}, for every finite $m$,
        \begin{align}\label{eq:stagewise}
                    V^{[m]}(t,x)=V^{[q_m(t)]}(t,x).
        \end{align}
In particular, for $j\ge1$ in the first line and $d_j\in[0,T]$ in the second,
        \begin{align}\label{eq:stage-strip}
                   V^{[m]}(t,x)&=V^{[j]}(t,x),&&t\in(d_j,d_{j-1}]\cap[0,T],\quad m\ge j,\\
                    V^{[m]}(d_j,x)&=V^{[j+1]}(d_j,x),&&m\ge j+1. \notag
        \end{align}
\end{theorem}
\begin{proof}
We prove the strip and deadline identities directly from the recursive formulation, 
        without using the later direct--recursive equivalence theorem.  
The proof is by induction on the nominal number of rights $m$.
For $m=1$ there is nothing to prove.  
Assume the stated identities are valid at every level up to $m-1$.

\medskip
\noindent\emph{Step 1: equality of the recursive stopping rewards on an open strip.}
Fix $1\le i\le m-1$ and let
        $u\in(d_i,d_{i-1}].$
If $i=1$, then $u+\delta>T$, so the delayed term vanishes and
        \begin{align*}
                    g_\delta^{[m]}(u,\cdot)=g=g_\delta^{[1]}(u,\cdot).
        \end{align*}
If $i\ge2$, then
        $u+\delta\in(d_{i-1},d_{i-2}].$
The induction hypothesis, applied at level $m-1$, gives
        \begin{align*}
                    V^{[m-1]}(u+\delta,\cdot)=V^{[i-1]}(u+\delta,\cdot).
        \end{align*}
Therefore
        \begin{align*}
                    g_\delta^{[m]}(u,\cdot) =g_\delta^{[i]}(u,\cdot), \qquad u\in(d_i,d_{i-1}].
        \end{align*}
The same argument shows more generally that, on this strip,
        \begin{align*}
                    g_\delta^{[\ell]}(u,\cdot)=g_\delta^{[i]}(u,\cdot) \qquad\text{for every }\ell\ge i.
        \end{align*}

\medskip
\noindent\emph{Step 2: equality of the recursive stopping rewards at a deadline.}
Let $1\le i\le m-1$ and put $u=d_i$.  
Then $u+\delta=d_{i-1}$.  
Since
        $q_{m-1}(d_{i-1})=i,$
        the induction hypothesis gives
        \begin{align*}
                    V^{[m-1]}(d_{i-1},\cdot)=V^{[i]}(d_{i-1},\cdot).
        \end{align*}
Hence
        \begin{align*}
                    g_\delta^{[m]}(d_i,\cdot)=g_\delta^{[i+1]}(d_i,\cdot).
        \end{align*}
Likewise, if $\ell\ge i+1$, then
        \begin{align*}
                    g_\delta^{[\ell]}(d_i,\cdot)=g_\delta^{[i+1]}(d_i,\cdot).
        \end{align*}

\medskip
\noindent\emph{Step 3: value identity on an open strip.}
Fix $j\ge1$, $t\in(d_j,d_{j-1}]\cap[0,T]$ and $m\ge j$; here $d_j<0$ is allowed.  
For every future calendar time $u\in[t,T]$, 
        Steps 1--2 show that the recursive stopping rewards at levels $m$ and $j$ coincide:
        \begin{align*}
                    g_\delta^{[m]}(u,\cdot)=g_\delta^{[j]}(u,\cdot).
        \end{align*}
Indeed, $u$ lies either in a strip with effective index $i\le j$ or at one of the intervening deadlines, 
        and the corresponding identity is exactly Step 1 or Step 2.  
The two one-stop problems in \eqref{eq:recursive-value} therefore have the same reward process 
        and the same remaining horizon.  
Consequently,
        \begin{align*}
                    V^{[m]}(t,x)=V^{[j]}(t,x),
        \end{align*}
        which is the first identity in \eqref{eq:stage-strip}.

\medskip
\noindent\emph{Step 4: value identity at a deadline.}
Now let $t=d_j$ and $m\ge j+1$.  
Step 2 gives equality of the level-$m$ and level-$(j+1)$ stopping rewards at $t=d_j$, 
        and Steps 1--2 give the same equality at every later calendar time $u>d_j$.  
Thus the two recursive one-stop problems started at $d_j$ have identical rewards throughout $[d_j,T]$, and
        \begin{align*}
                    V^{[m]}(d_j,x)=V^{[j+1]}(d_j,x).
        \end{align*}
This is the second identity in \eqref{eq:stage-strip}.  
The compact formula \eqref{eq:stagewise} is precisely the combination of the strip and deadline identities.  
The induction is complete.
\end{proof}

The following regularity estimates are independent of Bermudan convergence.
\begin{theorem}\label{thm:basic-properties}
Under Assumptions~\ref{ass:basic} and \ref{ass:shape}, 
        for each finite $m$ there are constants $A_m,L_m,H_m<\infty$ such that:
\begin{enumerate}[label=(\roman*)]
    \item $V^{[m]}\ge g_\delta^{[m]}\ge g\ge0$;
    \item for every $t$, the functions $x\mapsto V^{[m]}(t,x)$ and
                    $x\mapsto g_\delta^{[m]}(t,x)$ are nonincreasing;
    \item for every $x$, both $t\mapsto V^{[m]}(t,x)$ and $t\mapsto g_\delta^{[m]}(t,x)$ 
                    are nonincreasing (the latter may have downward right-hand jumps at feasibility deadlines);
    \item $V^{[m]}(t,x)\ge V^{[m-1]}(t,x)$ for every $(t,x)$, with $V^{[0]}\equiv0$;
    \item the global growth and spatial-Lipschitz estimates
                    \begin{align}
                0\le V^{[m]}(t,x)+g_\delta^{[m]}(t,x)&\le A_m(1+|x|), \notag\\
                        |V^{[m]}(t,x)-V^{[m]}(t,y)|+|g_\delta^{[m]}(t,x)-g_\delta^{[m]}(t,y)|
                        &\le L_m|x-y|\label{eq:basic-lipschitz}
                    \end{align}
                    hold for all $t\in[0,T]$ and $x,y\in I$;
    \item on the main strip $[0,d_{m-1}]$ and on every later strip $(d_j,d_{j-1}]$, 
                    restricted to nonempty portions of $[0,T]$,
                    \begin{align}\label{eq:basic-time-holder}
                                0\le V^{[m]}(s,x)-V^{[m]}(s',x)\le H_m(1+|x|)|s'-s|^{1/2}
                    \end{align}
                    whenever $s\le s'$ belong to the same right-closed strip; the obstacle satisfies 
                the analogous absolute-value estimate;
    \item consequently, $V^{[m]}$ is jointly continuous on each right-closed strip, 
                    is left-continuous at every deadline, and has the right limit
                    \begin{align}\label{eq:right-limit}
                        V^{[m]}(d_j+,x)=V^{[j]}(d_j,x),\qquad 1\le j\le m-1,\ d_j\in[0,T).
                    \end{align}
\end{enumerate}
\end{theorem}
\begin{proof}
We argue by induction on $m$.  
Throughout, the standard diffusion estimates following from Assumption~\ref{ass:basic} are used in the form
        \begin{align}
                    \E_x\!\left[\sup_{0\le u\le T}(1+|X_u|)\right]&\le C_T(1+|x|),\label{eq:basic-weight-moment}\\
                    \E\!\left[\sup_{0\le u\le T}|X_u^x-X_u^y|\right] &\le C_T|x-y|,\label{eq:basic-flow-stability}\\
                    \E_x\!\left[\sup_{0\le u\le h}|X_u-x|\right] &\le C_T(1+|x|)h^{1/2}.\label{eq:basic-small-increment}
        \end{align}
These follow from BDG and Gronwall.

For $m=1$, the obstacle is $g$.  
Since $g$ is nonnegative, nonincreasing, and globally Lipschitz, it has at most linear growth.  
The one-stop representation \eqref{eq:one-stop}, order preservation, 
        and the estimates above give obstacle domination, spatial monotonicity, linear growth, 
        and the spatial-Lipschitz bound.  
Time monotonicity follows because an earlier starting time has a longer admissible horizon 
        and the reward is time independent, while $V^{[1]}\ge V^{[0]}=0$ is immediate.  
The short-time DPP argument in Step 4 below, with the time-independent obstacle $g$, 
        proves the stripwise $1/2$-H\"older estimate; the spatial and temporal estimates then give joint continuity.  
Thus the base level is complete.

Assume now that the assertions hold through level $m-1$.

\medskip
\noindent\emph{Step 1: the obstacle.}
Whenever $t+\delta\le T$,
        \begin{align*}
                    \Psi_\delta^{[m-1]}(t,x)=\Ps_\delta\big(V^{[m-1]}(t+\delta,\cdot)\big)(x).
        \end{align*}
The induction hypothesis, positivity of the semigroup, order preservation, 
        \eqref{eq:basic-weight-moment}, and \eqref{eq:basic-flow-stability} 
        show that $\Psi_\delta^{[m-1]}$, and hence $g_\delta^{[m]}=g+\Psi_\delta^{[m-1]}$, 
        are nonnegative, nonincreasing in $x$, of linear growth, and globally Lipschitz in $x$, 
        with constants independent of $t$.  
When $t+\delta>T$, the delayed term is zero and the same conclusions are immediate.

If $s\le s'$ lie in the same right-closed deadline strip of the level-$m$ problem, 
        then either both delayed terms vanish or $s+\delta$ and $s'+\delta$ lie 
        in the same right-closed strip of the level-$(m-1)$ problem.  
The induction hypothesis therefore gives
        \begin{align*}
                |\Psi_\delta^{[m-1]}(s,x)-\Psi_\delta^{[m-1]}(s',x)|&\le
                \Ps_\delta\!\left(|V^{[m-1]}(s+\delta,\cdot)-V^{[m-1]}(s'+\delta,\cdot)|\right)(x)\\
                &\le C(1+|x|)|s'-s|^{1/2}.
        \end{align*}
This proves the stripwise $1/2$-H\"older estimate for $g_\delta^{[m]}$.  
The same induction hypothesis also gives global time monotonicity of the obstacle: 
        if $t<t'$, then positivity of $\Ps_\delta$ and the global time monotonicity of $V^{[m-1]}$ imply
        \begin{align*}
                    \Psi_\delta^{[m-1]}(t,x)\ge \Psi_\delta^{[m-1]}(t',x),
        \end{align*}
        with the inequality still valid when the indicator $\1_{\{t+\delta\le T\}}$ switches from one to zero.  
Hence $g_\delta^{[m]}(t,x)\ge g_\delta^{[m]}(t',x)$.

The induction hypothesis also gives
        \begin{align*}
                    V^{[m-1]}(u,y)\ge V^{[m-2]}(u,y)
        \end{align*}
        for every $(u,y)$.  
Positivity of the delayed semigroup therefore yields
        \begin{align*}
                    \Psi_\delta^{[m-1]}(t,x)\ge \Psi_\delta^{[m-2]}(t,x),\qquad
                            g_\delta^{[m]}(t,x)\ge g_\delta^{[m-1]}(t,x).
        \end{align*}
Taking suprema in the two recursive one-stop problems gives
        \begin{align*}
                   V^{[m]}(t,x)\ge V^{[m-1]}(t,x),
        \end{align*}
        which proves monotonicity in the number of remaining rights.

\medskip
\noindent\emph{Step 2: spatial monotonicity, growth, and Lipschitz continuity of the value.}
Immediate stopping gives
        \begin{align*}
                    V^{[m]}(t,x)\ge g_\delta^{[m]}(t,x),
        \end{align*}
        proving (i).  
If $x\le y$, couple the two diffusions with the same Brownian motion.  
Order preservation gives
        \begin{align*}
                    X_u^{t,x}\le X_u^{t,y}\qquad\text{for all }u\ge t
        \end{align*}
        almost surely.  
Since the obstacle is nonincreasing in the state, every common stopping time yields 
        a weakly larger expected reward from $x$ than from $y$.  
Taking suprema gives spatial monotonicity of $V^{[m]}$.

The linear-growth bound for the obstacle and \eqref{eq:basic-weight-moment} imply, uniformly over stopping times,
        \begin{align*}
                    \E_{t,x}\!\left[ \e^{-r\tau}g_\delta^{[m]}(t+\tau,X_{t+\tau})\right]\le C(1+|x|),
        \end{align*}
        and hence the same growth bound for $V^{[m]}$.  
Similarly, using the same stopping time under the synchronous coupling,
        \begin{align*}
                &\left|\E_{t,x}\!\left[\e^{-r\tau}g_\delta^{[m]}(t+\tau,X_{t+\tau})\right]
                -\E_{t,y}\!\left[\e^{-r\tau}g_\delta^{[m]}(t+\tau,X_{t+\tau})\right]\right|\\
                &\qquad\le L\E\!\left[\sup_{0\le u\le T}|X_u^x-X_u^y|\right]\\
                &\qquad \le C|x-y|.
        \end{align*}
Taking suprema over $\tau$ proves \eqref{eq:basic-lipschitz}.

\medskip
\noindent\emph{Step 3: time monotonicity.}
Let $t<t'$.  
By time homogeneity, write both problems on the same post-initial diffusion $X^x$.  
Every stopping time bounded by $T-t'$ is also admissible for the longer horizon $T-t$.  
By Step 1 the recursive obstacle is globally nonincreasing in calendar time, 
        including across the downward deadline jumps.  
Therefore every rule available from $t'$ can be used from $t$ with no smaller expected reward.  
Hence
        \begin{align*}
                    V^{[m]}(t,x)\ge V^{[m]}(t',x).
        \end{align*}

\medskip
\noindent\emph{Step 4: stripwise time modulus.}
Let $s<s'=s+h$ lie in the same right-closed strip.  
Time monotonicity gives the lower bound in \eqref{eq:basic-time-holder}.  
Apply the exact DPP \eqref{eq:DPP} on $[s,s+h]$.  
If $\tau<h$, then nonnegativity of the obstacle, obstacle domination at time $s+h$, 
        and the estimates from Step 1 give
        \begin{align*}
                &\e^{-r\tau}g_\delta^{[m]}(s+\tau,X_{s+\tau})-V^{[m]}(s+h,x)\\
                &\quad\le|g_\delta^{[m]}(s+\tau,X_{s+\tau})-g_\delta^{[m]}(s+h,X_{s+\tau})|
                +|g_\delta^{[m]}(s+h,X_{s+\tau})-g_\delta^{[m]}(s+h,x)|.
        \end{align*}
The first term is bounded by
        $
                    C(1+|X_{s+\tau}|)h^{1/2},
        $ 
        and the second by $L_m|X_{s+\tau}-x|$.  
If $\tau=h$, then
        \begin{align*}
                \e^{-rh}V^{[m]}(s+h,X_{s+h})-V^{[m]}(s+h,x)\le L_m|X_{s+h}-x|.
        \end{align*}
Taking expectations, using \eqref{eq:basic-weight-moment} and \eqref{eq:basic-small-increment}, 
        and then taking the supremum over $\tau\in\T^s_{[0,h]}$ yields
        \begin{align*}
                    0\le V^{[m]}(s,x)-V^{[m]}(s+h,x) \le C(1+|x|)h^{1/2}.
        \end{align*}
This is \eqref{eq:basic-time-holder}.

\medskip
\noindent\emph{Step 5: joint continuity and the deadline limits.}
The spatial Lipschitz bound and the stripwise time estimate imply joint continuity on every right-closed strip.  
In particular, approaching a deadline $d_j$ from the left within the strip ending at $d_j$ gives left continuity.

For the right limit, Theorem~\ref{prop:stagewise} gives
        \begin{align*}
                    V^{[m]}(s,x)=V^{[j]}(s,x),\qquad s\in(d_j,d_{j-1}].
        \end{align*}
For the lower level $j$, the time $d_j$ belongs to its main strip $[0,d_{j-1}]$ 
        (possibly as the left endpoint when $d_j=0$).  
Hence the already-proved stripwise continuity at level $j$ yields
        \begin{align*}
                    \lim_{s\downarrow d_j}V^{[m]}(s,x) = \lim_{s\downarrow d_j}V^{[j]}(s,x)
                    =V^{[j]}(d_j,x),
        \end{align*}
        which is \eqref{eq:right-limit}.  
The induction is complete.
\end{proof}

Theorems~\ref{prop:stagewise} and~\ref{thm:basic-properties} imply that 
	the recursive obstacle has the same stagewise reduction 
        as the value; this will be recorded again in Section~\ref{sec:hitting} 
        when the contact sets are introduced.

Define the left-minus-right deadline difference by
        \begin{align}\label{eq:deadline-jump}
                    \Delta^{[j+1]}(x):=V^{[j+1]}(d_j,x)-V^{[j]}(d_j,x).
        \end{align}
The nonnegativity uses only Theorem~\ref{thm:basic-properties}(iv), 
        which is proved there by induction and does not depend on the Bermudan convergence theorem.
\begin{theorem}[Max-type deadline transmission]\label{thm:deadline-transmission}
Assume the conclusions of Theorem~\ref{thm:basic-properties}. 
For $m\ge j+1$ and $d_j\in[0,T)$,
        \begin{align}\label{eq:deadline-max}
                    V^{[m]}(d_j,x) =\max\Big\{g^{[m]}_\delta(d_j,x),\ V^{[j]}(d_j,x)\Big\}.
        \end{align}
Consequently,
        \begin{align}\label{eq:deadline-delta-plus}
                    V^{[j+1]}(d_j,x)-V^{[j]}(d_j,x)=\Big(g^{[j+1]}_\delta(d_j,x)-V^{[j]}(d_j,x)\Big)^+\ge0.
        \end{align}
In particular, the jump $\Delta^{[j+1]}$ defined above is nonnegative.
\end{theorem}
\begin{proof}
By Theorem~\ref{prop:stagewise}, it is enough to consider $m=j+1$ and $d=d_j$.  
Immediate stopping gives
        \begin{align*}
                    V^{[j+1]}(d,x)\ge g_\delta^{[j+1]}(d,x),
        \end{align*}
        while Theorem~\ref{thm:basic-properties}(iv), 
        equivalently the option of not using the extra right, gives
        \begin{align*}
                    V^{[j+1]}(d,x)\ge V^{[j]}(d,x).
        \end{align*}
Hence the left-hand side of \eqref{eq:deadline-max} is at least the displayed maximum.

For the reverse inequality, let $\tau$ be an arbitrary first stopping time in the recursive level-$(j+1)$ problem 
        started from the deterministic state $(d,x)$, and put
        \begin{align*}
                    A:=\{\tau=0\}\in\F_d.
        \end{align*}
On $A$ the payoff is exactly $g_\delta^{[j+1]}(d,x)$.  
On $A^c$ one has $\tau>0$.  
The stagewise reward identities established in the proof of Theorem~\ref{prop:stagewise} imply
        \begin{align*}
                    g_\delta^{[j+1]}(d+u,\cdot)=g_\delta^{[j]}(d+u,\cdot),\qquad u>0.
        \end{align*}
Conditionally on the information available at time $d$, the future Brownian increments 
        are independent of the past and the current state is $x$.  
Therefore any possibly randomized post-$d$ stopping rule on $A^c$ has conditional expected reward bounded 
        by the Markov value $V^{[j]}(d,x)$.  
Equivalently,
        \begin{align*}
                \E_{d,x}\!\left[\e^{-r\tau}g_\delta^{[j+1]}(d+\tau,X_{d+\tau})\mid\F_d\right]
                \le\1_A g_\delta^{[j+1]}(d,x)+\1_{A^c}V^{[j]}(d,x).
        \end{align*}
Taking expectations gives
        \begin{align*}
                \E_{d,x}\!\left[\e^{-r\tau}g_\delta^{[j+1]}(d+\tau,X_{d+\tau})\right]
                \le\max\{g_\delta^{[j+1]}(d,x),V^{[j]}(d,x)\}.
        \end{align*}
Taking the supremum over $\tau$ proves \eqref{eq:deadline-max}.  
Subtracting $V^{[j]}(d_j,x)$ gives \eqref{eq:deadline-delta-plus}.
\end{proof}

\begin{remark}
The proof does not require the event $\{\tau=0\}$ to have probability zero or one.  
Initial randomization can only form a convex combination of the immediate-stop
        and positive-wait branches, and therefore cannot exceed their maximum.
\end{remark}

\section{Bermudan approximation}\label{sec:bermudan}
On a grid ending at $T$ with $h=\delta/N$, rounding up to the next node preserves
	the number of feasible rights. 
This allows us to pass both the stopping rules and the marginal-right inequalities to continuous time.
From this section through Section~\ref{sec:hitting}, Assumptions~\ref{ass:basic} and \ref{ass:shape}
	are in force, whether or not they are repeated in the individual statements.

Throughout this section put
        \begin{align*}
                    \omega(x):=1+|x|,\qquad x\in I.
        \end{align*}
\begin{lemma}\label{lem:berm-estimates}
Under Assumptions~\ref{ass:basic} and \ref{ass:shape}, 
        for each finite exercise level $k$ there are constants $A_k,L_k,H_k<\infty$, 
        depending only on $k,T,\delta$ and the model constants, such that:
        \begin{align}
                    0\le V^{[k]}(s,x)+g_\delta^{[k]}(s,x)&\le A_k\omega(x),\label{eq:linear-growth-k}\\
                   |V^{[k]}(s,x)-V^{[k]}(s,y)| +|g_\delta^{[k]}(s,x)-g_\delta^{[k]}(s,y)|
                              &\le L_k|x-y|,\label{eq:space-lip-k}
        \end{align}
        for $s\in[0,T]$ and $x,y\in I$.  
Moreover, if $s\le s'$ belong to the same right-closed deadline strip of the level-$k$ problem, then
        \begin{align*}
                    0\le V^{[k]}(s,x)-V^{[k]}(s',x)\le H_k\omega(x)|s'-s|^{1/2},
        \end{align*}
        and
        \begin{align}\label{eq:obstacle-time-holder-k}
                    |g_\delta^{[k]}(s,x)-g_\delta^{[k]}(s',x)| \le H_k\omega(x)|s'-s|^{1/2}.
        \end{align}
The constants may be enlarged so that the same linear-growth and spatial-Lipschitz bounds hold, 
        uniformly in the mesh, for the Bermudan quantities introduced below.

In addition, there is a constant $C_T<\infty$ such that, for every $x,y\in I$, every $0<h\le T$, 
        and every stopping time $\tau\le T$,
        \begin{align}
                    \E_x\!\left[\sup_{0\le u\le T}\omega(X_u)\right]
                              &\le C_T\omega(x),\label{eq:weight-moment}\\
                    \E\!\left[\sup_{0\le u\le T}|X_u^x-X_u^y|\right]
                              &\le C_T|x-y|,\label{eq:flow-stability}\\
                    \E_x\!\left[\sup_{0\le u\le h}|X_u-x|\right]
                              &\le C_T\omega(x)h^{1/2},\label{eq:small-increment}\\
                    \E\!\left[\sup_{0\le v\le h}|X_{\tau+v}-X_\tau|\,\middle|\,\F_\tau\right]
                              &\le C_T\omega(X_\tau)h^{1/2}\quad\text{a.s.},\label{eq:stopping-increment}
        \end{align}
        whenever the displayed times are within the finite horizon on which the diffusion is considered.
\end{lemma}
\begin{proof}
The continuous-time estimates \eqref{eq:linear-growth-k}--\eqref{eq:obstacle-time-holder-k}
        are precisely the quantitative conclusions of Theorem~\ref{thm:basic-properties}, 
        after enlarging the constants if necessary.

The diffusion estimates \eqref{eq:weight-moment}--\eqref{eq:small-increment} are standard consequences 
        of the global Lipschitz and linear-growth conditions.  
Writing the SDE in integral form, applying the Burkholder--Davis--Gundy inequality to the stochastic integral, 
        and then using Gronwall's inequality gives, for constants depending only on the model and $T$,
        \begin{align*}
                    \E_x\!\left[\sup_{0\le u\le T}(1+|X_u|)\right] &\le C_T(1+|x|),\\
                    \E\!\left[\sup_{0\le u\le T}|X_u^x-X_u^y|\right] &\le C_T|x-y|,\\
                    \E_x\!\left[\sup_{0\le u\le h}|X_u-x|\right] &\le C_T(1+|x|)h^{1/2}.
        \end{align*}
For \eqref{eq:stopping-increment}, apply the strong Markov property at $\tau$ 
        and use the last estimate conditionally with initial state $X_\tau$.

It remains only to record that the Bermudan values introduced below satisfy mesh-uniform growth 
        and spatial-Lipschitz bounds.  
This follows by induction on the exercise level and backward induction in the grid index.  
At maturity the value is $g$, which has linear growth and is globally Lipschitz.  
If the bounds hold at the lower exercise level and at the next time node, 
        positivity of the discounted semigroup gives the corresponding growth bound 
        for both the stopping and continuation branches.  
Likewise, synchronous coupling and the diffusion stability estimate over one time step give
        \begin{align*}
                    |\Ps_h\phi(x)-\Ps_h\phi(y)| \le L_\phi\,\E|X_h^x-X_h^y| \le L_\phi \e^{Ch}|x-y|
        \end{align*}
        for a Lipschitz function $\phi$.  
Iterating over at most $T/h$ one-step transitions produces at most the factor $\e^{CT}$, 
        not a constant that blows up with the number of grid points.  
The deterministic $\delta$-step delayed operator is handled in the same way.  
Thus the required Bermudan constants can be chosen independently of the aligned mesh $h$.
\end{proof}

Fix now an initial time $t$ such that
        \begin{align*}
                    \frac{T-t}{\delta}\in\mathbb{Q}.
        \end{align*}
Choose an increasing sequence of integers $N\to\infty$ such that
        $M:=N(T-t)/\delta$ is an integer (equivalently, take $N$ through multiples 
        of the denominator of $(T-t)/\delta$ in lowest terms), and set
        \begin{align}\label{eq:aligned-grid}
                    h:=\frac{\delta}{N},\qquad T-t=Mh.
        \end{align}
Then every relevant deadline is a grid point:
        \begin{align}\label{eq:deadline-grid-index}
                    d_j=T-j\delta=t+(M-jN)h.
        \end{align}
Write $t_n=t+nh$.  
The one-step operator is the \emph{exact} discounted diffusion semigroup $\Ps_h$ from \eqref{eq:semigroup}; 
        thus this is a Bermudan restriction of exercise times, not a binomial approximation of the state process.

Set $V_n^{[0],h}\equiv0$ and extend all grid values by zero for indices $n>M$.  
For $k=1,\ldots,m$ define
        \begin{align}
                    \Psi_n^{[k-1],h}&:=\Ps_\delta V_{n+N}^{[k-1],h}, \notag\\
                    g_n^{[k],h}&:=g+\Psi_n^{[k-1],h}, \notag\\
                    V_M^{[k],h}&:=g,\nonumber\\
                    V_n^{[k],h}&:=\max\Big\{g_n^{[k],h},\ \Ps_hV_{n+1}^{[k],h}\Big\},
                            \qquad n=M-1,\ldots,0.\label{eq:berm-recursion}
        \end{align}
When $n+N>M$, the zero extension makes $\Psi_n^{[k-1],h}=0$, 
        exactly as in the continuous definition \eqref{eq:Psi}.

Define the Bermudan marginal value and the one-step exercise premium by
        \begin{align*}
                    f_n^{[k],h}&:=V_n^{[k],h}-\Psi_n^{[k-1],h},\\
                    e_n^{[k],h}&:=V_n^{[k],h}-\Ps_hV_{n+1}^{[k],h}\ge0.
        \end{align*}
At maturity take $e_M^{[k],h}:=g$, for $n>M$ set $e_n^{[k],h}:=0$, 
        and set $e_n^{[0],h}\equiv0$.

\begin{remark}[Why the grid is aligned]\label{rem:alignment}
Equation \eqref{eq:deadline-grid-index} gives, for every integer $j\ge0$ and every grid index $n$,
        \begin{align}\label{eq:feasibility-equivalence-grid}
                    t_n+j\delta\le T  \quad\Longleftrightarrow\quad n+jN\le M.
        \end{align}
Thus the continuous feasibility condition and the discrete feasibility condition change at exactly the same nodes.  
This is the point that fails on an unaligned grid.
\end{remark}
\begin{lemma}\label{lem:corrected-recursion}
For every $k\ge1$ and every grid index $n$,
        \begin{align}\label{eq:correction}
                    c_n^{[k-1],h}&:=\Psi_n^{[k-1],h}-\Ps_h\Psi_{n+1}^{[k-1],h}
                                      =\Ps_\delta e_{n+N}^{[k-1],h}\ge0,
        \end{align}
        and
        \begin{align}\label{eq:corrected-f}
                    f_n^{[k],h}=\max\Big\{g,\ \Ps_h f_{n+1}^{[k],h}-c_n^{[k-1],h}\Big\}.
        \end{align}
Moreover,
        \begin{align}\label{eq:exercise-premium-positive-part}
                    e_n^{[k],h}=\Big(g-\Ps_h f_{n+1}^{[k],h}+c_n^{[k-1],h}\Big)^+, \qquad n<M.
        \end{align}
\end{lemma}
\begin{proof}
By the semigroup property and the zero extension,
        \begin{align*}
                    \Ps_h\Psi_{n+1}^{[k-1],h}&=\Ps_h\Ps_\delta V_{n+N+1}^{[k-1],h}
                              =\Ps_\delta\Ps_hV_{n+N+1}^{[k-1],h}.
        \end{align*}
Therefore
        \begin{align*}
                    c_n^{[k-1],h} &=\Ps_\delta\Big( V_{n+N}^{[k-1],h}-\Ps_hV_{n+N+1}^{[k-1],h}\Big)\\
                                    &=\Ps_\delta e_{n+N}^{[k-1],h}\ge0,
        \end{align*}
        where positivity follows from $e_{n+N}^{[k-1],h}\ge0$ and positivity of $\Ps_\delta$.

Subtract $\Psi_n^{[k-1],h}$ from both branches of \eqref{eq:berm-recursion}.  
The stopping branch becomes $g$.  
For the continuation branch, use
        \begin{align*}
                    V_{n+1}^{[k],h}=f_{n+1}^{[k],h}+\Psi_{n+1}^{[k-1],h}
        \end{align*}
        so that
        \begin{align*}
                    \Ps_hV_{n+1}^{[k],h}-\Psi_n^{[k-1],h}=\Ps_hf_{n+1}^{[k],h}-c_n^{[k-1],h}.
        \end{align*}
This proves \eqref{eq:corrected-f}.  
Finally,
        \begin{align*}
                    e_n^{[k],h}&=\max\{g_n^{[k],h},\Ps_hV_{n+1}^{[k],h}\}
                              -\Ps_hV_{n+1}^{[k],h}\\
                            &=\Big(g_n^{[k],h}-\Ps_hV_{n+1}^{[k],h}\Big)^+,
        \end{align*}
        and the expression inside the positive part is exactly
        $g-\Ps_hf_{n+1}^{[k],h}+c_n^{[k-1],h}$.
\end{proof}

The discrete recursion alone yields the following ordering.
\begin{lemma}\label{lem:premium-order}
For every $k\ge2$ and every grid index $n$,
        \begin{align}\label{eq:premium-order}
                    e_n^{[k],h}\ge e_n^{[k-1],h},\qquad f_n^{[k],h}\le f_n^{[k-1],h}.
        \end{align}
If
        \begin{align*}
                    D_n^{[k],h}:=V_n^{[k],h}-V_n^{[k-1],h},
        \end{align*}
        then
        \begin{align}\label{eq:D-discrete-super}
                    D_n^{[k],h}-\Ps_hD_{n+1}^{[k],h} =e_n^{[k],h}-e_n^{[k-1],h}\ge0.
        \end{align}
In particular, $D_n^{[k],h}\ge0$.
\end{lemma}
\begin{proof}
We use induction on the exercise level $k$.  
The induction at a fixed level is a backward induction in the grid index $n$.

\emph{Base level.}  Since $e_n^{[0],h}=0$ and $e_n^{[1],h}\ge0$ by definition,
        \begin{align*}
                    e_n^{[1],h}\ge e_n^{[0],h}
        \end{align*}
        for every $n$.

\emph{Induction step.}  Assume
        \begin{align*}
                    e_n^{[k-1],h}\ge e_n^{[k-2],h} \qquad\text{for every }n.
        \end{align*}
By \eqref{eq:correction} and positivity of $\Ps_\delta$,
        \begin{align}\label{eq:c-order}
                    c_n^{[k-1],h}=\Ps_\delta e_{n+N}^{[k-1],h} \ge
                    \Ps_\delta e_{n+N}^{[k-2],h} =c_n^{[k-2],h}.
        \end{align}
At maturity, the zero extension gives
        \begin{align*}
                    f_M^{[k],h}=f_M^{[k-1],h}=g.
        \end{align*}
Suppose, for some $n<M$, that
        \begin{align*}
                    f_{n+1}^{[k],h}\le f_{n+1}^{[k-1],h}.
        \end{align*}
Positivity of $\Ps_h$ and \eqref{eq:c-order} imply
        \begin{align*}
                    \Ps_hf_{n+1}^{[k],h}-c_n^{[k-1],h}\le \Ps_hf_{n+1}^{[k-1],h}-c_n^{[k-2],h}.
        \end{align*}
Taking the maximum with the common stopping branch $g$ and using \eqref{eq:corrected-f} yields
        \begin{align*}
                    f_n^{[k],h}\le f_n^{[k-1],h}.
        \end{align*}
Backward induction proves the second inequality in \eqref{eq:premium-order} for every $n$.

Now use \eqref{eq:exercise-premium-positive-part}.  
The just-proved inequality and \eqref{eq:c-order} give
        \begin{align*}
                    g-\Ps_hf_{n+1}^{[k],h}+c_n^{[k-1],h} \ge g-\Ps_hf_{n+1}^{[k-1],h}+c_n^{[k-2],h}.
        \end{align*}
Since $z\mapsto z^+$ is nondecreasing,
        \begin{align*}
                   e_n^{[k],h}\ge e_n^{[k-1],h},
        \end{align*}
        including $n=M$, where both premiums equal $g$.  
This closes the induction in $k$.

Finally, subtract the two identities
        \begin{align*}
                    e_n^{[k],h}=V_n^{[k],h}-\Ps_hV_{n+1}^{[k],h},\qquad
                    e_n^{[k-1],h}=V_n^{[k-1],h}-\Ps_hV_{n+1}^{[k-1],h},
        \end{align*}
        which gives \eqref{eq:D-discrete-super}.  
Since $D_M^{[k],h}=0$ for $k\ge2$, backward iteration of \eqref{eq:D-discrete-super} 
        gives $D_n^{[k],h}\ge0$.  For $k=1$, $D_n^{[1],h}=V_n^{[1],h}\ge0$.
\end{proof}

Define
        \begin{align*}
                    J_k(h):= \max_{0\le n\le M}\sup_{x\in I}\frac{|V_n^{[k],h}(x)-V^{[k]}(t_n,x)|}{\omega(x)}.
        \end{align*}
The weighted norm is convenient because the diffusion and all value functions have at most linear growth under Assumption~\ref{ass:shape}.
\begin{theorem}[Convergence of the aligned Bermudan scheme]\label{thm:berm-convergence}
Under Assumptions~\ref{ass:basic} and \ref{ass:shape}, 
        let $h=\delta/N\downarrow0$ along aligned grids satisfying \eqref{eq:aligned-grid}.  
Then, for every fixed finite $k$,
        \begin{align}\label{eq:Jk-convergence}
                    J_k(h)\longrightarrow0.
        \end{align}
Consequently,
        \begin{align}
                    \max_{0\le n\le M}\sup_{x\in I} \frac{|\Psi_n^{[k-1],h}(x)-\Psi_\delta^{[k-1]}(t_n,x)|}{\omega(x)}
                            &\longrightarrow0, \notag\\
                    \max_{0\le n\le M}\sup_{x\in I} \frac{|f_n^{[k],h}(x)-f_\delta^{[k]}(t_n,x)|}{\omega(x)}
                            &\longrightarrow0.\label{eq:f-weighted-conv}
        \end{align}
In particular, at the initial node,
        \begin{align*}
                    V_0^{[k],h}(x)&\to V^{[k]}(t,x),\\
                            \Psi_0^{[k-1],h}(x)&\to\Psi_\delta^{[k-1]}(t,x),\\
                            f_0^{[k],h}(x)&\to f_\delta^{[k]}(t,x),
        \end{align*}
        locally uniformly in $x$.
\end{theorem}
\begin{proof}[Proof sketch]
Induct on the exercise level $k$.  
Comparing the grid obstacle with the continuous obstacle at grid nodes bounds 
        the propagated lower-level error by $C_2J_{k-1}(h)$.  
Next, round an $\varepsilon$-optimal stopping time upward to the aligned grid. 
Since every feasibility deadline is a grid point, this rounding stays in the same right-closed deadline strip, 
         where the reward estimates of Lemma~\ref{lem:berm-estimates} apply.  
The resulting error is at most $C_k'\omega(x)h^{1/2}$.  
Thus
        \begin{align*}
                 J_k(h)\le C_2J_{k-1}(h)+C_k'h^{1/2},
        \end{align*}
        which closes the induction.  
The delayed and marginal-right values then converge by the semigroup estimate and subtraction.  
The full proof is in Appendix~\ref{app:berm-convergence}.
\end{proof}

\begin{corollary}\label{cor:value-convexity}
Under Assumptions~\ref{ass:basic}, \ref{ass:shape}, and \ref{ass:convexity}, 
        for every finite $k$ and every $t\in[0,T]$, the functions
        \begin{align*}
                    x\longmapsto V^{[k]}(t,x), \qquad x\longmapsto g_\delta^{[k]}(t,x)
        \end{align*}
        are convex on $I$.
\end{corollary}
\begin{proof}
We first work on an aligned Bermudan grid.  
The proof is by induction on the exercise level and backward induction in the time index.  
At level $0$ the value is identically zero, while at maturity
        \begin{align*}
                    V_M^{[k],h}=g
        \end{align*}
        is convex.  
Suppose the lower-level grid values are convex and that $V_{n+1}^{[k],h}$ is convex.  
Assumption~\ref{ass:convexity} implies that the discounted semigroup preserves convexity.  
Hence
        \begin{align*}
                    \Psi_n^{[k-1],h}=\Ps_\delta V_{n+N}^{[k-1],h}
        \end{align*}
        is convex, so the stopping branch
        \begin{align*}
                    g_n^{[k],h}=g+\Psi_n^{[k-1],h}
        \end{align*}
        is convex.  
The continuation branch $\Ps_hV_{n+1}^{[k],h}$ is convex as well.  
Since the pointwise maximum of two convex functions is convex, 
        the recursion \eqref{eq:berm-recursion} shows that $V_n^{[k],h}$ is convex.  
This proves convexity of every Bermudan value and obstacle.

At an aligned initial time, Theorem~\ref{thm:berm-convergence} gives pointwise, 
        indeed locally uniform, convergence of the Bermudan values to the continuous-time value.  
A finite pointwise limit of convex functions is convex, so $V^{[k]}(t,\cdot)$ is convex at every aligned time.  
Every feasibility deadline is aligned.

If $t$ is not a deadline, choose aligned times $t_\ell\downarrow t$ within the same open strip.  
Theorem~\ref{thm:basic-properties} gives pointwise convergence
        \begin{align*}
                    V^{[k]}(t_\ell,x)\longrightarrow V^{[k]}(t,x)
        \end{align*}
        for every $x$, and convexity again passes to the finite pointwise limit.  
Thus $V^{[k]}(t,\cdot)$ is convex for every $t$.

Finally,
        \begin{align*}
                    g_\delta^{[k]}(t,\cdot)=g+\Ps_\delta V^{[k-1]}(t+\delta,\cdot)
        \end{align*}
        when $t+\delta\le T$, and equals $g$ otherwise.  
Convexity of $g$, convexity preservation of the semigroup, and the already established convexity 
        of the lower-level value therefore give convexity of the recursive obstacle.
\end{proof}
\begin{lemma}\label{lem:berm-direct-grid}
Fix an aligned grid and let at most $k$ stops be allowed at grid times, 
        with successive grid indices separated by at least $N$ steps.  
The value of this discrete direct multiple-stopping problem, 
        started at node $n$, is exactly $V_n^{[k],h}$ defined by \eqref{eq:berm-recursion}.
\end{lemma}
\begin{proof}
Use backward induction in $n$ and induction in $k$.  
At $n=M$ at most one stop can still be made and the value is $g=V_M^{[k],h}$.  
At an earlier node $n$, an admissible direct grid rule has only two possibilities for its first decision.

If it does not stop at $n$, it waits at least one grid step.  
Conditional on the state at $n+1$, the optimal value from that point is $V_{n+1}^{[k],h}$ 
        by the induction hypothesis, and discounting one step gives $\Ps_hV_{n+1}^{[k],h}$.

If it stops at $n$, it receives $g$ immediately.  
No further stop is allowed before node $n+N$.  
Conditional on the state at that node, the optimal residual value with $k-1$ rights is $V_{n+N}^{[k-1],h}$; 
        when $n+N>M$ this value is zero by convention.  
Hence the stop-now branch is
        \begin{align*}
                    g+\Ps_\delta V_{n+N}^{[k-1],h}=g_n^{[k],h}.
        \end{align*}
Taking the larger of these two branches gives precisely \eqref{eq:berm-recursion}.  
Thus the two value functions satisfy the same backward recursion and terminal condition and are equal.
\end{proof}
\begin{theorem}[Direct and recursive formulations coincide]\label{thm:direct-recursive}
Under Assumptions~\ref{ass:basic} and \ref{ass:shape}, for every finite $m$ and every $(t,x)\in[0,T]\times I$,
        \begin{align}\label{eq:direct-equals-recursive}
                    V^{[m]}_{\mathrm{dir}}(t,x)=V^{[m]}(t,x).
        \end{align}
\end{theorem}
\begin{proof}
Theorem~\ref{prop:direct-upper} already gives
        \begin{align}\label{eq:direct-rec-one}
                    V^{[m]}_{\mathrm{dir}}(t,x)\le V^{[m]}(t,x).
        \end{align}
It remains to prove the reverse inequality.

\emph{Step 1: aligned initial times.}
Assume first that $(T-t)/\delta\in\mathbb{Q}$ and take an aligned grid.  
By Lemma~\ref{lem:berm-direct-grid}, there is an optimal grid feedback rule with value $V_0^{[m],h}(x)$.  
Every stopping time of this rule is a stopping time for the continuous filtration, 
        and successive stops are separated by at least $Nh=\delta$.  
Stopping times that the rule does not use are set equal to $T-t$; this respects 
        Definition~\ref{def:admissible} and, since $g\ge0$, does not decrease the payoff.  
Hence the grid rule is also admissible for the direct continuous-time problem.  
Therefore
        \begin{align*}
                    V^{[m]}_{\mathrm{dir}}(t,x)\ge V_0^{[m],h}(x).
        \end{align*}
Let $h\downarrow0$.  
Theorem~\ref{thm:berm-convergence} gives
        \begin{align*}
                    V^{[m]}_{\mathrm{dir}}(t,x)\ge V^{[m]}(t,x).
        \end{align*}
Together with \eqref{eq:direct-rec-one}, equality follows at every aligned initial time.

\emph{Step 2: monotonicity of the direct value in the initial time.}
Let $t_1<t_2$. At either initial time it suffices to consider rules based only on
	future Brownian increments. 
By Remark~\ref{rem:restart}, conditioning on the past
	gives such a rule for almost every history, so averaging cannot improve on their supremum.
We may therefore use the same Brownian motion in elapsed time for both horizons.
Let $(\tau_1,\ldots,\tau_m)$ be such a rule for the shorter horizon $T-t_2$,
	with feasibility events $A_i$.
For the longer horizon $T-t_1$ define
        \begin{align*}
                    \tau_1':=\tau_1,\qquad 
                    \tau_{i+1}':=\big(\tau_{i+1}\vee(\tau_i'+\delta)\big)\wedge(T-t_1),\quad i=1,\ldots,m-1.
        \end{align*}
This sequence is admissible for $T-t_1$; let $A_i'$ be its feasibility events.  
By induction on $i$, $A_i\subseteq A_i'$ and $\tau_i'=\tau_i$ on $A_i$: 
	every stop counted for the shorter 
        horizon keeps its time and its payoff, and the additional terms are nonnegative.  
Indeed, time homogeneity gives the same state path in elapsed time up to $T-t_2$,
	and each retained stop has the same discount factor.
Hence
        \begin{align}\label{eq:direct-time-monotone}
                    V^{[m]}_{\mathrm{dir}}(t_1,x)\ge V^{[m]}_{\mathrm{dir}}(t_2,x).
        \end{align}

\emph{Step 3: arbitrary initial times.}
If $t$ is a feasibility deadline, then $(T-t)/\delta$ is an integer and Step 1 applies.  
Otherwise $t$ lies in the interior of one deadline strip.  
Choose aligned times $t_j\downarrow t$ that remain in the same strip.  
By \eqref{eq:direct-time-monotone} and Step 1,
        \begin{align*}
                    V^{[m]}_{\mathrm{dir}}(t,x)\ge V^{[m]}_{\mathrm{dir}}(t_j,x)=V^{[m]}(t_j,x).
        \end{align*}
Stripwise continuity of $V^{[m]}$ gives
        \begin{align*}
                    V^{[m]}(t_j,x)\longrightarrow V^{[m]}(t,x).
        \end{align*}
Thus $V^{[m]}_{\mathrm{dir}}(t,x)\ge V^{[m]}(t,x)$.  
Combining this with \eqref{eq:direct-rec-one} proves \eqref{eq:direct-equals-recursive} for all $(t,x)$.
\end{proof}

Right-hand jumps at deadlines require a separate argument for stopping times.
\begin{theorem}[Marginal-right supermartingale property]\label{thm:marginal-super}
Under Assumptions~\ref{ass:basic} and \ref{ass:shape}, for $k\ge1$ define
        \begin{align*}
                    D^{[k]}(t,x):=V^{[k]}(t,x)-V^{[k-1]}(t,x),\qquad V^{[0]}\equiv0.
        \end{align*}
Then $D^{[k]}\ge0$, and for every $0\le t\le s\le T$,
        \begin{align}\label{eq:D-det}
                    D^{[k]}(t,x)\ge\E_{t,x}\!\left[ \e^{-r(s-t)}D^{[k]}(s,X_s) \right].
        \end{align}
Fixing $(t,x)$ and putting
        \begin{align*}
                    Y_u:=\e^{-ru}D^{[k]}(t+u,X_{t+u}),\qquad 0\le u\le T-t,
        \end{align*}
        we have the optional-sampling inequality
        \begin{align}\label{eq:D-optional}
                    \E_{t,x}[Y_\eta\mid\F_{t+\rho}]\le Y_\rho\qquad\text{a.s.}
        \end{align}
        for all bounded stopping times $0\le\rho\le\eta\le T-t$.  
In particular, $Y$ is a class-$(D)$ strong supermartingale in the optional-sampling sense.  
With the natural zero extension beyond $T$, the same inequality remains valid for bounded $\rho\le\eta$.

For $k\ge2$ we further have
        \begin{align}\label{eq:f-order-cont}
                    f_\delta^{[k]}(t,x)\le f_\delta^{[k-1]}(t,x),
        \end{align}
        and, if
        \begin{align*}
                    W^{[k]}(t,x):=V^{[k]}(t,x)-\Psi_\delta^{[k]}(t,x),
        \end{align*}
        then
        \begin{align*}
                    W^{[k]}(t,x)\ge W^{[k-1]}(t,x).
        \end{align*}
\end{theorem}
\begin{proof}
\emph{Step 1: deterministic times from an aligned initial time.}
Assume first that $(T-t)/\delta\in\mathbb{Q}$ and use the aligned grids of 
	Theorem~\ref{thm:berm-convergence}.  
Let $s_h$ be the first grid time at or after $s$:
        \begin{align*}
                    s_h=t+n_hh,\qquad n_h:=\min\{n:t+nh\ge s\}.
        \end{align*}
If $s$ is a feasibility deadline or $s=T$, then $s_h=s$ for every aligned grid.  
Otherwise, $s_h\downarrow s$ and, for all sufficiently small $h$, 
        $s_h$ remains in the same open deadline strip as $s$.

Iterating \eqref{eq:D-discrete-super} and using positivity of the semigroup gives
        \begin{align}\label{eq:D-grid-iterate}
                    D_0^{[k],h}(x) \ge \Ps_{s_h-t}D_{n_h}^{[k],h}(x)
                    =\E_{t,x}\!\left[ \e^{-r(s_h-t)}D_{n_h}^{[k],h}(X_{s_h})\right].
        \end{align}
Theorem~\ref{thm:berm-convergence} implies
        \begin{align*}
                    |D_{n_h}^{[k],h}(y)-D^{[k]}(s_h,y)| \le \big(J_k(h)+J_{k-1}(h)\big)\omega(y).
        \end{align*}
By \eqref{eq:weight-moment}, the expectation of the error in \eqref{eq:D-grid-iterate} is bounded by
        \begin{align*}
                    C\big(J_k(h)+J_{k-1}(h)\big)\omega(x)\longrightarrow0.
        \end{align*}
Also $D_0^{[k],h}(x)\to D^{[k]}(t,x)$.

If $s$ is not a deadline, stripwise joint continuity and path continuity give
        \begin{align*}
                    D^{[k]}(s_h,X_{s_h})\longrightarrow D^{[k]}(s,X_s)\qquad\text{a.s.}
        \end{align*}
If $s$ is a deadline, this convergence is trivial because $s_h=s$.  
The linear-growth estimate in Lemma~\ref{lem:berm-estimates} gives the integrable domination
        \begin{align*}
                    \e^{-r(s_h-t)}|D^{[k]}(s_h,X_{s_h})|\le C\left(1+\sup_{t\le u\le T}|X_u|\right),
        \end{align*}
        whose expectation is finite by \eqref{eq:moment}.  
Dominated convergence in \eqref{eq:D-grid-iterate} therefore gives \eqref{eq:D-det} for aligned $t$.

The same argument with $s=t$ and the discrete inequality $D_n^{[k],h}\ge0$ gives 
        $D^{[k]}(t,x)\ge0$ at aligned initial times.

\emph{Step 2: arbitrary deterministic initial times.}
If $t$ is a deadline, it is aligned and Step 1 applies.  
Suppose that $t<s$ and $t$ is not a deadline.  
Choose aligned times $t_j\downarrow t$ inside the same deadline strip, with $t_j<s$.  
Step 1 gives
        \begin{align}\label{eq:D-shifted}
                    D^{[k]}(t_j,x)\ge\E_x\!\left[\e^{-r(s-t_j)}D^{[k]}(s,X_{s-t_j}^{x}) \right],
        \end{align}
        where time homogeneity allows us to start the diffusion at elapsed time zero.  
Stripwise continuity gives $D^{[k]}(t_j,x)\to D^{[k]}(t,x)$.  
On the right-hand side, $X_{s-t_j}^{x}\to X_{s-t}^{x}$ almost surely and in $L^1$ 
	along the same Brownian path, 
        while $D^{[k]}(s,\cdot)$ is continuous and has linear growth.  
The moment estimate gives uniform integrability.  
Letting $j\to\infty$ in \eqref{eq:D-shifted} proves \eqref{eq:D-det} for arbitrary $t<s$; 
        the case $s=t$ is immediate.  
The same approximation proves $D^{[k]}\ge0$ everywhere.

\emph{Step 3: bounded stopping times.}
Fix $(t,x)$ and bounded stopping times $0\le\rho\le\eta\le T-t$.  
Choose a sequence of finite deterministic partitions $\pi_n$ of $[0,T-t]$ such that:
        \begin{enumerate}[label=(\alph*)]
                    \item the mesh of $\pi_n$ tends to zero;
                    \item every deadline offset $d_j-t$ that belongs to $[0,T-t]$, and the endpoint $T-t$, 
                         belongs to every $\pi_n$.
        \end{enumerate}
Let $\rho_n$ and $\eta_n$ be the upward roundings of $\rho$ and $\eta$ to $\pi_n$.  
Then
        \begin{align*}
                    \rho\le\rho_n,\qquad \eta\le\eta_n,\qquad \rho_n\le\eta_n,
        \end{align*}
        and $\rho_n,\eta_n$ take finitely many deterministic values.  
The deterministic inequality \eqref{eq:D-det} has the corresponding conditional Markov form.  
Indeed, for deterministic $0\le u\le v\le T-t$, the strong Markov property at time $t+u$ gives
        \begin{align*}
                    \E_{t,x}[Y_v\mid\F_{t+u}]&=\e^{-ru}\E_{t+u,X_{t+u}}\!\left[ \e^{-r(v-u)}D^{[k]}(t+v,X_{t+v})
                      \right]\nonumber\\
                    &\le \e^{-ru}D^{[k]}(t+u,X_{t+u})=Y_u.
        \end{align*}
Thus the process sampled on $\pi_n$ is a discrete-time supermartingale.  
Finite-valued optional sampling gives
        \begin{align*}
                    \E_{t,x}[Y_{\eta_n}\mid\F_{t+\rho_n}]\le Y_{\rho_n}.
        \end{align*}
Because $\F_{t+\rho}\subseteq\F_{t+\rho_n}$, the tower property yields
        \begin{align}\label{eq:finite-optional-rho}
                    \E_{t,x}[Y_{\eta_n}\mid\F_{t+\rho}]\le\E_{t,x}[Y_{\rho_n}\mid\F_{t+\rho}].
        \end{align}

For each sample point, if $\rho$ is a deadline offset then $\rho_n=\rho$ for every $n$; 
        otherwise, eventually $\rho_n$ approaches $\rho$ from the right inside the same deadline strip.  
Hence stripwise continuity of $D^{[k]}$ and path continuity of $X$ give
        \begin{align*}
                    Y_{\rho_n}\longrightarrow Y_\rho,\qquad
                    Y_{\eta_n}\longrightarrow Y_\eta\qquad\text{a.s.}
        \end{align*}
The same linear-growth bound as in Step 1 gives
        \begin{align*}
                    |Y_{\rho_n}|+|Y_{\eta_n}|\le C\left(1+\sup_{t\le u\le T}|X_u|\right),
        \end{align*}
        with an integrable right-hand side.  
Therefore both convergences also hold in $L^1$.  
Conditional expectation is an $L^1$ contraction, 
        so we may pass to the limit in \eqref{eq:finite-optional-rho} and obtain
        \begin{align*}
                    \E_{t,x}[Y_\eta\mid\F_{t+\rho}]\le Y_\rho,
        \end{align*}
        which is \eqref{eq:D-optional}.  
The displayed domination also shows that the family $\{Y_\tau:\tau\le T-t\}$ is uniformly integrable, 
        so $Y$ is of class $(D)$.  
Moreover, Theorem~\ref{thm:basic-properties} makes $u\mapsto D^{[k]}(t+u,X_{t+u})$ left-continuous 
        on each strip with right limits at the finitely many deadline offsets; 
        hence $Y$ has an optional version.  
Together with \eqref{eq:D-optional}, this justifies the terminology ``strong supermartingale'' 
        in the optional-sampling sense.  
The zero-extension statement follows by splitting according to whether the stopping times occur 
        before or after $T-t$ and using $D^{[k]}\ge0$.

\emph{Step 4: ordering of marginal and waiting-loss values.}
At every aligned initial time, Lemma~\ref{lem:premium-order} and Theorem~\ref{thm:berm-convergence} give
        \begin{align*}
                    f_\delta^{[k]}(t,x)\le f_\delta^{[k-1]}(t,x).
        \end{align*}
Every deadline is aligned.  
At a non-deadline time, approximate from the right by aligned times in the same strip.  
The functions $V^{[j]}$ and $\Psi_\delta^{[j-1]}$ are stripwise continuous, 
        hence so are the marginal values $f_\delta^{[j]}$.  
Passing to the limit proves \eqref{eq:f-order-cont} for all $(t,x)$.

Finally, if $t+\delta\le T$, apply \eqref{eq:D-det} with $s=t+\delta$:
        \begin{align*}
                    V^{[k]}(t,x)-V^{[k-1]}(t,x)&\ge\Psi_\delta^{[k]}(t,x)-\Psi_\delta^{[k-1]}(t,x).
        \end{align*}
Rearranging gives $W^{[k]}\ge W^{[k-1]}$.  
If $t+\delta>T$, both delayed values are zero by definition and the same conclusion follows from $D^{[k]}\ge0$.
\end{proof}

\section{Marginal values, single crossing, and stopping-region geometry}\label{sec:geometry}
The recursion gives contact identities and nested stopping sets.
Single crossing supplies the lower-interval structure.
\subsection{Contact geometry without a single-crossing assumption}
Using the marginal-right value \eqref{eq:marginal-right-value}, define the contact-gap function
        \begin{align}\label{eq:Gamma-gap}
                    \Gamma^{[m]}(t,x):=f_\delta^{[m]}(t,x)-g(x).
        \end{align}
For $t\in[0,T]$ the \emph{stopping set} and the \emph{continuation set} 
	of the level-$m$ recursive problem are
        \begin{align*}
                    \Sset_t^{[m]}:=\{x\in I:\ V^{[m]}(t,x)=g_\delta^{[m]}(t,x)\},\qquad
                    \Cset_t^{[m]}:=\{x\in I:\ V^{[m]}(t,x)>g_\delta^{[m]}(t,x)\}.
        \end{align*}
By obstacle domination (Theorem~\ref{thm:basic-properties}(i)), $I=\Sset_t^{[m]}\sqcup\Cset_t^{[m]}$.
\begin{lemma}\label{lem:marginal-contact}
Under Assumptions~\ref{ass:basic} and \ref{ass:shape}, for every finite $m$,
        \begin{align}\label{eq:gap-identity}
                    \Gamma^{[m]}(t,x)=V^{[m]}(t,x)-g_\delta^{[m]}(t,x)\ge0.
        \end{align}
Consequently,
        \begin{align*}
                    x\in\Sset_t^{[m]}\quad\Longleftrightarrow\quad \Gamma^{[m]}(t,x)=0,
        \end{align*}
        and
        \begin{align*}
                    x\in\Cset_t^{[m]}\quad\Longleftrightarrow\quad \Gamma^{[m]}(t,x)>0.
        \end{align*}
For each fixed $t\in[0,T]$, $x\mapsto \Gamma^{[m]}(t,x)$ is continuous.  
Hence $\Sset_t^{[m]}$ is closed in $I$ and $\Cset_t^{[m]}$ is open in $I$.
\end{lemma}
\begin{proof}
By definition,
        \begin{align*}
                    g_\delta^{[m]}(t,x)=g(x)+\Psi_\delta^{[m-1]}(t,x),
        \end{align*}
        so subtracting $\Psi_\delta^{[m-1]}$ from $V^{[m]}-g_\delta^{[m]}$ gives \eqref{eq:gap-identity}.  
Obstacle domination in the recursive problem yields nonnegativity.  
The two contact statements are therefore immediate.  
Spatial continuity follows from Theorem~\ref{thm:basic-properties} and continuity 
	of the delayed semigroup term, 
        and the topological statements follow because the zero set of a continuous function is closed.
\end{proof}


\begin{theorem}\label{thm:set-nesting}
Under the assumptions of Theorem~\ref{thm:marginal-super},
        \begin{align}\label{eq:set-nesting}
                    \Sset_t^{[m-1]}\subseteq\Sset_t^{[m]},\qquad m\ge2.
        \end{align}
Consequently, whenever both stopping sets are represented by lower thresholds,
        \begin{align*}
                    b^{[m-1]}(t)\le b^{[m]}(t).
        \end{align*}
\end{theorem}
\begin{proof}
Fix $x\in\Sset_t^{[m-1]}$.  
Let $\tau_\varepsilon$ be $\varepsilon$-optimal for the recursive $m$-right problem.  
Using the same first stopping time in the $(m-1)$-right problem gives
        \begin{align}
                &\E_{t,x}\!\left[\e^{-r\tau_\varepsilon}
                         g_\delta^{[m]}(t+\tau_\varepsilon,X_{t+\tau_\varepsilon})\right]\nonumber\\
                &\quad\le V^{[m-1]}(t,x)+\E_{t,x}\!\left[\e^{-r(\tau_\varepsilon+\delta)}
                        D^{[m-1]}(t+\tau_\varepsilon+\delta,X_{t+\tau_\varepsilon+\delta})
                        \1_{\{\tau_\varepsilon+\delta\le T-t\}}\right].\label{eq:nesting-prebound}
        \end{align}
The optional-sampling inequality of Theorem~\ref{thm:marginal-super} bounds the second term 
        in \eqref{eq:nesting-prebound} by
        \begin{align*}
                    \E_{t,x}\!\left[\e^{-r\delta}D^{[m-1]}(t+\delta,X_{t+\delta})\right],
        \end{align*}
        with the usual zero extension when $t+\delta>T$.  
Since $x\in\Sset_t^{[m-1]}$,
        \begin{align*}
                    V^{[m-1]}(t,x)=g(x)+\Psi_\delta^{[m-2]}(t,x).
        \end{align*}
Adding the discounted marginal-right term gives exactly
        \begin{align*}
                    g(x)+\Psi_\delta^{[m-1]}(t,x)=g_\delta^{[m]}(t,x).
        \end{align*}
Hence
        \begin{align*}
                    V^{[m]}(t,x)\le g_\delta^{[m]}(t,x)+\varepsilon.
        \end{align*}
Letting $\varepsilon\downarrow0$ and using obstacle domination yields equality.  
Thus $x\in\Sset_t^{[m]}$, proving \eqref{eq:set-nesting}.  
The boundary ordering follows immediately when both stopping sets are lower intervals.
\end{proof}
\subsection{Single crossing as a sign condition}
For a general one-dimensional diffusion and a general decreasing convex reward, 
        monotonicity of $V^{[m]}$ and $g$ does not imply that $V^{[m]}-g_\delta^{[m]}$ is monotone.  
We therefore state the geometric condition at the level of signs rather than 
        building the desired boundary into the assumption.
\begin{assumption}[Sign single crossing]\label{ass:SC}
For the level $m$ under consideration and every $t<T$, the gap $\Gamma^{[m]}(t,\cdot)$ satisfies
        \begin{align}\label{eq:sign-SC}
                    y<x,\quad \Gamma^{[m]}(t,y)>0\quad\Longrightarrow\quad\Gamma^{[m]}(t,x)>0.
        \end{align}
Equivalently, once continuation becomes strictly preferable as the state increases, 
        it never becomes optimal to stop again at a larger state.
\end{assumption}
\begin{theorem}[Threshold geometry from sign single crossing]\label{thm:threshold}
Fix $m$ and $t<T$, and suppose the sign condition \eqref{eq:sign-SC} holds at this time $t$ 
	(for instance because Assumption~\ref{ass:SC} holds).
\begin{enumerate}[label=(\roman*)]
    \item If $\Sset_t^{[m]}=\varnothing$, continuation is optimal at every state.
    \item If $\Cset_t^{[m]}=\varnothing$, stopping is optimal at every state.
    \item If both sets are nonempty, then
            \begin{align}\label{eq:boundary-def-general}
                        b^{[m]}(t):=\sup\Sset_t^{[m]}
            \end{align}
            belongs to $I$ and to $\Sset_t^{[m]}$, and
            \begin{align}\label{eq:threshold}
                \Sset_t^{[m]}&=I\cap(-\infty,b^{[m]}(t)],\\
                \Cset_t^{[m]}&=I\cap(b^{[m]}(t),\infty). \notag
        \end{align}
\end{enumerate}
In case (iii), the boundary is unique.
\end{theorem}
\begin{proof}
By Lemma~\ref{lem:marginal-contact}, $\Gamma^{[m]}\ge0$, the stopping set is its zero set 
        and the continuation set is its strict-positive set.  
Condition \eqref{eq:sign-SC} says that the strict-positive set is an upper set.  
Therefore its complement, the zero set, is a lower set.  
If both sets are nonempty, the interval structure of $I$ gives a separating point $b^{[m]}(t)$ 
        defined by \eqref{eq:boundary-def-general}.  
Spatial continuity of $\Gamma^{[m]}$ implies that the supremum of the zero set is itself a zero, 
        hence belongs to the stopping set.  
The two identities in \eqref{eq:threshold} follow.  
Uniqueness is immediate from the interval representation.
\end{proof}

\begin{remark}[Extended boundary and degenerate cases]\label{rem:extended-boundary}
When \eqref{eq:sign-SC} holds at time $t$, we extend \eqref{eq:boundary-def-general} 
	to the degenerate cases by         
        $b^{[m]}(t):=\sup\Sset_t^{[m]}$ with $\sup\varnothing:=-\infty$.  
Then $\Sset_t^{[m]}=I\cap(-\infty,b^{[m]}(t)]$ in all cases: 
        $b^{[m]}(t)=-\infty$ exactly when $\Sset_t^{[m]}=\varnothing$, 
        and $b^{[m]}(t)=\sup I$ when $\Cset_t^{[m]}=\varnothing$, 
        in particular at $t=T$, where $V^{[m]}(T,\cdot)=g=g_\delta^{[m]}(T,\cdot)$.  
With this convention, ``$X_s\le b^{[m]}(s)$'' means that $X_s$ lies in the stopping set, 
        and a path never satisfies it while $b^{[m]}(s)=-\infty$.
\end{remark}


Combining Theorems~\ref{thm:set-nesting} and \ref{thm:threshold} gives the boundary hierarchy 
        whenever the single-crossing geometry is available at adjacent levels.
\begin{corollary}\label{cor:boundary-order}
Suppose Assumption~\ref{ass:SC} holds at levels $m-1$ and $m$, 
        and both stopping and continuation sets are nonempty.  Then
        \begin{align*}
                   b^{[m-1]}(t)\le b^{[m]}(t).
        \end{align*}
\end{corollary}
\subsection{Slope criteria for single crossing}
\begin{theorem}\label{prop:slope-SC}
Fix $m,t$ and $\kappa\in I$, and put $I_\kappa:=I\cap(-\infty,\kappa)$.  
Suppose that for every $y<x$ in $I_\kappa$,
        \begin{align}\label{eq:slope-condition}
                    f_\delta^{[m]}(t,x)-f_\delta^{[m]}(t,y)\ge g(x)-g(y).
        \end{align}
Then $\Gamma^{[m]}(t,\cdot)$ is nondecreasing on $I_\kappa$.

If, in addition,
        \begin{enumerate}[label=(\alph*)]
                    \item $\Sset_t^{[m]}\cap I_\kappa\ne\varnothing$;
                    \item $\Gamma^{[m]}(t,x)>0$ for every $x\in I$ with $x\ge\kappa$,
        \end{enumerate}
        then the sign condition \eqref{eq:sign-SC} holds on all of $I$ at this time $t$, 
        and the stopping set $\Sset_t^{[m]}$ is a lower interval with boundary strictly below $\kappa$.  
If the hypotheses hold for every $t<T$, then Assumption~\ref{ass:SC} holds at level $m$.
\end{theorem}
\begin{proof}
Subtracting $g(x)-g(y)$ from \eqref{eq:slope-condition} gives
        \begin{align*}
                    \Gamma^{[m]}(t,x)-\Gamma^{[m]}(t,y)\ge0,
        \end{align*}
        so the gap is nondecreasing on $I_\kappa$.  
Since it is nonnegative, once it becomes positive inside $I_\kappa$ it remains positive to the right 
	within $I_\kappa$.  
Condition (b) prevents contact from reappearing beyond the upper endpoint of $I_\kappa$.  
Condition (a) supplies a zero on the lower side.  
Hence the sign-single-crossing implication \eqref{eq:sign-SC} holds on all of $I$ at the fixed time $t$, 
	and Theorem~\ref{thm:threshold} applies at that time.  
Finally, $\Sset_t^{[m]}\subset I_\kappa$ is closed in $I$, so its supremum is attained 
        and is therefore strictly below $\kappa$.
\end{proof}

The preceding criterion is continuous-time.  
We now identify a discrete condition that passes to the limit through 
	the deadline-aligned Bermudan approximation.

For $\beta\ge0$, write
        \begin{align*}
                    \mathcal K_\beta  :=\Big\{\phi:I\to\R:\ \phi\text{ has at most linear growth and }
                    \phi(x)-\phi(y)\ge-\beta(x-y)\text{ for all }y<x\Big\}.
        \end{align*}
Thus $\mathcal K_\beta$ is the class of functions whose lower slope is bounded by $-\beta$.  
We deliberately say \emph{class}, not cone: 
        for fixed $\beta$, multiplication by a factor larger than one need not preserve 
        the same lower-slope bound.
\begin{assumption}[Discounted spatial contraction]\label{ass:DSC}
The diffusion is order preserving and, for every $h\in[0,T]$ and $y<x$ in $I$,
        \begin{align}\label{eq:DSC}
                    \E\!\left[\e^{-rh} \big(X_h^{x}-X_h^{y}\big)\right] \le x-y,
        \end{align}
        where the two solutions are driven by the same Brownian motion.
\end{assumption}
\begin{lemma}\label{lem:drift-DSC}
Assume order preservation and suppose
        \begin{align}\label{eq:drift-one-sided}
                    \mu(x)-\mu(y)\le r(x-y),\qquad y<x.
        \end{align}
Then Assumption~\ref{ass:DSC} holds.
\end{lemma}
\begin{proof}
Couple the two solutions with the same Brownian motion and put
        \begin{align*}
                    Z_s:=X_s^x-X_s^y\ge0.
        \end{align*}
After localization, It\^o's formula gives
        \begin{align*}
                    \e^{-rh}Z_h-(x-y) &=\int_0^h\e^{-rs} \big(\mu(X_s^x)-\mu(X_s^y)-rZ_s\big)\dd s\\
                            &\quad+\int_0^h\e^{-rs}\big(\sigma(X_s^x)-\sigma(X_s^y)\big)\dd B_s.
        \end{align*}
The drift integrand is nonpositive by \eqref{eq:drift-one-sided}.  
The stopped stochastic integral has mean zero.  
The moment estimates from Assumption~\ref{ass:basic} allow the localization to be removed, 
	giving \eqref{eq:DSC}.
\end{proof}
\begin{lemma}\label{lem:cone-preservation}
Under Assumption~\ref{ass:DSC},
        \begin{align*}
                    \phi\in\mathcal K_\beta\quad\Longrightarrow\quad \Ps_h\phi\in\mathcal K_\beta,
                            \qquad 0\le h\le T.
        \end{align*}
\end{lemma}
\begin{proof}
For $y<x$, order preservation gives $X_h^y\le X_h^x$ almost surely.  
Hence, if $\phi\in\mathcal K_\beta$,
        \begin{align*}
                    \phi(X_h^x)-\phi(X_h^y) \ge-\beta\big(X_h^x-X_h^y\big).
        \end{align*}
After discounting and taking expectations,
        \begin{align*}
                    (\Ps_h\phi)(x)-(\Ps_h\phi)(y)&\ge-\beta\E\!\left[\e^{-rh}(X_h^x-X_h^y)\right]\\
                            &\ge-\beta(x-y),
        \end{align*}
        which proves the claim.
\end{proof}

The correction term in the marginal recursion is the only additional piece that must be controlled.
\begin{assumption}[Monotone Bermudan corrections]\label{ass:MC}
For every aligned initial time $t_*$ satisfying $(T-t_*)/\delta\in\mathbb Q$, 
        every aligned grid based at $t_*$, every relevant level $k$, 
        and every grid index $n$, the function
        \begin{align*}
                    x\longmapsto c_n^{[k-1],h}(x)
        \end{align*}
        is nonincreasing on $I$.
\end{assumption}
\begin{remark}[How to verify the correction monotonicity]\label{rem:MC-check}
By Lemma~\ref{lem:corrected-recursion},
        \begin{align*}
                    c_n^{[k-1],h}=\Ps_\delta e_{n+N}^{[k-1],h}.
        \end{align*}
Thus Assumption~\ref{ass:MC} follows whenever the lower-level one-step exercise 
        premium $e_{n+N}^{[k-1],h}$ is nonincreasing and the diffusion is order preserving.  
The discount factor is positive and does not affect the order.  
For put-type rewards the exercise premiums are shown to be nonincreasing in 
        Theorem~\ref{prop:simultaneous-put-induction}, by a simultaneous induction with the marginal-value 
        slope bound.  
We do not assume that this monotonicity holds for an arbitrary It\^o diffusion and an arbitrary reward.
\end{remark}

\begin{remark}[Counterexample stress test: why both DSC and MC are substantive]\label{rem:DSC-MC-stress}
The two assumptions above are sufficient conditions, not cosmetic hypotheses.
        \begin{enumerate}[label=(\roman*)]
                    \item If discounted spatial contraction fails, the lower-slope class need not be preserved even 
                                in a deterministic model.  
                        For example, for the deterministic flow $X_h^x=\e^{ah}x$ with $a>r$ and $\phi(x)=-\beta x$,
                            \begin{align*}
                                       (\Ps_h\phi)(x)-(\Ps_h\phi)(y)=-\beta\e^{(a-r)h}(x-y)<-\beta(x-y).
                            \end{align*}
            \item If the correction term is allowed to increase in $x$, subtracting it in the corrected marginal recursion 
                can destroy a lower-slope bound even when the semigroup is the identity.  
                Thus some control of $c_n^{[k-1],h}$ is genuinely necessary for this proof route.
            \item Finally, $g\in\mathcal K_\beta$ and $f\in\mathcal K_\beta$ do \emph{not} imply 
                the relative-slope inequality $f(x)-f(y)\ge g(x)-g(y)$.  
                The lower-slope transfer theorem below therefore does not by itself prove single crossing 
                for an arbitrary reward.  
                A further relation between the slope of $g$ and the transferred bound is required; 
                        the affine part of a put-type payoff is the main example.
\end{enumerate}
\end{remark}
The simultaneous induction for put-type rewards uses the following fact, 
        which holds on every aligned grid, including $N=1$, and needs no further assumption.
\begin{lemma}[No Bermudan exercise premium where the reward vanishes]\label{lem:NEK}
On every aligned grid, for every level $k\ge1$ and every grid index $n\le M$,
        \begin{align*}
                    g(x)=0\quad\Longrightarrow\quad e_n^{[k],h}(x)=0.
        \end{align*}
In particular, if $g(x)=\beta(\kappa-x)^+$ with $\beta>0$ and $\kappa\in I$, 
        then $e_n^{[k],h}(x)=0$ for every $x\in I$ with $x\ge\kappa$.
\end{lemma}
\begin{proof}
For $n=M$ the assertion holds because $e_M^{[k],h}=g$.  Let $n<M$.  We first show that
        \begin{align}\label{eq:waiting-dominates-residual}
                    \Ps_hV_{n+1}^{[k],h}\ge\Psi_n^{[k-1],h}\qquad\text{on }I.
        \end{align}
If $n+N>M$, the right-hand side is zero.  
Suppose that $n+N\le M$.  
Lemma~\ref{lem:premium-order} (and $V^{[0],h}\equiv0$ when $k=1$) gives 
	$V_{n+1}^{[k],h}\ge V_{n+1}^{[k-1],h}$.  
Iterating $V_\ell^{[k-1],h}\ge\Ps_hV_{\ell+1}^{[k-1],h}$ over $\ell=n+1,\ldots,n+N-1$, 
        which is an empty iteration when $N=1$, gives 
        $V_{n+1}^{[k-1],h}\ge\Ps_{(N-1)h}V_{n+N}^{[k-1],h}$.  
Since $\Ps_h$ is positive and $Nh=\delta$, the semigroup property yields
        \begin{align*}
                    \Ps_hV_{n+1}^{[k],h}\ge\Ps_h\Ps_{(N-1)h}V_{n+N}^{[k-1],h}
                    =\Ps_\delta V_{n+N}^{[k-1],h}=\Psi_n^{[k-1],h},
        \end{align*}
        which is \eqref{eq:waiting-dominates-residual}.  
If $g(x)=0$, the stopping branch in \eqref{eq:berm-recursion} equals $\Psi_n^{[k-1],h}(x)$.  
By \eqref{eq:waiting-dominates-residual} the maximum is attained by the continuation branch, 
        so $V_n^{[k],h}(x)=\Ps_hV_{n+1}^{[k],h}(x)$ and $e_n^{[k],h}(x)=0$.
\end{proof}

Lemma~\ref{lem:NEK} states that waiting is at least as good as stopping where $g=0$.  
It does not give the strict inequality $\Gamma^{[m]}(t,x)>0$, which remains a separate condition below.
\begin{theorem}\label{prop:simultaneous-put-induction}
Assume Assumptions~\ref{ass:basic}, \ref{ass:shape}, and \ref{ass:DSC}.  
Let $g(x)=\beta(\kappa-x)^+$ with $\beta>0$ and $\kappa\in I$.  
Then, on every aligned grid and for every finite level $k$,
        \begin{align}
                    f_n^{[k],h}(x)-f_n^{[k],h}(y)&\ge-\beta(x-y),\qquad y<x,\label{eq:simul-slope}\\
                    e_n^{[k],h}(x)&\text{ is nonincreasing in }x.\label{eq:simul-premium}
        \end{align}
Consequently Assumption~\ref{ass:MC} holds automatically for this put-type problem.
\end{theorem}
\begin{proof}
Set $e^{[0],h}\equiv0$.  We use induction on the exercise level $k$.  
Suppose first that the premium $e^{[k-1],h}$ is nonincreasing at every grid index.  
Order preservation and Remark~\ref{rem:MC-check} imply that every correction 
        $c_n^{[k-1],h}=\Ps_\delta e_{n+N}^{[k-1],h}$ is nonincreasing.

We first prove the lower-slope bound at level $k$ by backward induction in $n$.  
At maturity, $f_M^{[k],h}=g\in\mathcal K_\beta$.  If $f_{n+1}^{[k],h}\in\mathcal K_\beta$, 
        Lemma~\ref{lem:cone-preservation} gives $\Ps_hf_{n+1}^{[k],h}\in\mathcal K_\beta$.  
Since $c_n^{[k-1],h}$ is nonincreasing, subtracting it can only increase the difference 
        between the values at $x$ and $y$ when $y<x$.  
Hence the continuation branch in \eqref{eq:corrected-f} belongs to $\mathcal K_\beta$; 
        the stopping branch $g$ does as well.  
For arbitrary real numbers $a_1,a_2,b_1,b_2$,
        \begin{align*}
                    \max\{a_1,b_1\}-\max\{a_2,b_2\}\ge \min\{a_1-a_2,b_1-b_2\},
        \end{align*}
        so the maximum of the two branches has the same lower-slope bound.  
Backward induction yields \eqref{eq:simul-slope}.

It remains to prove the premium monotonicity at the same level.  
For $n<M$ write the expression inside the positive part in \eqref{eq:exercise-premium-positive-part} as
        \begin{align*}
                    B_n^{[k]}(x):=g(x)-\Ps_h f_{n+1}^{[k],h}(x)+c_n^{[k-1],h}(x).
        \end{align*}
If $y<x<\kappa$, then $g(x)-g(y)=-\beta(x-y)$.  
By \eqref{eq:simul-slope}, Lemma~\ref{lem:cone-preservation}, and monotonicity of the correction,
        \begin{align*}
                    B_n^{[k]}(x)-B_n^{[k]}(y)&\le -\beta(x-y)+\beta(x-y)+0 \le0.
        \end{align*}
Hence $B_n^{[k]}$ and therefore $e_n^{[k],h}=(B_n^{[k]})^+$ are nonincreasing on $I\cap(-\infty,\kappa)$.  
By Lemma~\ref{lem:NEK}, the premium vanishes on $I\cap[\kappa,\infty)$, 
        so the monotonicity extends across the kink and over all of $I$.  
At maturity $e_M^{[k],h}=g$ is already nonincreasing.  
This proves \eqref{eq:simul-premium}.

The induction starts at level $k=1$ because $e^{[0],h}\equiv0$, hence $c^{[0],h}\equiv0$.  
Therefore both assertions hold for every finite $k$.  
The final statement follows from $c_n^{[k-1],h}=\Ps_\delta e_{n+N}^{[k-1],h}$ and order preservation.
\end{proof}
\begin{theorem}\label{thm:berm-slope-transfer}
Assume Assumptions~\ref{ass:basic}, \ref{ass:shape}, \ref{ass:DSC}, and \ref{ass:MC}.  
Suppose that $g\in\mathcal K_\beta$.  
Then on every aligned Bermudan grid,
        \begin{align}\label{eq:berm-slope-bound}
                    f_n^{[k],h}(x)-f_n^{[k],h}(y)\ge-\beta(x-y), \qquad y<x,
        \end{align}
        for every finite level $k$ and every grid index $n$.

Consequently, after letting $h\downarrow0$ along aligned grids and extending from aligned initial times 
        within each open deadline strip,
        \begin{align}\label{eq:continuous-slope-bound}
                    f_\delta^{[k]}(t,x)-f_\delta^{[k]}(t,y) \ge-\beta(x-y),\qquad y<x,
        \end{align}
        for every $t\in[0,T]$.  
At a deterministic deadline $d_j$, \eqref{eq:continuous-slope-bound} refers to 
        the actual deadline value $f_\delta^{[k]}(d_j,\cdot)$ determined by the dynamic program, 
        not to the right limit after the loss of one effective right.
\end{theorem}
\begin{proof}
Fix $k$.  
We argue backward in the grid index $n$.  
At maturity,
        \begin{align*}
                    f_M^{[k],h}=g\in\mathcal K_\beta.
        \end{align*}
Assume $f_{n+1}^{[k],h}\in\mathcal K_\beta$.  
Lemma~\ref{lem:cone-preservation} gives
        \begin{align*}
                    \Ps_hf_{n+1}^{[k],h}\in\mathcal K_\beta.
        \end{align*}
Since $c_n^{[k-1],h}$ is nonincreasing by Assumption~\ref{ass:MC}, for $y<x$,
        \begin{align*}
                &\Big(\Ps_hf_{n+1}^{[k],h}-c_n^{[k-1],h}\Big)(x)
                        -\Big(\Ps_hf_{n+1}^{[k],h}-c_n^{[k-1],h}\Big)(y)\\
                &\qquad\ge-\beta(x-y).
        \end{align*}
The continuation branch also has at most linear growth by the mesh-uniform bounds 
        of Lemma~\ref{lem:berm-estimates}.  
Thus both branches of the corrected recursion \eqref{eq:corrected-f} belong to $\mathcal K_\beta$.  
Their maximum again has at most linear growth and preserves the same lower-slope bound because, 
        for arbitrary real numbers $a_1,a_2,b_1,b_2$,
        \begin{align*}
                    \max\{a_1,b_1\}-\max\{a_2,b_2\}\ge\min\{a_1-a_2,b_1-b_2\}.
        \end{align*}
Hence $f_n^{[k],h}\in\mathcal K_\beta$, proving \eqref{eq:berm-slope-bound} by backward induction.

Fix first an aligned initial time $t_*$, so $(T-t_*)/\delta\in\mathbb Q$.  
The weighted-uniform convergence in Theorem~\ref{thm:berm-convergence}, 
        applied to the refining aligned grids based at $t_*$, implies pointwise convergence 
        of the Bermudan marginal values to $f_\delta^{[k]}(t_*,\cdot)$.  
Passing to the limit in \eqref{eq:berm-slope-bound} gives \eqref{eq:continuous-slope-bound} at $t_*$.  
In particular, every deterministic deadline is covered because $(T-d_j)/\delta=j$.

Now let $t$ be a non-deadline time.  
Choose aligned times $t_\ell\downarrow t$ that remain in the same open deadline strip.  
Theorem~\ref{thm:basic-properties} gives stripwise continuity of $V^{[k]}$.  
If $t+\delta>T$, then the delayed term is identically zero in a right-neighborhood of $t$.  
If $t+\delta\le T$, then, because $t$ is not a deadline, 
        the shifted times $t_\ell+\delta$ remain for all sufficiently large $\ell$ 
        in the same open deadline strip of the lower-level problem as $t+\delta$.  
Dominated convergence, using the common linear-growth bound and the finite-horizon moment estimate,
        therefore gives continuity of
        \begin{align*}
                    \Psi_\delta^{[k-1]}(t,\cdot) =\Ps_\delta(V^{[k-1]}(t+\delta,\cdot))
        \end{align*}
        along this sequence.  
Hence $f_\delta^{[k]}(t_\ell,z)\to f_\delta^{[k]}(t,z)$ for each fixed $z\in I$.  
Applying this for $z=x,y$ and passing to the limit proves \eqref{eq:continuous-slope-bound} at $t$.  
At $t=T$, the delayed term is zero and $f_\delta^{[k]}(T,\cdot)=g\in\mathcal K_\beta$, 
        so the assertion is immediate.
\end{proof}
\begin{corollary}\label{cor:put-type-SC}
Assume the hypotheses of Theorem~\ref{thm:berm-slope-transfer}.  
Suppose that for some $\kappa\in I$ and $\beta>0$,
        \begin{align*}
                    g(x)=\beta(\kappa-x)^+.
        \end{align*}
Fix $m,t$.  
If
        \begin{align*}
                    \Sset_t^{[m]}\cap(-\infty,\kappa)\ne\varnothing
        \end{align*}
        and
        \begin{align}\label{eq:no-contact-above-kink}
                    \Gamma^{[m]}(t,x)>0,\qquad x\ge\kappa,
        \end{align}
        then the stopping set is a single lower interval
        \begin{align*}
                    \Sset_t^{[m]}=I\cap(-\infty,b^{[m]}(t)]
        \end{align*}
        with $b^{[m]}(t)<\kappa$.
\end{corollary}
\begin{proof}
On $x<\kappa$, the reward is affine with slope $-\beta$, 
        so \eqref{eq:continuous-slope-bound} is exactly the relative-slope inequality \eqref{eq:slope-condition}.  Theorem~\ref{prop:slope-SC} then applies, with \eqref{eq:no-contact-above-kink} 
        excluding a second stopping component above the payoff kink.
\end{proof}

\begin{corollary}\label{cor:put-type-simultaneous}
Assume Assumptions~\ref{ass:basic}, \ref{ass:shape}, and \ref{ass:DSC}, 
        and let $g(x)=\beta(\kappa-x)^+$ with $\beta>0$ and $\kappa\in I$.  
Fix $m,t$.  If
        \begin{align*}
                    \Sset_t^{[m]}\cap(-\infty,\kappa)\ne\varnothing,\qquad
                    \Gamma^{[m]}(t,x)>0\quad(x\ge\kappa),
        \end{align*}
        then
        \begin{align*}
                    \Sset_t^{[m]}=I\cap(-\infty,b^{[m]}(t)]\qquad\text{for some }b^{[m]}(t)<\kappa.
        \end{align*}
\end{corollary}

\begin{proof}
Theorem~\ref{prop:simultaneous-put-induction} implies Assumption~\ref{ass:MC}.  
Theorem~\ref{thm:berm-slope-transfer} therefore gives the continuous lower-slope estimate, 
        and Corollary~\ref{cor:put-type-SC} applies.
\end{proof}

\begin{remark}[Relation with the Black--Scholes American put]\label{rem:BS-SC}
For the Black--Scholes put, $g(x)=(K-x)^+$, $X_h^x=xR_h$, and
        \begin{align*}
                    \E[\e^{-rh}R_h]=1.
        \end{align*}
Hence Assumption~\ref{ass:DSC} holds with equality and $\beta=1$.  
Lemma~\ref{lem:NEK} and Theorem~\ref{prop:simultaneous-put-induction} therefore apply: 
	on every aligned grid the one-step exercise 
        premium vanishes for $x\ge K$ and is nonincreasing, 
        so Assumption~\ref{ass:MC} is a conclusion rather than an independent input in this model.  
This is the simultaneous induction of the companion American-put analysis \cite{AnoPut}, 
        where the grids are taken with $N\ge2$.  
The companion analysis also proves a strict waiting-loss estimate that implies 
	$\Gamma^{[m]}(t,x)>0$ for $t<T$ and $x\ge K$.  
Corollary~\ref{cor:put-type-simultaneous} therefore recovers the one-sided exercise region in that model.  
The point of the present formulation is to display exactly which pieces of that proof are 
        semigroup consequences and which are special to the put/Black--Scholes structure.
\end{remark}

\section{Optimal first-contact rules, boundary hitting, and smooth fit}\label{sec:hitting}
We construct the first-contact rule strip by strip, using the following
	identity to update the number of rights at each deadline.
\begin{lemma}\label{lem:stagewise-obstacle}
Let $1\le j\le m$.  
On every nonempty strip $(d_j,d_{j-1}]\cap[0,T]$,
        \begin{align}\label{eq:stagewise-obstacle}
                    g_\delta^{[m]}(s,x)=g_\delta^{[j]}(s,x),\qquad m\ge j,
        \end{align}
        and therefore, by Theorem~\ref{prop:stagewise},
        \begin{align}\label{eq:stagewise-contact}
                    \Sset_s^{[m]}=\Sset_s^{[j]},\qquad \Cset_s^{[m]}=\Cset_s^{[j]}.
        \end{align}
At a deadline $d_j\in[0,T)$,
        \begin{align}\label{eq:deadline-obstacle-level}
                    g_\delta^{[m]}(d_j,x)=g_\delta^{[j+1]}(d_j,x), \qquad m\ge j+1,
        \end{align}
        so that
        \begin{align}\label{eq:deadline-contact-level}
                    \Sset_{d_j}^{[m]}=\Sset_{d_j}^{[j+1]}.
        \end{align}
\end{lemma}
\begin{proof}
Take first $s\in(d_j,d_{j-1}]$.  
If $j=1$, then $s+\delta>T$ except possibly at the left endpoint, 
        which is not included, and hence every delayed term vanishes; 
        thus $g_\delta^{[m]}(s,\cdot)=g=g_\delta^{[1]}(s,\cdot)$.  
Suppose $j\ge2$.  
Then
	\begin{align*}
    		s+\delta\in(d_{j-1},d_{j-2}],
	\end{align*}
	with the obvious truncation at $T$.  
Since $m-1\ge j-1$, Theorem~\ref{prop:stagewise} gives
	\begin{align*}
    		V^{[m-1]}(s+\delta,\cdot)=V^{[j-1]}(s+\delta,\cdot).
	\end{align*}
Applying the discounted transition operator over the deterministic lag $\delta$
	 in the definition of $\Psi_\delta$ yields \eqref{eq:stagewise-obstacle}.  
Combining this with the corresponding stagewise identity for the values proves 
	\eqref{eq:stagewise-contact}.

At $s=d_j$, one has $d_j+\delta=d_{j-1}$.  
Theorem~\ref{prop:stagewise} gives
	\begin{align*}
    		V^{[m-1]}(d_{j-1},\cdot)=V^{[j]}(d_{j-1},\cdot),\qquad m\ge j+1,
	\end{align*}
	which proves \eqref{eq:deadline-obstacle-level}.  
The value identity
	$V^{[m]}(d_j,\cdot)=V^{[j+1]}(d_j,\cdot)$ from Theorem~\ref{prop:stagewise} 
	then gives \eqref{eq:deadline-contact-level}.
\end{proof}

The terminal reward of a strip is the value at the next deadline, 
	not necessarily the immediate-stopping reward there.
\begin{lemma}\label{lem:strip-snell-flat}
Under Assumptions~\ref{ass:basic} and \ref{ass:shape}, fix $k\ge2$ and a deterministic 
	starting point $(s,x)$ with $s<d_{k-1}$.  
Put
	\begin{align*}
    		d:=d_{k-1},\qquad \Lambda:=d-s>0.
	\end{align*}
For $0\le u\le \Lambda$, define the strip reward
	\begin{align}\label{eq:strip-reward}
		\widehat U_u:=
		\begin{cases}
			\e^{-ru}g_\delta^{[k]}(s+u,X_{s+u}),&0\le u<\Lambda,\\[1mm]
			\e^{-r\Lambda}V^{[k]}(d,X_d),&u=\Lambda,
		\end{cases}
	\end{align}
	and the discounted value process
	\begin{align}\label{eq:strip-value-process}
    		\widehat Z_u:=\e^{-ru}V^{[k]}(s+u,X_{s+u}),\qquad 0\le u\le \Lambda.
	\end{align}
Then $\widehat Z$ is the Snell envelope of $\widehat U$ on $[0,\Lambda]$.

Let
	\begin{align}\label{eq:strip-contact-time}
    		\eta:=\inf\big\{u\in[0,\Lambda):
   		 V^{[k]}(s+u,X_{s+u})=g_\delta^{[k]}(s+u,X_{s+u})\big\}\wedge \Lambda.
	\end{align}
For $0<\varepsilon<\Lambda$, put
	\begin{align*}
    		\eta_\varepsilon:=\eta\wedge(\Lambda-\varepsilon).
	\end{align*}
Then $(\widehat Z_{u\wedge\eta_\varepsilon})_{0\le u\le \Lambda}$ is 
	a uniformly integrable martingale and
	\begin{align}\label{eq:strip-martingale-eps}
    		V^{[k]}(s,x)=\E_{s,x}\!\left[\e^{-r\eta_\varepsilon}
    		V^{[k]}(s+\eta_\varepsilon,X_{s+\eta_\varepsilon})\right].
	\end{align}
Letting $\varepsilon\downarrow0$ gives
	\begin{align}\label{eq:strip-martingale-limit}
		V^{[k]}(s,x)&=\E_{s,x}\!\left[\e^{-r\eta}g_\delta^{[k]}(s+\eta,X_{s+\eta})
			\1_{\{\eta<\Lambda\}}\right]\nonumber\\
		&\quad+\E_{s,x}\!\left[\e^{-r\Lambda}V^{[k]}(d,X_d)\1_{\{\eta=\Lambda\}}\right].
	\end{align}
\end{lemma}
\begin{proof}
The exact dynamic-programming principle \eqref{eq:DPP}, 
	used with the deterministic intermediate time $d$, 
	says precisely that before $d$ the $k$-right problem is a one-stopping problem 
	whose running reward is $g_\delta^{[k]}$ and whose terminal reward at $d$ is 
	the continuation value $V^{[k]}(d,\cdot)$.  
Hence \eqref{eq:strip-value-process} is the Snell envelope of \eqref{eq:strip-reward}.

Under Assumptions~\ref{ass:basic} and \ref{ass:shape}, 
	the reward and value are continuous on the interior of the strip and have at most linear growth.  
The moment bound \eqref{eq:moment} therefore implies the class-$(D)$ property 
	on every compact subinterval of $[0,\Lambda)$.  
Since the filtration is Brownian, martingales have continuous versions.  
The standard Doob--Meyer description of the Snell envelope on $[0,\Lambda-\varepsilon]$ therefore gives
	\begin{align*}
    		\widehat Z_u=M_u-A_u, \qquad 0\le u\le \Lambda-\varepsilon,
	\end{align*}
	where $M$ is a uniformly integrable continuous martingale and $A$ is continuous, 
	predictable, nondecreasing, $A_0=0$, and satisfies the flat-off condition
	\begin{align*}
   		 \int_0^{\Lambda-\varepsilon} \1_{\{\widehat Z_u>\widehat U_u\}}\,\dd A_u=0.
	\end{align*}
See, for example, the standard Snell-envelope theory in \cite{ElKaroui,PeskirShiryaev}.  
By the definition of $\eta$, the strict inequality $\widehat Z_u>\widehat U_u$ holds for $0\le u<\eta$.  
If $\eta\le \Lambda-\varepsilon$, continuity of $\widehat Z-\widehat U$ gives contact at $\eta$ 
	and continuity of $A$ prevents an atom there.  
If $\eta>\Lambda-\varepsilon$, strict inequality holds throughout $[0,\Lambda-\varepsilon]$.  
In either case,
	\begin{align*}
    		A_{u\wedge\eta_\varepsilon}=0,\qquad 0\le u\le \Lambda,
	\end{align*}
	so that $\widehat Z_{u\wedge\eta_\varepsilon}=M_{u\wedge\eta_\varepsilon}$ is 
	a uniformly integrable martingale.  
Optional sampling at $\eta_\varepsilon$ yields \eqref{eq:strip-martingale-eps}.

It remains to pass to the strip endpoint.  
On $\{\eta<\Lambda\}$, for all sufficiently small $\varepsilon$ one has $\eta_\varepsilon=\eta$, 
	and continuity inside the strip gives
	\begin{align*}
    		V^{[k]}(s+\eta,X_{s+\eta})=g_\delta^{[k]}(s+\eta,X_{s+\eta}).
	\end{align*}
On $\{\eta=\Lambda\}$, one has $\eta_\varepsilon=\Lambda-\varepsilon$.  
Theorem~\ref{thm:basic-properties} gives left continuity of $V^{[k]}$ at $d$, 
	while $X$ has continuous paths, and hence
	\begin{align*}
    		\e^{-r(\Lambda-\varepsilon)} V^{[k]}(d-\varepsilon,X_{d-\varepsilon})
    		\longrightarrow
    		\e^{-r\Lambda}V^{[k]}(d,X_d)\qquad\text{a.s.}
	\end{align*}
The global Lipschitz reward and the finite number of remaining rights imply the linear-growth bound
	\begin{align*}
    		0\le V^{[k]}(u,y)\le C_k(1+|y|),
	\end{align*}
	for $0\le u\le T$.  
Together with \eqref{eq:moment}, this makes the family in \eqref{eq:strip-martingale-eps} uniformly integrable.  
Vitali's theorem therefore permits the limit $\varepsilon\downarrow0$ 
	and proves \eqref{eq:strip-martingale-limit}.
\end{proof}

\begin{theorem}[Optimal first stopping time, including deadline transmission]\label{thm:optimal-hitting}
Assume Assumptions~\ref{ass:basic} and \ref{ass:shape}.  
For every finite $m$, every $(t,x)\in[0,T]\times I$, define
	\begin{align}\label{eq:first-contact}
    		\tau_t^{[m]*}:=\inf\big\{u\in[0,T-t]:
   	 		V^{[m]}(t+u,X_{t+u})=g_\delta^{[m]}(t+u,X_{t+u})\big\},
	\end{align}
	with $\inf\varnothing:=T-t$.  
Then $\tau_t^{[m]*}$ is a stopping time and is an optimal first stopping time for the recursive problem:
	\begin{align}\label{eq:optimal-contact-value}
    		V^{[m]}(t,x)=\E_{t,x}\!\left[\e^{-r\tau_t^{[m]*}}
    		g_\delta^{[m]}(t+\tau_t^{[m]*},X_{t+\tau_t^{[m]*}})\right].
	\end{align}

If the sign condition \eqref{eq:sign-SC} holds at every time $s\in[t,T)$ 
	for the effective level $q_m(s)$ 
	(for instance under Assumption~\ref{ass:SC} at every effective level encountered), 
	then, with the convention of Remark~\ref{rem:extended-boundary},
	\begin{align}\label{eq:boundary-hitting}
    		\tau_t^{[m]*}=\inf\big\{u\in[0,T-t]:X_{t+u}\le b^{[m]}(t+u)\big\},
	\end{align}
	where the boundary at each deadline is the left-value boundary determined 
	by the max-type transmission condition.  
In particular, no continuity of $b^{[m]}$ at a feasibility deadline is required for optimality.
\end{theorem}
\begin{proof}
Reduce first to the effective number $k=q_m(t)$ of exercisable rights and induct on $k$.  
Inside a deadline strip, Lemma~\ref{lem:strip-snell-flat} gives martingale behavior 
	up to first contact or the next deadline $d=d_{k-1}$.  
On reaching $d$ without prior contact, the transmission condition reads
	\begin{align*}
 		V^{[k]}(d,X_d)=\max\{g_\delta^{[k]}(d,X_d),V^{[k-1]}(d,X_d)\}.
	\end{align*}
Stop at $d$ whenever the stopping branch attains the maximum, including a tie.  
On the strict continuation branch, stopping-set inclusion implies that 
	the lower-level problem is also in continuation.  
Restart that problem from $(d,X_d)$ and use its optimal first-contact rule.  
Stagewise compatibility identifies its future contacts with those of the original problem.  
Conditioning at $d$ and pasting the stopping times preserve the expected payoff 
	and give the global first-contact time.

The same stop-or-restart comparison applies when the initial time itself is a deadline.  
Only finitely many deadlines occur, so induction completes the construction.  
Under threshold geometry, contact is equivalent to boundary hitting, 
	using the left-value contact set at each deadline.  
This argument requires no continuity of the boundary across a deadline.  
The full proof, including the stopping-time and conditional-restart arguments, 
	is in Appendix~\ref{app:optimal-hitting}.
\end{proof}

\begin{remark}[Why the deadline argument is necessary]\label{rem:deadline-hitting}
At $d_j$ the value can jump to the right. 
Appendix~\ref{app:optimal-hitting} takes the martingale limit from the left 
	and uses the transmission condition
	to choose between immediate stopping and continuation with fewer rights.
\end{remark}
\begin{corollary}\label{cor:optimal-sequence}
Assume Assumptions~\ref{ass:basic} and \ref{ass:shape}; no threshold geometry is needed.  
(If the threshold representation holds, each first-contact time below is the first hitting time 
	of the corresponding boundary by \eqref{eq:boundary-hitting}.)  
Starting from $(t,x,m)$, define recursively the relative exercise times as follows.  
Put
	\begin{align*}
    		\tau_1^*:=\tau_t^{[m]*}.
	\end{align*}
If $t+\tau_i^*+\delta\le T$ and another right remains, set
	\begin{align}\label{eq:recursive-full-sequence}
    		s_i&:=t+\tau_i^*+\delta,\\
    		\tau_{i+1}^*&:=\tau_i^*+\delta+\tau_{s_i}^{[m-i]*} \big(X_{s_i}\big), \notag
	\end{align}
	where $\tau_{s_i}^{[m-i]*}(X_{s_i})$ denotes the optimal relative first-contact time 
	of the $(m-i)$-right problem started from the random state $(s_i,X_{s_i})$.  
If the next right is no longer feasible, the construction stops and the remaining stopping times 
	are set equal to $T-t$; 
	they are not counted in \eqref{eq:direct-value}.  
The resulting sequence is admissible and optimal for the direct problem \eqref{eq:direct-value}.
\end{corollary}
\begin{proof}
Theorem~\ref{thm:direct-recursive} identifies the direct and recursive values.  
Theorem~\ref{thm:optimal-hitting} gives
	\begin{align*}
		V^{[m]}(t,x)=\E_{t,x}\!\left[\e^{-r\tau_1^*}\left( g(X_{t+\tau_1^*})
 			+\Psi_\delta^{[m-1]}(t+\tau_1^*,X_{t+\tau_1^*})\right)\right].
	\end{align*}
On the event $\{t+\tau_1^*+\delta\le T\}$, the definition of $\Psi_\delta^{[m-1]}$ 
	and the strong Markov property at the stopping time $t+\tau_1^*+\delta$ identify 
	the second term with the optimally managed $(m-1)$-right problem started from
	\begin{align*}
    		\big(t+\tau_1^*+\delta,\,X_{t+\tau_1^*+\delta}\big).
	\end{align*}
Theorem~\ref{thm:optimal-hitting} is valid also when this random restart time lands exactly 
	on a feasibility deadline, by Step~5 of the proof in Appendix~\ref{app:optimal-hitting}.  
The restart time $t+\tau_1^*+\delta$ is a stopping time, and Remark~\ref{rem:restart} 
	justifies evaluating the value function and applying the first-contact rule at the frozen restart point.  
Applying the theorem conditionally after the restart therefore produces the second stopping time 
	in \eqref{eq:recursive-full-sequence}.  
Iterating the tower property and the strong Markov property yields the sum 
	of the discounted rewards of the recursively constructed sequence.  
Consecutive counted stops are separated by at least $\delta$ by construction, 
	and the recursion terminates after at most $m$ exercises.  
Its expected payoff is $V^{[m]}(t,x)=V_{\mathrm{dir}}^{[m]}(t,x)$, so the sequence is optimal.
\end{proof}

\begin{theorem}[Optimal threshold rule for put-type rewards]\label{thm:optimal-threshold-put}
Fix a finite $m\ge1$. 
Assume Assumptions~\ref{ass:basic}, \ref{ass:shape},
	and \ref{ass:DSC}. Let $g(x)=\beta(\kappa-x)^+$ with $\beta>0$ and $\kappa\in I$.
For every $1\le k\le m$ and $s\in[0,T)$, assume additionally that
	\begin{align}
 		\Sset_s^{[k]}\cap(-\infty,\kappa)&\ne\varnothing,
			\label{eq:threshold-rule-nonempty}\\
		 \Gamma^{[k]}(s,x)&>0\quad\text{for all }x\in I\cap[\kappa,\infty).
			\label{eq:threshold-rule-strict}
	\end{align}
Then there are unique boundaries $b^{[k]}(s)\in I$, $b^{[k]}(s)<\kappa$,
	such that, for $x\in I$ and $s<T$,
	\begin{align}\label{eq:threshold-rule-contact}
 		V^{[k]}(s,x)=g_\delta^{[k]}(s,x)&\quad\Longleftrightarrow\quad
 			f_\delta^{[k]}(s,x)=\beta(\kappa-x)^+\nonumber\\
 			&\quad\Longleftrightarrow\quad x\le b^{[k]}(s).
	\end{align}
They satisfy $b^{[k-1]}(s)\le b^{[k]}(s)$ for $2\le k\le m$.

For $(t,x)\in[0,T]\times I$, define the relative stopping time
	\begin{align}\label{eq:optimal-threshold-rule}
		\tau_*^{[k]}(t,x) :=\inf\big\{u\in[0,T-t):
 		X_{t+u}^{t,x}\le b^{[k]}(t+u)\big\}\wedge(T-t),
	\end{align}
	where $\inf\varnothing:=+\infty$. 
It is optimal for the recursive $k$-right problem and, writing $\tau_*:=\tau_*^{[k]}(t,x)$, satisfies
	\begin{align}\label{eq:optimal-threshold-payoff}
 		V^{[k]}(t,x)=\E_{t,x}\!\left[\e^{-r\tau_*}
 		g_\delta^{[k]}(t+\tau_*,X_{t+\tau_*}^{t,x})\right].
	\end{align}
At each feasibility deadline, $b^{[k]}$ is defined from the actual deadline
	contact set governed by the max-type transmission condition. 
If there is no earlier contact, the rule stops at $T$, where every state is in contact.
Restarting the rule after each refractory period with one fewer right, as in
	Corollary~\ref{cor:optimal-sequence}, gives an optimal sequence for the direct
	$m$-right problem.

Assumption~\ref{ass:MC} is not a separate hypothesis here: for this reward it follows from
	Theorem~\ref{prop:simultaneous-put-induction}. 
No boundary regularity assumption is needed here.
\end{theorem}

\begin{proof}
Theorem~\ref{prop:simultaneous-put-induction} gives Assumption~\ref{ass:MC}, and
	Theorem~\ref{thm:berm-slope-transfer} then yields the lower-slope bound with
	constant $\beta$ at every level $k\le m$ and every time, including the actual
	deadline values. 
Since $g$ has slope $-\beta$ below $\kappa$, Corollary~\ref{cor:put-type-SC}, with
	\eqref{eq:threshold-rule-nonempty}--\eqref{eq:threshold-rule-strict}, gives
	a unique lower boundary strictly below $\kappa$.
Lemma~\ref{lem:marginal-contact} gives \eqref{eq:threshold-rule-contact},
	and Theorem~\ref{thm:set-nesting} gives the boundary ordering.

Before maturity, \eqref{eq:threshold-rule-contact} identifies the hitting set
	in \eqref{eq:optimal-threshold-rule} with the contact set in
	\eqref{eq:first-contact}. 
At maturity,
	$V^{[k]}(T,\cdot)=g=g_\delta^{[k]}(T,\cdot)$, so capping the pre-maturity
	hitting time at $T-t$ gives exactly $\tau_t^{[k]*}$ from
	Theorem~\ref{thm:optimal-hitting}. 
That theorem proves both the stopping-time
	property and \eqref{eq:optimal-threshold-payoff}, including at deadlines.
Corollary~\ref{cor:optimal-sequence} proves the optimality of the recursively
	constructed full sequence. 
\end{proof}

Smooth fit requires local conditions beyond those for first-contact optimality.
We use a one-sided boundary bound, derived under additional hypotheses
	in Section~\ref{sec:finite-regularity}. For general results on boundary
	regularity see De Angelis~\cite{DeAngelis2015}.
\begin{lemma}\label{lem:immediate-downcrossing}
Fix $t<T$ and $b\in\operatorname{int}(I)$.  
Suppose
	\begin{align*}
    		\sigma(b)\neq0.
	\end{align*}
Then, for the diffusion started from $X_t=b$,
	\begin{align}\label{eq:immediate-downcrossing}
    		\PP_{t,b}\!\left(\inf\{u>0:X_{t+u}<b\}=0\right)=1.
	\end{align}
Equivalently, for every $\varepsilon>0$,
	\begin{align}\label{eq:negative-excursion-eps}
    		\inf_{0<u\le\varepsilon}\bigl(X_{t+u}^{t,b}-b\bigr)<0\qquad\text{a.s.}
	\end{align}
\end{lemma}
\begin{proof}
Because $\mu$ and $\sigma$ are continuous and $\sigma(b)\neq0$, 
	choose $\gamma>0$ and constants $C_\mu<\infty$, $c>0$ such that
	\begin{align*}
    		[b-\gamma,b+\gamma]\subset I,\qquad |\mu(y)|\le C_\mu,
   		 \qquad |\sigma(y)|\ge c,\quad |y-b|\le\gamma.
	\end{align*}
Let
	\begin{align*}
    		\zeta:=\inf\{u>0:|X_{t+u}^{t,b}-b|\ge\gamma\}.
	\end{align*}
Path continuity gives $\zeta>0$ almost surely.  
Up to $\zeta$ write
	\begin{align*}
		X_{t+u}^{t,b}-b&=A_u+M_u,\\
		A_u&:=\int_0^{u\wedge\zeta}\mu(X_{t+v}^{t,b})\,\dd v,\\
		M_u&:=\int_0^{u\wedge\zeta}\sigma(X_{t+v}^{t,b})\,\dd B_{t+v}.
	\end{align*}
Then $|A_u|\le C_\mu u$ for $u<\zeta$.  
Since $\sigma$ is continuous on the same compact neighborhood, 
	there is also $C<\infty$ such that $|\sigma(y)|\le C$ there.  
Hence the quadratic variation of the local martingale is comparable with calendar time:
	\begin{align*}
    		c^2u\le \langle M\rangle_u=\int_0^{u\wedge\zeta}\sigma^2(X_{t+v}^{t,b})\,\dd v
    		\le C^2u,\qquad u<\zeta.
	\end{align*}
By the Dambis--Dubins--Schwarz theorem, $M_u=W_{\langle M\rangle_u}$ for a Brownian motion $W$.  
Brownian motion oscillates on both sides of zero immediately.  
More quantitatively, the law of the iterated logarithm at zero (see, e.g., \cite{KaratzasShreve}) gives
	\begin{align*}
    		\liminf_{q\downarrow0}\frac{W_q}{\sqrt{2q\log\log(1/q)}}=-1\qquad\text{a.s.}
	\end{align*}
Along $q=\langle M\rangle_u$, the ratio $q/u$ stays between $c^2$ and $C^2$ for $u<\zeta$.  
Hence
	\begin{align*}
    		\liminf_{u\downarrow0}\frac{M_u}{u}=-\infty\qquad\text{a.s.}
	\end{align*}  
Hence, almost surely, there are arbitrarily small $u<\zeta$ for which $M_u<-C_\mu u$.  
At each such time,
	\begin{align*}
    		X_{t+u}^{t,b}-b=A_u+M_u<0.
	\end{align*}
This proves \eqref{eq:immediate-downcrossing} and \eqref{eq:negative-excursion-eps}.
\end{proof}
\begin{lemma}\label{lem:tau-to-zero}
Fix a time $t<T$ that is not a feasibility deadline and suppose that the nondegenerate 
	lower-threshold representation holds on $[t,t+\rho]$ for some $\rho>0$ contained 
	in the same open deadline strip.  
Put
	\begin{align*}
    		b:=b^{[m]}(t)\in\operatorname{int}(I),
	\end{align*}
	and assume the one-sided local linear boundary bound
	\begin{align}\label{eq:local-boundary-no-down}
    		b^{[m]}(t+u)\ge b-C_bu, \qquad 0\le u\le\rho,\quad C_b\ge0.
	\end{align}
If $\sigma(b)\neq0$, then, for $x>b$, the local boundary-hitting time
	\begin{align*}
   		 \varpi_x:=\inf\{u\in[0,\rho]:  X_{t+u}^{t,x}\le b^{[m]}(t+u)\},
    		\qquad \inf\varnothing:=\rho,
	\end{align*}
	satisfies
	\begin{align}\label{eq:tau-x-zero}
    		\varpi_x\longrightarrow0\qquad\text{in probability as }x\downarrow b.
	\end{align}
\end{lemma}
\begin{proof}
Fix $0<\varepsilon\le\rho$ and define
	\begin{align*}
    		Z_\varepsilon:= \inf_{0<u\le\varepsilon}\bigl(X_{t+u}^{t,b}-b+C_bu\bigr).
	\end{align*}
The proof of Lemma~\ref{lem:immediate-downcrossing} applies after adding the bounded linear 
	drift $C_bu$: its martingale term satisfies $\liminf_{u\downarrow0}M_u/u=-\infty$.  
Hence $Z_\varepsilon<0$ almost surely.  
Let $a>0$.  
If simultaneously
	\begin{align*}
    		Z_\varepsilon<-a, \qquad\sup_{0\le u\le\varepsilon}|X_{t+u}^{t,x}-X_{t+u}^{t,b}|<a,
	\end{align*}
	then at some $u\le\varepsilon$ one has
	\begin{align*}
    		X_{t+u}^{t,x}<b-C_bu\le b^{[m]}(t+u),
	\end{align*}
	where the last inequality is \eqref{eq:local-boundary-no-down}.  
Therefore $\varpi_x\le\varepsilon$.  
Hence
	\begin{align*}
		\PP(\varpi_x>\varepsilon)&\le\PP_{t,b}(Z_\varepsilon\ge-a)
		+\PP\!\left(\sup_{0\le u\le\varepsilon}|X_{t+u}^{t,x}-X_{t+u}^{t,b}|\ge a\right).
	\end{align*}
The flow-stability estimate \eqref{eq:flow-stability} and Markov's inequality show that 
	the second term tends to zero as $x\downarrow b$ for fixed $a$.  
Thus
	\begin{align*}
    		\limsup_{x\downarrow b}\PP(\varpi_x>\varepsilon)
    			\le \PP_{t,b}(Z_\varepsilon\ge-a).
	\end{align*}
Let $a\downarrow0$.  
Since $Z_\varepsilon<0$ almost surely, the right-hand side tends to zero.  
Because $\varepsilon\in(0,\rho]$ is arbitrary, \eqref{eq:tau-x-zero} follows.
\end{proof}

The next estimate replaces any differentiability assumption on the stochastic flow.  
It is a direct consequence of the Lipschitz coefficients.
\begin{lemma}\label{lem:normalized-flow}
Under Assumption~\ref{ass:basic}, fix $T_0<\infty$ and $p\ge2$.  
For $x\neq y$ define, under the synchronous coupling,
	\begin{align*}
   		 Y_u^{x,y}:= \frac{X_{t+u}^{t,x}-X_{t+u}^{t,y}}{x-y},\qquad 0\le u\le T_0.
	\end{align*}
There exists $C_{p,T_0}<\infty$, independent of $x\neq y$, such that
	\begin{align}\label{eq:normalized-flow-moment}
   		 \E\!\left[\sup_{0\le u\le T_0}|Y_u^{x,y}|^p\right]\le C_{p,T_0},
	\end{align}
	and, for $0<h\le T_0\wedge1$,
	\begin{align}\label{eq:normalized-flow-small}
    		\E\!\left[\sup_{0\le u\le h}|Y_u^{x,y}-1|^p\right]\le C_{p,T_0}h^{p/2}.
	\end{align}
Consequently, if $x\downarrow b$, $\theta_x\le T_0$ are stopping times 
	with $\theta_x\to0$ in probability, then for every $1\le q<p$,
	\begin{align}\label{eq:normalized-random-time}
    		\frac{X_{t+\theta_x}^{t,x}-X_{t+\theta_x}^{t,b}}{x-b}
    		\longrightarrow1\qquad\text{in }L^q.
\end{align}
In particular, these random difference quotients are uniformly integrable.
\end{lemma}
\begin{proof}
Write
        \begin{align*}
                   \Delta_u:=X_{t+u}^{t,x}-X_{t+u}^{t,y}.
        \end{align*}
Define adapted difference quotients
	\begin{align*}
 		a_u&:= \begin{cases}
		 \displaystyle
		 \frac{\mu(X_{t+u}^{t,x})-\mu(X_{t+u}^{t,y})}{\Delta_u},&\Delta_u\neq0,\\[3mm]
 		0,&\Delta_u=0,
		 \end{cases}\nonumber\\
 		c_u&:=\begin{cases}
 		\displaystyle
 		\frac{\sigma(X_{t+u}^{t,x})-\sigma(X_{t+u}^{t,y})}{\Delta_u},&\Delta_u\neq0,\\[3mm]
 		0,&\Delta_u=0.
 		\end{cases}
	\end{align*}
By the Lipschitz condition, $|a_u|+|c_u|\le L$.  Dividing the SDE for $\Delta$ by $x-y$ gives
	\begin{align*}
    		Y_u^{x,y}=1+\int_0^u a_vY_v^{x,y}\,\dd v+\int_0^u c_vY_v^{x,y}\,\dd B_{t+v}.
	\end{align*}
The Burkholder--Davis--Gundy inequality followed by Gronwall's inequality yields 
	\eqref{eq:normalized-flow-moment}.  Applying the same estimates to $Y-1$ on $[0,h]$ gives
	\begin{align*}
		\E\!\left[\sup_{0\le u\le h}|Y_u^{x,y}-1|^p\right]
		&\le C\left(h^{p-1}\int_0^h\E|Y_v^{x,y}|^p\,\dd v
 		+\E\Big(\int_0^h|Y_v^{x,y}|^2\,\dd v\Big)^{p/2} \right)\nonumber\\
		&\le C_{p,T_0}(h^p+h^{p/2})\le C_{p,T_0}h^{p/2},
	\end{align*}
	which is \eqref{eq:normalized-flow-small}.

For the random-time statement, fix $1\le q<p$ and $0<\varepsilon\le T_0\wedge1$.  
Splitting according to $\{\theta_x\le\varepsilon\}$ and $\{\theta_x>\varepsilon\}$ 
	and using H\"older's inequality gives
	\begin{align*}
		\E|Y_{\theta_x}^{x,b}-1|^q&\le
		\E\!\left[\sup_{0\le u\le\varepsilon}|Y_u^{x,b}-1|^q\right]\nonumber\\
		&\quad+\left(\E\!\left[\sup_{0\le u\le T_0}|Y_u^{x,b}-1|^p\right]\right)^{q/p}
		\PP(\theta_x>\varepsilon)^{1-q/p}.
	\end{align*}
By \eqref{eq:normalized-flow-small}, the first term is bounded by $C\varepsilon^{q/2}$.  
By \eqref{eq:normalized-flow-moment}, the moment factor in the second term is bounded uniformly in $x$, 
	while $\PP(\theta_x>\varepsilon)\to0$.  
First let $x\downarrow b$ and then $\varepsilon\downarrow0$.  
This proves \eqref{eq:normalized-random-time}.  
The uniform $L^p$ bound also gives uniform integrability.
\end{proof}
\begin{theorem}[Smooth fit away from deadlines]\label{thm:smooth-fit}
Assume Assumptions~\ref{ass:basic} and \ref{ass:shape}.  
Fix $t<T$ that is not a feasibility deadline and suppose the nondegenerate lower-threshold representation of Theorem~\ref{thm:threshold} holds on a time-neighborhood of $t$.  Put
	\begin{align*}
    		b:=b^{[m]}(t)\in\operatorname{int}(I).
	\end{align*}
Assume:
\begin{enumerate}[label=(\alph*)]
    \item $g_\delta^{[m]}$ is differentiable in the space variable on a neighborhood of $(t,b)$ 
    		and $\partial_xg_\delta^{[m]}$ is continuous there;
    \item there are $\rho>0$ and $C_b\ge0$, with $[t,t+\rho]$ contained in the same open deadline strip, 
    		such that
    		\begin{align}\label{eq:smooth-fit-boundary-condition}
        		b^{[m]}(t+u)\ge b^{[m]}(t)-C_bu,\qquad 0\le u\le\rho;
    		\end{align}
    \item $\sigma(b)\neq0$.
\end{enumerate}
Then $V^{[m]}(t,\cdot)$ is differentiable at $b$ and
	\begin{align}\label{eq:smooth-fit}
    		V_x^{[m]}(t,b)=\partial_x g_\delta^{[m]}(t,b) =g'(b)+\partial_x\Psi_\delta^{[m-1]}(t,b),
	\end{align}
	where the last identity is understood whenever the two derivatives on the right are defined separately.  
No differentiability of $x\mapsto X^{t,x}$ as a stochastic flow is assumed.
\end{theorem}
\begin{proof}
Write $G:=g_\delta^{[m]}$ and $V:=V^{[m]}$.  Since $b$ belongs to the stopping set,
	\begin{align}\label{eq:smooth-fit-value-matching}
    		V(t,b)=G(t,b).
	\end{align}
Moreover, the threshold representation gives $V(t,y)=G(t,y)$ for $y<b$ sufficiently close to $b$.  
Hence the left derivative exists and
	\begin{align}\label{eq:smooth-fit-left}
    		D_x^-V(t,b)=G_x(t,b).
	\end{align}
It remains to identify the right derivative.

\medskip
\noindent\emph{Step 1: the easy lower bound from obstacle domination.}
For $x>b$, $V(t,x)\ge G(t,x)$ and \eqref{eq:smooth-fit-value-matching} imply
	\begin{align*}
    		\frac{V(t,x)-V(t,b)}{x-b}\ge\frac{G(t,x)-G(t,b)}{x-b}.
	\end{align*}
Therefore
	\begin{align}\label{eq:smooth-fit-liminf}
    		\liminf_{x\downarrow b} \frac{V(t,x)-V(t,b)}{x-b} \ge G_x(t,b).
	\end{align}
Notice that convexity of $V(t,\cdot)$ is not needed for this inequality.

\medskip
\noindent\emph{Step 2: vanishing of the optimal first-contact time.}
For $x>b$, let
	\begin{align*}
   		\widehat\tau_x :=\inf\{u\in[0,T-t]:V(t+u,X_{t+u}^{t,x})=G(t+u,X_{t+u}^{t,x})\}
	\end{align*}
	be the optimal first-contact time from Theorem~\ref{thm:optimal-hitting}.  
This time is optimal without any global threshold assumption.  
Let $\varpi_x$ be the local boundary-hitting time of Lemma~\ref{lem:tau-to-zero}. 
On $[t,t+\rho]$ the assumed threshold representation identifies every local boundary hit with contact.  
Therefore, for every $0<\varepsilon<\rho$,
	\begin{align*}
    		\{\widehat\tau_x>\varepsilon\}\subseteq\{\varpi_x>\varepsilon\}.
	\end{align*}
Assumptions (b)--(c) and Lemma~\ref{lem:tau-to-zero} now give
	\begin{align}\label{eq:smooth-fit-tau-zero}
    		\widehat\tau_x\to0  \qquad\text{in probability.}
	\end{align}
Thus only the \emph{local} threshold geometry near $(t,b)$ is used in the smooth-fit proof.

\medskip
\noindent\emph{Step 3: compare the two synchronously coupled initial states.}
Theorem~\ref{thm:optimal-hitting} gives
	\begin{align*}
    		V(t,x)=\E\!\left[ \e^{-r\widehat\tau_x}G(t+\widehat\tau_x,X_{t+\widehat\tau_x}^{t,x})  \right].
	\end{align*}
The same random time $\widehat\tau_x$ is an admissible stopping time for the process started from $b$, 
	although it need not be optimal there.  
Therefore
	\begin{align*}
    		V(t,b)\ge\E\!\left[\e^{-r\widehat\tau_x}G(t+\widehat\tau_x,X_{t+\widehat\tau_x}^{t,b})\right].
	\end{align*}
Subtracting and dividing by $x-b$ yields
	\begin{align}\label{eq:smooth-fit-upper-quotient}
		\frac{V(t,x)-V(t,b)}{x-b}&\le\E\!\left[\e^{-r\widehat\tau_x}
		\frac{G(t+\widehat\tau_x,X_{t+\widehat\tau_x}^{t,x})
		-G(t+\widehat\tau_x,X_{t+\widehat\tau_x}^{t,b})}{x-b}\right].
	\end{align}

\medskip
\noindent\emph{Step 4: convergence of the random difference quotient.}
Set
	\begin{align*}
    		Y_x:=\frac{X_{t+\widehat\tau_x}^{t,x}-X_{t+\widehat\tau_x}^{t,b}}{x-b}.
	\end{align*}
By Lemma~\ref{lem:normalized-flow}, together with \eqref{eq:smooth-fit-tau-zero},
	\begin{align}\label{eq:smooth-fit-Y-one}
    		Y_x\longrightarrow1\quad\text{in }L^q
	\end{align}
	for every finite $q\ge1$ after choosing the moment exponent $p>q$ in that lemma.  
In particular, $(Y_x)$ is uniformly integrable.

Also, $X_{t+\widehat\tau_x}^{t,b}\to b$ in probability by path continuity 
	and \eqref{eq:smooth-fit-tau-zero}.  
Furthermore,
	\begin{align*}
		|X_{t+\widehat\tau_x}^{t,x}-X_{t+\widehat\tau_x}^{t,b}|=|x-b|\,|Y_x|\to0
	\end{align*}
	in probability.  
Hence both random states in \eqref{eq:smooth-fit-upper-quotient} converge to $b$ in probability, 
	while $t+\widehat\tau_x\to t$ in probability.

On the event that $(t+\widehat\tau_x,X_{t+\widehat\tau_x}^{t,x},X_{t+\widehat\tau_x}^{t,b})$ lies 
	in the neighborhood from assumption (a), the fundamental theorem of calculus gives
	\begin{align*}
		&\frac{G(t+\widehat\tau_x,X_{t+\widehat\tau_x}^{t,x})
		-G(t+\widehat\tau_x,X_{t+\widehat\tau_x}^{t,b})}{x-b}\nonumber\\
		&\qquad=Y_x\int_0^1G_x\!\left(t+\widehat\tau_x,X_{t+\widehat\tau_x}^{t,b}
		 +\lambda\bigl(X_{t+\widehat\tau_x}^{t,x}-X_{t+\widehat\tau_x}^{t,b}\bigr)
			\right)\,\dd\lambda.
	\end{align*}
Continuity of $G_x$ and \eqref{eq:smooth-fit-Y-one} show that this converges in probability to $G_x(t,b)$.

It remains to justify convergence of expectations.  
Lemma~\ref{lem:berm-estimates} gives a global spatial-Lipschitz constant $L_m$ for $G=g_\delta^{[m]}$, 
	so for all $x>b$,
	\begin{align*}
		\left|\frac{G(t+\widehat\tau_x,X_{t+\widehat\tau_x}^{t,x})
		-G(t+\widehat\tau_x,X_{t+\widehat\tau_x}^{t,b})}{x-b}\right|\le L_m|Y_x|.
	\end{align*}
The right-hand side is uniformly integrable by Lemma~\ref{lem:normalized-flow}.  
Hence the family in \eqref{eq:smooth-fit-upper-quotient} is uniformly integrable.  
Since $\e^{-r\widehat\tau_x}\to1$ in probability, Vitali's theorem gives
	\begin{align}\label{eq:smooth-fit-limsup}
    		\limsup_{x\downarrow b}\frac{V(t,x)-V(t,b)}{x-b} \le G_x(t,b).
	\end{align}

Combining \eqref{eq:smooth-fit-liminf} and \eqref{eq:smooth-fit-limsup}, 
	the right derivative exists and equals $G_x(t,b)$.  
Together with \eqref{eq:smooth-fit-left}, this proves differentiability at the boundary and \eqref{eq:smooth-fit}.
\end{proof}

\begin{remark}[What is supplied by the coefficients]\label{rem:smooth-fit-coefficients}
Global Lipschitz coefficients suffice for Lemma~\ref{lem:normalized-flow},
	and $\sigma(b)\ne0$ ensures regularity for downward motion.
The boundary bound \eqref{eq:smooth-fit-boundary-condition} holds under local
	rightward monotonicity (nondecreasing, $C_b=0$) or local Lipschitz continuity
(Theorem~\ref{thm:finite-regularity-new}). Continuity alone is insufficient.
\end{remark}

\begin{remark}[Spatial differentiability of the obstacle]\label{rem:obstacle-smoothing}
The remaining assumption in Theorem~\ref{thm:smooth-fit} is the local $C^1$ regularity of $g_\delta^{[m]}$.  
Since
	\begin{align*}
    		g_\delta^{[m]}=g+\Psi_\delta^{[m-1]},\qquad
   		 \Psi_\delta^{[m-1]}(s,\cdot)=\Ps_\delta\big(V^{[m-1]}(s+\delta,\cdot)\big),
	\end{align*}
	the positive lag $\delta$ often supplies spatial smoothing.  
For example, whenever the fixed-lag transition semigroup has a transition density $p(\delta;x,y)$ 
	that is $C^1$ in $x$ and satisfies $\sup_{x\in K}\int_I|\partial_xp(\delta;x,y)|\,(1+|y|)\dd y<\infty$ 
	for every compact $K\subset I$, the linear growth of $V^{[m-1]}$ allows 
	differentiation under the integral sign.  
The stronger classical delayed-value regularity condition stated in Section~\ref{sec:qvi}, 
	and obtained under sufficient conditions in Section~\ref{sec:finite-regularity}, 
	contains the spatial regularity needed here, 
	but Theorem~\ref{thm:smooth-fit} itself does not require time differentiability 
	of $\Psi_\delta^{[m-1]}$.
\end{remark}

\begin{remark}[Why deadlines remain excluded]
The exclusion of deadlines is essential.  
At $d_j$ the terminal value of the preceding strip is a maximum of two functions, 
	and that maximum may have a spatial kink.  
Smooth fit should therefore not be imposed mechanically at a feasibility deadline.  
The local proof above deliberately chooses $\rho$ inside a single open deadline strip.
\end{remark}

\section{A sufficient-condition route to finite-level regularity}\label{sec:finite-regularity}
We derive delayed-value regularity recursively. 
The local time-comparison estimate remains a separate hypothesis even for smooth coefficients.
A first-moment bound for the mollified terminal generator alone cannot
	justify the required limit exchange.
\subsection{Coordinates and a local time-comparison condition}
Work on an open state interval on which $\sigma$ does not vanish.  
Changing the sign of the driving Brownian motion if necessary, take $\sigma>0$ on that interval.  
For this section assume that the coefficients are sufficiently smooth there, 
	for example $\mu,\sigma\in C^3_{\rm loc}$.  
The increasing Lamperti coordinate and its inverse are
	\begin{align}\label{eq:lamperti-new}
 		z=\chi(x):=\int_{x_0}^x\frac{\dd y}{\sigma(y)},\qquad x=\xi(z).
	\end{align}
Up to exit from the coordinate interval, $Y=\chi(X)$ has generator
	\begin{align*}
 		\mathscr L=\tfrac12\partial_{zz}+a(z)\partial_z,
 		\qquad a(z)=\left(\frac{\mu}{\sigma}-\frac{\sigma'}2\right)(\xi(z)).
	\end{align*}
On a compact state band $a'$ is bounded.  
For a regular time strip and exercise level $k$, put
	\begin{align*}
 		w_k(t,z)=\e^{-rt}\bigl(V^{[k]}-g_\delta^{[k]}\bigr)(t,\xi(z)),
 		\qquad \beta_k(t)=\chi(b^{[k]}(t)).
	\end{align*}
The deterministic discount is included so that the local equation has no killing term.  
When the obstacle is classical, its running term is
	\begin{align*}
		 M_k=(\partial_t+\mathscr L)\bigl[\e^{-rt}g_\delta^{[k]}(t,\xi(\cdot))\bigr],
 		\qquad (\partial_t+\mathscr L)w_k=-M_k
	\end{align*}
	in the continuation interior.  
The following formulation also applies to an abstract excess value $w$ with running term $M$.
\begin{assumption}[Localized time comparison]\label{ass:local-time-comparison}
For every compact time interval $J$ under consideration, choose
	\begin{align*}
		 t_-<\inf J\le\sup J<t_+<t_2,
 		\qquad [t_-,t_2]\text{ inside one open regular strip},
	\end{align*}
	and a finite band $L<R$ inside the coordinate interval.  
Throughout the full interval $[t_-,t_2]$, assume
	\begin{align}\label{eq:full-band-new}
		 L<\beta(s)<R,\qquad w(s,L)=0,\qquad \inf_{s\in[t_-,t_2]}w(s,R)>0.
	\end{align}
For a continuation starting point $(t,z)$ with $t\in J$ and $L<z<R$, let
	\begin{align*}
 		\tau_0&=\inf\{u\ge0:w(t+u,Y_u)=0\},\\
 		\rho_R&=\inf\{u\ge0:Y_u=R\},\qquad
 		\theta=\tau_0\wedge\rho_R\wedge(t_+-t),\\
 		A_R&=\{\theta=\rho_R<\tau_0\},\qquad
 		A_T=\{\theta=t_+-t<\tau_0\wedge\rho_R\}.
	\end{align*}
A tie between the spatial and time exits is included in $A_R$.  
We require finite measurable functions $F_-,F_+$ and a bounded measurable function $B$, 
	on the stopped continuation cylinder and its two exit faces, such that
	\begin{align}\label{eq:time-comparison-new}
		 F_-\le w_t\le F_+,\qquad |B|\le C_J,\qquad
 		|F_\pm|\le C_J\quad\text{on the two exit faces},
	\end{align}
	and
	\begin{align}\label{eq:aux-stopped-new}
 		F_\pm(t,z)=\E_z\!\left[\int_0^\theta B(t+u,Y_u)\dd u
  		+\1_{A_R\cup A_T}F_\pm(t+\theta,Y_\theta)\right].
	\end{align}
The inequalities are required at continuation points; 
	the stopped identities refer to the original local stopping problem.  
No boundary derivative or boundary Lipschitz property is part of this assumption.
\end{assumption}
The functions $F_\pm$ can be supplied by one-sided time-shift comparisons, 
	with $B=M_t$ when that calculation is justified.  
This is the role of the auxiliary time-derivative bounds in the positive-level method of De Angelis and Stabile~\cite{DeAngelisStabile2019}.  
Here \eqref{eq:time-comparison-new}--\eqref{eq:aux-stopped-new} are a separate sufficient condition; 
	we do not infer them from a kernel first-moment estimate. 
A stronger, sometimes convenient way to check them is to construct 
	a single bounded-face stopped representation for $w_t$, in which case $F_-=F_+=w_t$.

\begin{theorem}\label{prop:zero-time-trace}
Use the band, stopping time $\theta$, and exit events of
Assumption~\ref{ass:local-time-comparison}. 
Suppose $v=w_t$ belongs to $C^{1,2}$ in the continuation interior and satisfies
	\begin{align*}
 		(\partial_t+\mathscr L)v=-B
	\end{align*}
	there, with bounded continuous $B$. 
Suppose also that $v$ is bounded on the
	stopped continuation cylinder, tends to zero on approach from continuation
	to its stopping face, and has bounded continuous traces on the two exit
	faces, compatible at their intersections with the stopping face.
Then Assumption~\ref{ass:local-time-comparison} holds with $F_-=F_+=v$.
In particular, $B=M_t$ is admissible whenever differentiating the
	continuation equation in time is justified and $M_t$ is bounded continuous.
\end{theorem}
\begin{proof}
Exhaust the stopped continuation domain by relatively compact interior
	domains, and denote their exit times, capped at $\theta$, by
	$\theta_n\uparrow\theta$. Localized It\^o's formula gives
	\begin{align*}
 		v(t,z)=\E_z\left[\int_0^{\theta_n}B(t+u,Y_u)\dd u
                   +v(t+\theta_n,Y_{\theta_n})\right].
	\end{align*}
The boundedness assumptions permit dominated convergence. 
The terminal term tends to zero on the stopping face and to the stipulated trace on
	the exit faces. 
Hence
	\begin{align*}
 		v(t,z)=\E_z\left[\int_0^\theta B(t+u,Y_u)\dd u
       		+\1_{A_R\cup A_T}v(t+\theta,Y_\theta)\right],
	\end{align*}
	which is the required identity and gives
	\begin{align*}
		 |w_t(t,z)|\le C\{\E_z\theta+\PP_z(A_R)+\PP_z(A_T)\}.
	\end{align*}
No Lipschitz regularity of the stopping boundary is used.
\end{proof}
\begin{remark}[What still has to be verified]\label{rem:time-trace-scope}
The theorem assumes a bounded zero trace for $w_t$, not merely
	interior $C^{1,2}$ regularity of $w$. 
In the finite-level induction,
	\begin{align*}
 		M_k=-\e^{-rt}(A+\widehat\Lambda_{k-1}),\qquad
 		(M_k)_t=\e^{-rt}\{r(A+\widehat\Lambda_{k-1})
                         -\partial_t\widehat\Lambda_{k-1}\}
	\end{align*}
	gives a locally bounded weak time derivative from the lower-level
	time-Lipschitz estimate. 
This alone does not prove the zero trace or the classical hypotheses above. 
For a merely bounded measurable weak
	derivative, a corresponding weak-solution stopped representation needs
	its own justification. 
A possible independent route to the trace is
	continuous time differentiability at the stopping boundary via
	probabilistic regularity; see De Angelis and Peskir~\cite{DeAngelisPeskir2020}.
Its hypotheses must be checked for the recursive obstacle. 
Deriving the trace from the boundary Lipschitz conclusion being sought would be circular. 
Local nondegeneracy alone is not a verification of probabilistic regularity for a moving stopping set.
\end{remark}

\begin{theorem}\label{prop:green-time-trace}
Fix an open regular strip, a finite coordinate interval $(L,R)$, and an elapsed time $h_0>0$. 
Assume that all times below, with a small time-shift margin, stay in that strip. Set
	\begin{align*}
		 \rho=\inf\{s\ge0:Y_s\notin(L,R)\},\qquad \eta=\rho\wedge h_0.
	\end{align*}
Suppose the local excess DPP holds in the form
	\begin{align*}
 		w(t,z)=\sup_{\tau\le\eta}\E_z\left[
       		\int_0^\tau M(t+s,Y_s)\dd s+\1_{\{\tau=\eta\}}w(t+\eta,Y_\eta)\right],
	\end{align*}
	and first contact, capped at $\eta$, is optimal; denote this time by
	$\tau^\circ(t,z)$. 
Suppose $M$ is uniformly Lipschitz in time on the full
	rectangle, and $w$ is uniformly Lipschitz in time there, including its
	exit and terminal values. 
Assume $w_t$ exists in continuation.
If, for every continuation sequence $(t_n,z_n)\to(t_0,\beta(t_0))$
	with $L<\beta(t_0)<R$, the capped optimal times tend to zero in probability,
	then
	\begin{align*}
 		\lim_{\substack{(t,z)\to(t_0,\beta(t_0))\\w(t,z)>0}}w_t(t,z)=0.
	\end{align*}
This statement uses no Lipschitz assumption on $\beta$.
\end{theorem}
\begin{proof}
The spatial process is time homogeneous, so $\eta$ and the admissible
	set are the same at $t-h,t,t+h$. 
Use the rule $\tau^\circ=\tau^\circ(t,z)$, optimal at $t$, as a competitor at the other two times. 
If $C_M,C_w$ are the two time-Lipschitz constants, the DPP gives, for small $h>0$,
	\begin{align*}
 		\frac{w(t+h,z)-w(t,z)}h&\ge-D(t,z),\\
 		\frac{w(t,z)-w(t-h,z)}h&\le D(t,z),\\
 		D(t,z)&=C_M\E_z\tau^\circ+C_w\PP_z(\tau^\circ=\eta).
	\end{align*}
Since $w_t$ exists at continuation points, $|w_t|\le D$.
For the sequence in the statement, boundedness of $\tau^\circ_n\le h_0$
	gives $\E\tau^\circ_n\to0$. Furthermore, for any $0<q<h_0$,
	\begin{align*}
 		\PP(\tau^\circ_n=\eta_n)\le\PP(\tau^\circ_n\ge q)+\PP(\rho_n\le q).
	\end{align*}
The starting states stay a positive distance from $L,R$, and the
	coefficients are bounded on the band. 
Standard stopped small-time increment estimates give
	$\lim_{q\downarrow0}\sup_{n\text{ large}}\PP(\rho_n\le q)=0$.
First let $n\to\infty$, then $q\downarrow0$. 
Thus $D(t_n,z_n)\to0$.
The proof compares the original optimal rule, with no terminal
	mollification or exchange of singular-generator expectations.
\end{proof}
\begin{lemma}\label{lem:sqrt-green}
Suppose $\beta$ is continuous near $t_0$, the Lamperti drift is locally
	bounded, and there are $C,h>0$ such that
	\begin{align*}
		 \beta(t_0+s)\ge\beta(t_0)-C\sqrt{s},\qquad 0<s<h.
	\end{align*}
Then the contact-time convergence in
	Theorem~\ref{prop:green-time-trace} holds almost surely under the
	synchronous continuous-flow coupling. 
In particular, a continuous
	nondecreasing boundary satisfies this sufficient condition with $C=0$.
\end{lemma}
\begin{proof}
Starting at $\beta(t_0)$, the coordinate process satisfies
	$Y_s-\beta(t_0)=B_s+O(s)$ up to a local exit. 
The Brownian law of the
	iterated logarithm gives arbitrarily small positive times with
	$Y_s<\beta(t_0)-C\sqrt{s}\le\beta(t_0+s)$.
At each such time the point is strictly inside the stopping set.
Continuity of $\beta$ and of the synchronous flow implies that the
	same strict inequality holds for all sufficiently close starting
	points $(t_n,z_n)$ at that fixed elapsed time. 
Taking a countable sequence of these times decreasing to zero proves the claim.
No Lipschitz modulus of the boundary is used.
\end{proof}

\begin{remark}[Application audit for the recursive obstacle]\label{rem:recursive-trace-audit}
Theorem~15 of De Angelis and Peskir~\cite{DeAngelisPeskir2020} provides
	a finite-horizon time-contact result under probabilistic regularity,
	smooth-gain, generator-time-Lipschitz and integrability hypotheses.
It cannot simply be applied to the recursive obstacle on the entire
	horizon: deadline jumps violate its global smoothness premise, and a
	payoff kink also requires a separate argument. Nor does strong Feller
	regularity of the spatial diffusion make the time-space process strong Feller. 
The preceding local proof avoids both shortcuts.

On compact smooth-reward bands, the weak-source and lower-level analytic
	inputs can be used to supply the missing time-Lipschitz estimate;
	see Theorem~\ref{prop:obstacle-time-lip} below.
Contact-time convergence is still separate and must be verified without
	using the desired boundary Lipschitz conclusion.
\end{remark}

\begin{theorem}\label{prop:obstacle-time-lip}
Let $Q$ be an open rectangle compactly contained in a regular strip and
	in a nondegenerate Lamperti coordinate interval. 
Suppose $a\in C^2$, $w\ge0$ is continuous, $(\partial_t+\mathscr L)w$ is locally bounded in
	distributions, and
	\begin{align*}
 		(\partial_t+\mathscr L)w=-M\quad\hbox{in }\{w>0\}.
	\end{align*}
Suppose $M$ is locally parabolically H\"older continuous, with some
	exponent $0<\alpha<1$. 
Then $w\in W^{1,2}_{p,\rm loc}(Q)$ for every
	finite $p>1$, and, on every smaller rectangle,
	\begin{align*}
 		w_t,\ w_{zz}\in L^\infty.
	\end{align*}
In particular, the continuous representative of $w$ is uniformly
	Lipschitz in time on compact rectangles, without any regularity
	assumption on the free boundary.
\end{theorem}
\begin{proof}
Local parabolic $L^p$ estimates first give $W^{1,2}_{p,\rm loc}$ regularity. 
Sobolev level-set identities imply $w_t=w_z=w_{zz}=0$
	almost everywhere on $\{w=0\}$: use the first-order identity for the
	time derivative, and apply the spatial identity successively to $w$
	and $w_z$ on almost every time slice. 
Consequently
	\begin{align*}
 		(\partial_t+\mathscr L)w=-M\1_{\{w>0\}}
	\end{align*}
	almost everywhere on $Q$. 
This step uses the bounded distributional
	source to exclude a singular interface term; it does not use a boundary trace.

Choose $p>3$ large enough and use parabolic Sobolev embedding to obtain
	a locally parabolically H\"older representative of $w$. 
Put
	\begin{align*}
 		A_0(z)=\int_{z_*}^z a(y)\dd y,\qquad
 		U(s,z)=\e^{A_0(z)}w(-2s,z),\qquad
 		\widetilde M(s,z)=M(-2s,z).
	\end{align*}
Direct computation removes the drift and reverses time:
	\begin{align*}
 		(\partial_{zz}-\partial_s)U=f(s,z)\1_{\{U\ne0\}},\qquad
 		f=(a^2+a')U-2\e^{A_0}\widetilde M.
	\end{align*}
On a compact rectangle $f$ is parabolically H\"older continuous, possibly
	with a smaller positive exponent. 
A local solution $P$ of
	$(\partial_{zz}-\partial_s)P=f$ has bounded $P_{zz}$ and $P_s$ on smaller
	rectangles by interior Schauder estimates (extend $f$ with a cutoff
	before solving). 
The optimal-regularity theorem of Andersson, Lindgren
	and Shahgholian~\cite[Theorem~1]{AnderssonLindgrenShahgholian2013}
	therefore gives $U_{zz},U_s\in L^\infty_{\rm loc}$. 
Undoing the smooth change of variables gives the claimed bounds for $w$; the lower-order
	terms are locally bounded by the preceding Sobolev embedding.
The essential time-derivative bound gives a uniform time-Lipschitz
	estimate for almost every fixed $z$, and continuity extends that
	estimate to every $z$.
\end{proof}
\begin{corollary}\label{cor:recursive-time-contact}
At a fixed finite level $k$, work on bands strictly inside a regular
	strip where $g$ is smooth. 
Assume the weak-source input at level $k$,
	the delayed-value regularity and time-Lipschitz source bounds through
	level $k-1$, and the local excess DPP with optimal first contact.
Assume that capped contact times from all approaching continuation
	sequences tend to zero in probability at every stopping-boundary
	point of the band. 
Then
	\begin{align*}
 		(w_k)_t\longrightarrow0\quad\hbox{from continuation to the stopping boundary}.
	\end{align*}
Under the smooth local diffusion assumptions of this section,
Assumption~\ref{ass:local-time-comparison} follows, including when
	$(M_k)_t$ is only a bounded weak derivative. 
No boundary Lipschitz regularity is assumed in this conclusion.
\end{corollary}
\begin{proof}
The weak source and the classical local obstacle imply a locally
	bounded distributional source for $w_k$. 
The lower-level inputs give
	\begin{align*}
		 M_k=-\e^{-rt}(A+\widehat\Lambda_{k-1})
	\end{align*}
	with local parabolic H\"older continuity and uniform local time-Lipschitz
	continuity: its spatial first derivative is locally bounded by the
	kernel and reward assumptions. 
Theorem~\ref{prop:obstacle-time-lip}
	supplies the previously missing time-Lipschitz estimate for $w_k$ on
	slightly larger rectangles, including the localized exit values.
Theorem~\ref{prop:green-time-trace} now proves the zero trace.

For completeness, put $v=(w_k)_t$ in continuation and extend it as zero
	on the stopping face. 
Differentiating the interior equation in distributions gives
	\begin{align*}
		 (\partial_t+\mathscr L)v=-(M_k)_t.
	\end{align*}
The bound for $v$ and local parabolic $L^p$ estimates give
	$v\in W^{1,2}_{p,\rm loc}$ in continuation, for finite $p>3$.
The continuous representative agrees with the interior time derivative.
The It\^o formula for this Sobolev class, localized inside continuation,
	gives the identity in Theorem~\ref{prop:zero-time-trace} with
	$B=(M_k)_t$ represented by a bounded measurable function.
The time-derivative bound and zero trace permit dominated convergence
	as the interior stopping times increase to $\theta$. 
Values of $B$ on a time-space null set do not affect the time integral, by absolute
	continuity of the nondegenerate diffusion's transition laws and Fubini.
The exit faces have bounded traces, so $F_-=F_+=v$ verifies
	Assumption~\ref{ass:local-time-comparison}.
\end{proof}
\begin{remark}[The remaining geometric input]\label{rem:remaining-green-input}
The time-Lipschitz bound is thus a conclusion of the weak-source and
	local H\"older-running-term inputs, not an extra boundary hypothesis.
Contact-time convergence remains a separate geometric input.
Lemma~\ref{lem:sqrt-green} verifies it for continuous boundaries with
	the stated forward square-root lower bound, in particular for continuous
	nondecreasing boundaries. 
That modulus has not been proved here for
	every recursive diffusion-reward pair. 
Thus the corollary closes the
	time-comparison step for this explicitly stated boundary class, while
	the general finite-level theorem remains conditional. No argument is
	continued across a deadline or a payoff kink.
\end{remark}
\begin{theorem}\label{thm:localized-level-new}
Suppose $w$ is continuous and nonnegative on a neighborhood of the full rectangle 
	in \eqref{eq:full-band-new}, is nondecreasing in $z$, and has zero set $\{z\le\beta(t)\}$ within the band.  
Suppose the local excess-value DPP holds there, 
	$w\in C^{1,2}$ in the continuation interior, 
	and $u=w_z\in C^{1,2}_{\rm loc}$ there satisfies the spatially differentiated equation.  
Assume
	\begin{align}\label{eq:strict-running-new}
 		M_z\ge\alpha_J>0
	\end{align}
	on the rectangle, $a'$ is bounded there, and Assumption~\ref{ass:local-time-comparison} holds.  
Then $\beta$ is Lipschitz on $J$.  
In particular, if these conditions hold locally throughout an open strip, 
	then $\beta\in C^{0,1}_{\rm loc}$ on that strip.
\end{theorem}
\begin{proof}
Spatial monotonicity gives $u\ge0$.  
Unlike the constant-drift calculation, differentiation gives the additional zeroth-order term
	\begin{align*}
 		(\partial_t+\mathscr L)u+a'(z)u=-M_z.
	\end{align*}
Set $Z_s=\exp\{\int_0^s a'(Y_v)\dd v\}$.  
For $s\le t_+-t_-$, it is bounded above and below by positive constants depending only on the rectangle.  
Applying It\^o's formula to $Z_su(t+s,Y_s)$ in a small continuation cylinder 
	and using $u\ge0$ and \eqref{eq:strict-running-new} shows that $u>0$ in the continuation interior.  
The entire face $[t_-,t_+]\times\{R\}$ is a compact subset of that interior 
	by \eqref{eq:full-band-new}, so
	\begin{align*}
 		\kappa_J:=\inf_{s\in[t_-,t_+]}u(s,R)>0.
	\end{align*}
Start from a point with $w(t,z)=\varepsilon>0$.  
Define
	\begin{align*}
 		\tau_n=\inf\{s\ge0:w(t+s,Y_s)\le n^{-1}\},\qquad
 		\theta_n=\tau_n\wedge\rho_R\wedge(t_+-t),\quad n>\varepsilon^{-1}.
	\end{align*}
Continuity implies $\theta_n\uparrow\theta$.  
The compact positive-level cylinders stay in the continuation interior, 
	so It\^o's formula, followed by localization and nonnegativity of the terminal terms, gives
	\begin{align*}
 		u(t,z)\ge c\alpha_J\E_z\theta_n+c\kappa_J\PP_z(A_R\cap\{\rho_R<\tau_n\}).
	\end{align*}
Here $c>0$ is a lower bound for $Z$.  
Monotone convergence and Fatou's lemma yield
	\begin{align}\label{eq:denominator-new}
 		w_z(t,z)\ge c_J\{\E_z\theta+\PP_z(A_R)\}.
	\end{align}
This proof has not differentiated a terminal transmission value and has not used 
	any trace of $w_z$ on the stopping boundary.

Assumption~\ref{ass:local-time-comparison} gives
	\begin{align*}
 		|w_t(t,z)|\le C_J\{\E_z\theta+\PP_z(A_R)+\PP_z(A_T)\}.
	\end{align*}
Since $\eta_J:=t_+-\sup J>0$, $A_T\subset\{\theta\ge\eta_J\}$, and hence
	\begin{align}\label{eq:numerator-new}
 		|w_t(t,z)|\le C'_J\{\E_z\theta+\PP_z(A_R)\}.
	\end{align}
For $0<\varepsilon<\inf_{s\in[t_-,t_+]}w(s,R)$, continuity and strict positivity of $w_z$ 
	in the continuation part of the band give a unique positive level $\beta_\varepsilon(t)$ 
	with $w(t,\beta_\varepsilon(t))=\varepsilon$.  
The implicit-function theorem and \eqref{eq:denominator-new}--\eqref{eq:numerator-new} imply
	\begin{align*}
		 |\beta_\varepsilon'(t)|
		 =\left|\frac{w_t}{w_z}(t,\beta_\varepsilon(t))\right|\le C'_J/c_J.
	\end{align*}
The zero-set description implies $\beta_\varepsilon(t)\downarrow\beta(t)$ at each $t$.  
Passing to the limit in the Lipschitz inequality proves the claim 
	without assuming continuity of $\beta$ in advance.
\end{proof}
\subsection{The two localization safeguards and terminal smoothing}
There are two distinct safeguards in applying Theorem~\ref{thm:localized-level-new} to a max-type deadline problem.
\begin{enumerate}[label=(\Alph*)]
 	\item The band condition \eqref{eq:full-band-new} must hold up to the interior truncation time $t_2$, 
		not just on $J$.  In particular, the upper spatial face remains strictly in continuation 
		throughout the stopped problem.  
 		One does not assume monotonicity of the deadline excess trace $[V^{[k-1]}-g_\delta^{[k]}]^+$, 
		which does not follow from its max form.
 	\item A mollification of an interior terminal trace is used only to expand the terminal increment 
		of the original stopping rule.  If $H_n\to H$ uniformly on the relevant band, 
		choose $n=n(h)$ with $\|H_{n(h)}-H\|_\infty\le h^2$.  
		Replacing the two terminal evaluations changes a time difference quotient by at most $2h$.  
 		This does not authorize replacing the optimal rule by a rule for the mollified problem, 
		or passing the generator through expectations without an additional estimate.
\end{enumerate}

For example, suppose $V^{[k]}(t_2,\cdot)$ is convex and spatially Lipschitz 
	and the delayed part of the obstacle is spatially $C^2$ on a compact band where $g$ is smooth.  
In the coordinate $z$, its excess trace $H=w_k(t_2,\cdot)$ then satisfies
	\begin{align}\label{eq:terminal-measure-new}
 		\mathscr L H=\nu+q(z)\dd z,\qquad
 		\nu\ge0\text{ finite},\qquad q\in L^\infty.
	\end{align}
Indeed, under an increasing $C^2$ change of variable the convex second-derivative measure 
	contributes a positive measure, whereas the terms containing the bounded first derivative 
	and derivatives of $\xi$, and the smooth obstacle terms, have bounded densities.  
This argument needs convexity preservation as an additional input; it is not a consequence 
	of the basic diffusion assumptions.

For local mollifications, boundedness of $a,a'$ and $H'$ gives a bounded commutator:
	\begin{align*}
 		\mathscr L H_n=\nu*\varrho_n+q_n,\qquad\sup_n\|q_n\|_\infty<\infty
	\end{align*}
	on a slightly smaller band.  
A compactly supported extension supplies the same local calculation for kernel estimates.  
Bounds on a transition density at positive times give uniform first-moment bounds for the convolved finite measure.  
They do not, in general, give uniform integrability of the random terminal generators.

\begin{example}[A first-moment bound is insufficient]\label{ex:UI-new}
Let $H(z)=|z|$, $\mathscr L=\tfrac12\partial_{zz}$, 
	and let $\varrho_n$ be smooth compactly supported approximate identities.  
Then $\mathscr L(H*\varrho_n)=\varrho_n$.  
If $Y_s$ has a continuous density $p_s$ with $p_s(0)>0$, then
	\begin{align*}
 		\varrho_n(Y_s)\longrightarrow0\quad\text{a.s.},\qquad
 		\E[\varrho_n(Y_s)]\longrightarrow p_s(0)>0.
	\end{align*}
Thus the nonnegative variables are bounded in $L^1$ but are not uniformly integrable.  
Replacing $|z|$ by $z^+$ gives a nondecreasing example with the same obstruction, up to a constant factor.  
A cutoff equal to one near zero makes either example local without changing this conclusion.  
Consequently, \eqref{eq:terminal-measure-new} and a positive-time kernel bound alone do not establish Assumption~\ref{ass:local-time-comparison}.  
One must prove the required time comparisons directly, 
	or justify their terminal terms by a suitable occupation/local-time or stronger integrability argument.
\end{example}
\subsection{Weak sources and kernel inputs}
We use $\Lambda_\delta^{[k]}$ for a delayed generator source; the symbol $\Gamma^{[k]}$ 
	already denotes the contact gap in \eqref{eq:Gamma-gap}.  
This distinction prevents the two roles from being confused.
\begin{assumption}[Weak-source and fixed-lag inputs]\label{ass:weak-kernel-new}
Fix a finite level $m$.  
For this sufficient-condition route, assume $g$ is bounded, and assume the coordinate 
	\eqref{eq:lamperti-new} is available on the interior state space, with image $\mathcal I=\chi(\operatorname{int}I)$.  
The diffusion started in $\operatorname{int}I$ remains there, and the transformed kernel has 
	full discounted mass $\int_{\mathcal I}K_\delta(z,y)\dd y=\e^{-r\delta}$.  
The following properties hold through level $m$.
\begin{enumerate}[label=(\roman*)]
 	\item Away from its feasibility deadlines the value has a bounded nonnegative weak source:
 		\begin{align}\label{eq:weak-source-new}
 			 -(\partial_t+\Lcal-r)V^{[k]}=a^{[k]},\qquad 0\le a^{[k]}\le A_k,
		 \end{align}
		 in distributions.  
		 The bounds $A_k<\infty$ may depend on $k$.
 	\item The fixed-lag discounted semigroup in the $z$ coordinate has a density
 		\begin{align*}
  			(\mathscr P_\delta F)(z)=\int_{\mathcal I}F(y)K_\delta(z,y)\dd y.
 		\end{align*}
		 Its first three $z$ derivatives, as well as the kernel itself, are continuous as maps into 
		 $L^1(\mathcal I)$ on compact $z$ intervals.  
 		The kernel is jointly continuous.  
		In addition,
 		\begin{align}\label{eq:kernel-uniform-new}
  			\sup_{z\in\mathcal I,\ y\in C}K_\delta(z,y)<\infty
 		\end{align}
 		for every compact $C\Subset\mathcal I$.
 	\item Weak semigroup commutation is valid on delayed open strips:
 		\begin{align}\label{eq:weak-commute-new}
 			(r-\partial_t-\mathscr L)\widehat\Psi_k(t,z)
 			 =\mathscr P_\delta\widehat a^{[k]}(t+\delta,\cdot)(z),
 		\end{align}
 		where $\widehat\Psi_k(t,z)=\Psi_\delta^{[k]}(t,\xi(z))$ and
 		$\widehat a^{[k]}(s,z)=a^{[k]}(s,\xi(z))$.  
 		This identity is required only when $t+\delta<T$ and the shifted time avoids a deadline.  
 		For $t>T-\delta$ the delayed value and source are zero.
 	\item There is a continuous strictly positive function $\kappa_\delta(z,c)$ such that 
		for every bounded nonnegative nonincreasing $F$ on $\mathcal I$ with a downward 
		jump of size $j>0$ at $c\in\mathcal I$,
		 \begin{align}\label{eq:strict-kernel-new}
 			 -\partial_z\mathscr P_\delta F(z)\ge j\kappa_\delta(z,c).
 		\end{align}
\end{enumerate}
The delayed deadline set at level $k$ is
	\begin{align*}
 		\mathcal E_k=\{T-j\delta:1\le j\le k\}\cap[0,T).
	\end{align*}
No part of \eqref{eq:weak-commute-new} removes the distributional atoms at these times.
\end{assumption}
\begin{remark}[How these inputs can be checked]\label{rem:weak-check-new}
The weak-source condition is independent of boundary regularity.  
A useful starting estimate is
	\begin{align*}
 		g-\Ps_hg\le Ch\quad\text{for small }h>0.
	\end{align*}
The corrected Bermudan recursion then gives, at non-deadline nodes,
	\begin{align*}
 		0\le e_n^{[k],h} \le Ch+\Ps_\delta e_{n+N}^{[k-1],h}
			 \le Ch\sum_{i=0}^{k-1}\e^{-ri\delta}.
	\end{align*}
The first upper bound follows from $f_{n+1}^{[k],h}\ge g$ and \eqref{eq:exercise-premium-positive-part}; 
	the second follows by induction.  
If a shifted node is a lower-level deadline, the original node is also excluded.  
Passing these bounds to a weak source requires an adjoint-semigroup consistency 
	argument and control of its spatial tails.  
Commutation in \eqref{eq:weak-commute-new} likewise requires the corresponding distributional domain 
	or kernel integration-by-parts justification.  
These analytic requirements are included explicitly in Assumption~\ref{ass:weak-kernel-new}, 
	rather than inferred from pointwise smoothing alone.

For a constant-drift coordinate process with unit volatility, the kernel is
	\begin{align*}
 		K_\delta(z,y)=\e^{-r\delta}(2\pi\delta)^{-1/2}
   		\exp\!\left[-\frac{(y-z-a\delta)^2}{2\delta}\right].
	\end{align*}
Integration by parts against the positive measure $-\dd F$ gives
	$-\partial_z\mathscr P_\delta F(z)=\int K_\delta(z,y)(-\dd F(y))$.
Thus \eqref{eq:strict-kernel-new} holds with $\kappa_\delta=K_\delta$ on $\mathcal I=\R$.  
For a nonconstant drift, order preservation alone does not give this quantitative derivative bound; 
	it must be verified for the relevant kernel or by a separate flow estimate.
\end{remark}
\Needspace{10\baselineskip}
\subsection{Explicit kernel verification and its limitations}\label{sec:model-checks}
\begin{theorem}\label{prop:OU-kernel}
For $\dd Y_s=\kappa(\vartheta-Y_s)\dd s+\dd B_s$, $\kappa>0$, set
	\begin{align*}
 		m_\delta(z)=\vartheta+(z-\vartheta)\e^{-\kappa\delta},\qquad
 		q_\delta=\frac{1-\e^{-2\kappa\delta}}{2\kappa}.
	\end{align*}
The discounted kernel is
	\begin{align*}
 		K_\delta(z,y)=\frac{\e^{-r\delta}}{\sqrt{2\pi q_\delta}}
 		\exp\left[-\frac{(y-m_\delta(z))^2}{2q_\delta}\right].
	\end{align*}
It has full discounted mass, satisfies the kernel continuity and derivative
	conditions of Assumption~\ref{ass:weak-kernel-new}(ii), and satisfies
	\eqref{eq:strict-kernel-new} with
	$\kappa_\delta(z,c)=\e^{-\kappa\delta}K_\delta(z,c)$.
\end{theorem}
\begin{proof}
The Gaussian formula gives the mass, joint continuity, uniform kernel
bound, and $L^1$ continuity of its first three $z$ derivatives.
Moreover, $\partial_zK_\delta=-\e^{-\kappa\delta}\partial_yK_\delta$.
For bounded nonnegative nonincreasing $F$, Stieltjes integration by parts yields
	\begin{align*}
 		-\partial_z\mathscr P_\delta F(z)=\e^{-\kappa\delta}\int_{\R}K_\delta(z,y)(-\dd F(y)).
	\end{align*}
An atom of mass $j$ at $c$ gives the claimed lower bound.
\end{proof}
\begin{example}[A reward-source obstruction for the OU model]\label{ex:OU-reward-source}
Kernel verification is not verification of all finite-level hypotheses.
On $\R$, the usual put $(K-z)^+$ is unbounded and therefore falls outside
	the bounded-reward route used here. 
For the bounded decreasing reward 
	$g(z)=(1+\e^z)^{-1}$ and centered OU drift $a(z)=-\kappa z$, 
	write $A=(r-\mathscr L)g$. 
As $z\to-\infty$,
	\begin{align*}
 	A(z)&=r+\e^z(\tfrac12-r-\kappa z)
                  +O((1+|z|)\e^{2z}),\\
 	A'(z)&=\e^z(\tfrac12-r-\kappa(z+1))
                  +O((1+|z|)\e^{2z})>0.
	\end{align*}
In contrast, $A(0)=r/2>0$ and $A'(0)=-r/4-1/16-\kappa/4<0$.
Thus a favorable local sign does not imply the nonincreasing-source
	condition on an entire lower interval. 
This is an obstruction to applying Theorem~\ref{thm:finite-regularity-new} to this pair, 
	not a counterexample to time comparison or to boundary regularity.
\end{example}

\begin{remark}[Exact transfer under a change of state variable]\label{rem:state-transfer}
Let $\dd S=rS\dd t+\sigma S\dd B$ and $X=\phi(S)$, where
	$\phi(s)=s+\varepsilon(1-\e^{-s})$, $s>0$, $0<\varepsilon<1$.
Writing $s=\phi^{-1}(x)$ gives
	\begin{align*}
 		\mu_X(x)=rs\phi'(s)+\tfrac12\sigma^2s^2\phi''(s),\qquad
 		\sigma_X(x)=\sigma s\phi'(s),\qquad g_X(x)=(K-\phi^{-1}(x))^+.
	\end{align*}
The coefficients are Lipschitz with linear growth on the positive half-line
	and admit Lipschitz extensions to $\R$; the transformed process remains positive.
The reward is bounded, nonincreasing and Lipschitz. 
Pathwise equality of the rewards of every admissible stopping sequence gives
	\begin{align*}
		 V_X^{[k]}(t,x)=V_S^{[k]}(t,\phi^{-1}(x)),\qquad
		 b_X^{[k]}(t)=\phi(b_S^{[k]}(t))
	\end{align*}
	whenever the original boundary exists. 
Also $\chi_X(\phi(s))=\sigma^{-1}\log s+C$.
Consequently a time-comparison condition already proved in the original
	Lamperti problem transfers exactly. 
This is a transfer statement, not an independent proof of that condition: 
	the transformed Lamperti drift is still constant. 
Neither this observation nor Theorem~\ref{prop:OU-kernel}
	removes the time-comparison hypothesis of the finite-level theorem.
\end{remark}
\subsection{Finite-level closure}
Let $I_-\subset\operatorname{int}I$ be a lower state interval on which $g$ is $C^3$, and set
	\begin{align*}
 		A(z):=((r-\Lcal)g)(\xi(z)),\qquad z\in\chi(I_-).
	\end{align*}
The letter $A$ here denotes a reward source, not a differential operator.  
We use it only in this section.
\begin{theorem}[Conditional finite-$m$ regularity induction]\label{thm:finite-regularity-new}
Assume the basic and shape assumptions and Assumption~\ref{ass:weak-kernel-new}.  
Suppose that the following additional conditions hold for a fixed finite $m$.
\begin{enumerate}[label=(\roman*)]
 	\item At every effective level $k\le m$, there is a nondegenerate lower stopping boundary contained in $I_-$.  
 		On compact time intervals in its main open strip, the boundary admits bands satisfying 
		\eqref{eq:full-band-new} inside $\chi(I_-)$.  
		The excess $w_k$ is spatially nondecreasing on these bands.  
 		Sign single crossing alone is not being substituted for this stronger monotonicity of the gap.
	 \item On $\chi(I_-)$, $A$ is bounded, nonnegative, nonincreasing, and sufficiently smooth locally.  
 		At the boundary points in each compact time interval, $A(\beta_k(t))$ has a strictly positive lower bound.  
		 The one-right boundary is locally Lipschitz on $(0,T)$.
	 \item For every $2\le k\le m$ with a nonempty main open strip, the original local excess problem satisfies 
	 	Assumption~\ref{ass:local-time-comparison} on the bands in (i).  
 		Whenever the delayed obstacle is $C^{1,2}$ with the spatial smoothness supplied by the kernel, 
		the continuation equation admits the spatial differentiation required in Theorem~\ref{thm:localized-level-new}.  
 		This is an interior regularity requirement, not a boundary trace assumption.
\end{enumerate}
Then for every $k\le m$ the value is $C^{1,2}$ in the continuation interior of each open regular strip, and
	\begin{align*}
 		b^{[k]}\in C^{0,1}_{\rm loc}((0,d_{k-1}))\quad\text{when }d_{k-1}>0.
	\end{align*}
The same regularity on later open strips follows by stagewise reduction.  
Furthermore, $\Psi_\delta^{[k]}\in C^{1,2}$ on every open component of $(0,T)\setminus\mathcal E_k$.  
Defining $\Lambda_\delta^{[0]}=0$, its generator source is
	\begin{align}\label{eq:source-recursion-new}
 		\Lambda_\delta^{[k]}(t,x) &:=(r-\partial_t-\Lcal)\Psi_\delta^{[k]}(t,x)\nonumber\\
 		&=\Ps_\delta\!\left[\bigl((r-\Lcal)g+\Lambda_\delta^{[k-1]}(t+\delta,\cdot)\bigr)
  			\1_{\{\cdot<b^{[k]}(t+\delta)\}}\right](x)
	\end{align}
	for $t<T-\delta$ away from delayed deadlines.  
The product is defined as zero outside the stopping interval, so no classical derivative of $g$ at a payoff kink is used.  
On each nonzero delayed strip, the source is strictly decreasing in the Lamperti coordinate and is locally Lipschitz in time, 	uniformly in that coordinate.  
Assumption~\ref{ass:R} is therefore a conclusion in this class.  
The conclusions are conditional on the time-comparison and weak-source inputs above; 
	they are not unconditional assertions for every It\^o diffusion.
\end{theorem}
\begin{proof}
\emph{Step 1: spatial smoothing and the one-right base.}
Boundedness of $g$ gives $0\le V^{[k]}\le k\|g\|_\infty$.  
The kernel assumptions and stripwise continuity therefore show that the first three spatial derivatives 
	of $\widehat\Psi_k$ are jointly continuous and locally bounded on delayed open strips.  
To see joint continuity, split a difference into a kernel difference in $L^1$ and an integral 
	against the fixed kernel; dominated convergence applies to the latter.  
The same argument applies to each derivative.

In a relatively compact continuation cylinder the local DPP identifies the value 
	with the solution of a homogeneous backward parabolic problem.  
Local ellipticity and smooth coefficients give interior $C^{1,2}$ regularity.  
At level one, the weak source is zero in continuation and equals $(r-\Lcal)g$ in the stopping interior.  
The assumed continuous one-right boundary has a graph of two-dimensional Lebesgue measure zero.  
Since \eqref{eq:weak-source-new} supplies a density with no singular spatial component, its uniqueness gives
	\begin{align*}
 		\widehat a^{[1]}(s,y)=A(y)\1_{\{y<\beta_1(s)\}}\quad\text{a.e.}
	\end{align*}
The function on the right is nonnegative and nonincreasing and has a positive downward jump at $\beta_1(s)$.  Commutation gives
	\begin{align*}
 		\widehat\Lambda_1(t,z):=\mathscr P_\delta[A(\cdot)\1_{\{\cdot<\beta_1(t+\delta)\}}](z).
	\end{align*}
The kernel is atomless and $\beta_1$ is continuous, so this is jointly continuous.  
From \eqref{eq:weak-commute-new},
	\begin{align}\label{eq:continuous-time-derivative-new}
		 \partial_t\widehat\Psi_1=(r-\mathscr L)\widehat\Psi_1-\widehat\Lambda_1
	\end{align}
	has a continuous representative.  
A continuous function with continuous distributional time derivative is classically differentiable in time, 
	giving $C^{1,2}$ regularity.  
By \eqref{eq:strict-kernel-new},
	\begin{align*}
 		-\partial_z\widehat\Lambda_1(t,z)
 		\ge A(\beta_1(t+\delta))\kappa_\delta(z,\beta_1(t+\delta))>0.
	\end{align*}
Finally, the change between two time arguments is an integral over the interval between their boundary positions.  Boundedness of $A$, \eqref{eq:kernel-uniform-new}, and local Lipschitz continuity of $\beta_1$ 
	give a time-Lipschitz bound uniform in $z$.

\emph{Step 2: the higher-level boundary.}
Suppose all conclusions hold through level $k-1$, and work in $(0,d_{k-1})$ if it is nonempty.  
There are no internal effective deadlines in this main strip.  
In a band from (i), write $\widehat\Lambda_{k-1}(t,z)=\Lambda_\delta^{[k-1]}(t,\xi(z))$.  
The classical delayed obstacle gives
	\begin{align*}
 		M_k(t,z)=-\e^{-rt}\bigl(A(z)+\widehat\Lambda_{k-1}(t,z)\bigr).
	\end{align*}
Since $A'\le0$ and the induction source has a strictly negative spatial derivative, 
	its quantitative kernel bound and compactness imply
	\begin{align*}
 		(M_k)_z=-\e^{-rt}(A'+\partial_z\widehat\Lambda_{k-1})\ge\alpha_{k,J}>0.
	\end{align*}
The induction time-Lipschitz bound also makes $(M_k)_t$ locally bounded almost everywhere.  
It\^o's formula for the classical obstacle subtracted from the DPP gives the local excess DPP 
	with running reward $M_k$.  
Condition (iii) supplies the time comparison, and Theorem~\ref{thm:localized-level-new} 
	now proves that $\beta_k$ is locally Lipschitz.  
Since $\xi$ is locally Lipschitz, so is $b^{[k]}=\xi\circ\beta_k$.

\emph{Step 3: identify the source before taking a time derivative.}
In continuation the weak source vanishes; in the stopping interior it equals the classical obstacle source.  
The continuous boundary graph has zero planar measure, 
	and the weak-source assumption rules out a singular measure on that graph.  Consequently
	\begin{align*}
		 \widehat a^{[k]}(s,y)=\bigl(A(y)+\widehat\Lambda_{k-1}(s,y)\bigr)
		 \1_{\{y<\beta_k(s)\}}\quad\text{a.e.}
	\end{align*}
On later strips this identity uses the lower effective level, whose value and obstacle coincide by 	Theorem~\ref{prop:stagewise} and Lemma~\ref{lem:stagewise-obstacle}.  
Applying \eqref{eq:weak-commute-new} proves \eqref{eq:source-recursion-new} first as a distributional identity.  
Atomlessness of the transition law, continuity of the boundary, 
	and dominated convergence then make its right-hand side continuous.  
Equation~\eqref{eq:continuous-time-derivative-new}, with level $k$, 
	proves the delayed $C^{1,2}$ assertion.  
This order avoids assuming the time differentiability that is being proved.

\emph{Step 4: propagate the quantitative inputs.}
Set
	\begin{align*}
 		F_k(s,y)=\bigl(A(y)+\widehat\Lambda_{k-1}(s,y)\bigr)\1_{\{y<\beta_k(s)\}}.
	\end{align*}
On the stopping interval its factors are bounded, nonnegative and nonincreasing, 
	and it is zero above that interval.  
Its downward jump is at least $A(\beta_k(s))>0$.  
The strict kernel condition gives
	\begin{align*}
		 -\partial_z\widehat\Lambda_k(t,z)\ge A(\beta_k(t+\delta))\kappa_\delta(z,\beta_k(t+\delta))>0.
	\end{align*}
To compare two nearby times in the same delayed open strip, 
	split the integral into the common stopping interval and the interval between the two boundary positions.  
On the common part use the induction time-Lipschitz bound for $\widehat\Lambda_{k-1}$ 
	and $\mathscr P_\delta1=\e^{-r\delta}$.  
On the remaining interval use its length, the local Lipschitz bound for $\beta_k$, boundedness of $F_k$, and \eqref{eq:kernel-uniform-new}.  
This gives
	\begin{align*}
 		\sup_z|\widehat\Lambda_k(t,z)-\widehat\Lambda_k(s,z)|\le C_{k,J}|t-s|.
	\end{align*}
All source bounds remain finite because $m$ is finite and the semigroup is a contraction on bounded functions.  
This completes the induction.  
Later strips, and levels with no main open strip, reduce to already treated effective levels.  
No estimate has crossed a feasibility or delayed deadline.
\end{proof}
\begin{corollary}\label{cor:regularity-connection-new}
Under Theorem~\ref{thm:finite-regularity-new}, smooth fit holds at every non-deadline boundary point 
	in the interior time interval, and the classical stripwise QVI holds in the continuation and stopping interiors.  
No local monotonicity in time of the boundary is needed.  
The boundary is locally of bounded variation on each open strip.  
The additional closure traces required for the particular local-time-space verification 
	and premium theorems below remain separate hypotheses.
\end{corollary}
\begin{proof}
The boundary is locally Lipschitz, so it satisfies the one-sided linear bound \eqref{eq:smooth-fit-boundary-condition}.  
The payoff is smooth near the stopping boundary, the delayed value is spatially $C^1$, 
	and the diffusion is locally nondegenerate.  
Theorem~\ref{thm:smooth-fit} therefore gives smooth fit.  
Theorem~\ref{thm:finite-regularity-new} supplies Assumption~\ref{ass:R} and continuation regularity, 
	while smoothness of $g$ on the stopping interval supplies Assumption~\ref{ass:classical-obstacle} there.  
Theorem~\ref{thm:QVI} applies.  
Local Lipschitz continuity implies local bounded variation; 
	it does not alone provide all one-sided second-derivative traces stipulated 
	in the subsequent verification theorem.
\end{proof}

\section{Analytic formulation, verification, and early-stopping premium}\label{sec:qvi}
Theorem~\ref{thm:finite-regularity-new} supplies delayed-value and continuation regularity 
	under its sufficient conditions; outside that class these remain separate inputs to the analytic formulation.
Throughout this section, Assumptions~\ref{ass:basic} and \ref{ass:shape} remain in force; 
	all further regularity assumptions are stated explicitly below.

Let
	\begin{align*}
    		\mathcal{D}_m:=\{d_j=T-j\delta:1\le j\le m-1\}\cap[0,T).
	\end{align*}
The open components of $[0,T)\setminus\mathcal{D}_m$ will be called \emph{regular time strips}.  
On such a strip the effective number of usable rights is constant and the recursive obstacle 
	has no deterministic time jump.
\subsection{The classical stripwise QVI}
\begin{assumption}[Classical delayed-value regularity]\label{ass:R}
On the interior of every regular time strip on which it is evaluated, $\Psi_\delta^{[m-1]}$ 
	belongs locally to $C^{1,2}$ and its derivatives are locally bounded.
\end{assumption}
Assumption~\ref{ass:R} concerns only the delayed part of the obstacle and is automatic 
	under Theorem~\ref{thm:finite-regularity-new}.  
Since the standing assumptions allow a nonsmooth reward $g$, the following additional condition is needed 
	when a \emph{classical} differential statement is made on the stopping side.
\begin{assumption}[Classical obstacle regularity]\label{ass:classical-obstacle}
On every open subset of a regular time strip on which the stopping-side differential inequality is used, the obstacle
	\begin{align*}
    		g_\delta^{[m]}(t,x)=g(x)+\Psi_\delta^{[m-1]}(t,x)
	\end{align*}
	belongs to $C^{1,2}$ and its derivatives are locally bounded.
\end{assumption}
\begin{remark}[Why two regularity assumptions are stated]
Theorem~\ref{thm:finite-regularity-new} yields Assumption~\ref{ass:R}.
Assumption~\ref{ass:classical-obstacle} also requires smoothness of $g$
	where the stopping-side generator is evaluated. 
A put payoff is affine below its strike despite the kink at the strike.
\end{remark}

\begin{lemma}\label{lem:qvi-local-mg}
Fix a regular time strip and a point $(t,x)$ in its interior.  
Let $\mathcal{N}$ be a relatively compact open space--time neighborhood 
	of $(t,x)$ whose closure stays inside that strip, and let
	\begin{align*}
    		\theta_h:=h\wedge\inf\{u>0:(t+u,X_{t+u})\notin \mathcal{N}\}.
	\end{align*}
Then
	\begin{align}\label{eq:qvi-super}
   		 V^{[m]}(t,x)\ge\E_{t,x}\!\left[
   		 \e^{-r\theta_h}V^{[m]}(t+\theta_h,X_{t+\theta_h})\right].
	\end{align}
If $\overline{\mathcal N}$ is contained in the continuation region, 
	then equality holds in \eqref{eq:qvi-super}.
\end{lemma}
\begin{proof}
By stagewise degeneration, on the regular strip under consideration the level-$m$ problem 
	is identical to the corresponding lower effective level.  
The discounted value process on that strip is its Snell envelope; see Lemma~\ref{lem:strip-snell-flat}, or Theorem~\ref{prop:snell} when the effective level is one.  
Optional sampling of the Snell envelope gives the supermartingale inequality \eqref{eq:qvi-super}.  
If $\overline{\mathcal N}$ lies in the continuation region, contact with the obstacle cannot occur before $\theta_h$.  
The compensator in the Doob--Meyer decomposition is therefore flat up to $\theta_h$, 
	and the stopped Snell envelope is a martingale.  
This gives equality.
\end{proof}
\begin{theorem}[Quasi-variational inequality]\label{thm:QVI}
Assume Assumptions~\ref{ass:R} and \ref{ass:classical-obstacle}.  
Suppose that $V^{[m]}\in C^{1,2}$ in the interior of the continuation region.  
Then, away from $\mathcal{D}_m$, the following complementarity relations hold 
	at every point belonging to the interior of either the continuation or the stopping region:
	\begin{align}
    		V^{[m]}-g_\delta^{[m]}&\ge0,\label{eq:QVI-components}\\
   		(\partial_t+\Lcal-r)V^{[m]}&\le0, \notag\\
    		\big(V^{[m]}-g_\delta^{[m]}\big) (\partial_t+\Lcal-r)V^{[m]}&=0. \notag
	\end{align}
Equivalently, at such classical points,
	\begin{align}\label{eq:QVI}
    		\max\Big\{(\partial_t+\Lcal-r)V^{[m]}(t,x),
    		g_\delta^{[m]}(t,x)-V^{[m]}(t,x)\Big\}=0.
	\end{align}
No classical differential assertion is made on the free boundary itself.  
The terminal condition is
	\begin{align}\label{eq:qvi-terminal}
    		V^{[m]}(T,x)=g(x).
	\end{align}
At a deadline $d_j\in\mathcal D_m$, ordinary time-continuous matching is replaced by
	\begin{align}
    		V^{[m]}(d_j,x)&=\max\{g_\delta^{[m]}(d_j,x),V^{[j]}(d_j,x)\},\label{eq:qvi-trans-left}\\
    		V^{[m]}(d_j+,x)&=V^{[j]}(d_j,x).\label{eq:qvi-trans-right}
	\end{align}
\end{theorem}
\begin{proof}
We separate the three parts of the complementarity system.

\emph{Step 1: obstacle domination.}
The recursive optimal-stopping representation permits immediate stopping.  
Hence
	\begin{align*}
    		V^{[m]}(t,x)\ge g_\delta^{[m]}(t,x),
	\end{align*}
	which is the first relation in \eqref{eq:QVI-components}.

\emph{Step 2: the superharmonic inequality.}
Fix a classical interior point $(t,x)$ and choose $\mathcal{N}$ as in Lemma~\ref{lem:qvi-local-mg}, 
	small enough that $V^{[m]}$ is $C^{1,2}$ on $\mathcal{N}$.  
Apply It\^o's formula to the stopped discounted value:
	\begin{align}\label{eq:qvi-ito}
		&\e^{-r\theta_h}V^{[m]}(t+\theta_h,X_{t+\theta_h})-V^{[m]}(t,x)\nonumber\\
		&\quad=\int_0^{\theta_h}\e^{-ru}(\partial_t+\Lcal-r)V^{[m]}(t+u,X_{t+u})\dd u\nonumber\\
		&\qquad+\int_0^{\theta_h}\e^{-ru}\sigma(X_{t+u})V_x^{[m]}(t+u,X_{t+u})\dd B_{t+u}.
	\end{align}
Because $\overline{\mathcal N}$ is compactly contained in the classical region, 
	the stochastic integrand is bounded up to $\theta_h$; 
	hence the stochastic integral in \eqref{eq:qvi-ito} is square integrable and has expectation zero.  
Taking expectations and using \eqref{eq:qvi-super} gives
	\begin{align*}
		\E_{t,x}\!\left[\int_0^{\theta_h}\e^{-ru}(\partial_t+\Lcal-r)V^{[m]}(t+u,X_{t+u})\dd u\right]\le0.
	\end{align*}
Since $(t,x)$ is an interior point and $X$ has continuous paths,
	\begin{align*}
    		\frac{\theta_h}{h}\longrightarrow1 \qquad\text{a.s. as }h\downarrow0.
	\end{align*}
The derivatives in the integrand are continuous and bounded on $\overline{\mathcal N}$.  
Dividing by $h$ and using dominated convergence therefore yields
	\begin{align*}
    		(\partial_t+\Lcal-r)V^{[m]}(t,x)\le0.
	\end{align*}

\emph{Step 3: equality in the continuation region.}
If $(t,x)$ belongs to the interior of the continuation region, 
	choose $\mathcal{N}$ with $\overline{\mathcal N}$ contained in that region.  
Lemma~\ref{lem:qvi-local-mg} then gives equality in \eqref{eq:qvi-super}.  
Repeating Step 2 with equality throughout yields
	\begin{align*}
    		(\partial_t+\Lcal-r)V^{[m]}(t,x)=0.
	\end{align*}
If $(t,x)$ lies in the interior of the stopping region, then $V^{[m]}=g_\delta^{[m]}$ in a neighborhood of the point.  Assumption~\ref{ass:classical-obstacle} makes the stopping-side differential expression classical there, 
	and Step 2 gives
	\begin{align*}
    		(\partial_t+\Lcal-r)g_\delta^{[m]}(t,x)\le0.
	\end{align*}
Thus the product in \eqref{eq:QVI-components} vanishes in both open regions, proving \eqref{eq:QVI}.

The terminal condition \eqref{eq:qvi-terminal} follows because no future stopping opportunity remains at $T$.  
Finally, \eqref{eq:qvi-trans-left} is Theorem~\ref{thm:deadline-transmission}, 
	while \eqref{eq:qvi-trans-right} is the right-limit identity \eqref{eq:right-limit}.  
These relations are deliberately kept separate from the classical QVI because the value may 
	have a downward right-hand jump at a feasibility deadline.
\end{proof}

Under threshold geometry, the complementarity system becomes a free-boundary problem.
\begin{corollary}\label{cor:FBP}
Assume the nondegenerate threshold representation of Theorem~\ref{thm:threshold} and the hypotheses of Theorem~\ref{thm:QVI}.  
Away from deadlines,
	\begin{align*}
    		(\partial_t+\Lcal-r)V^{[m]}(t,x)&=0,&&x>b^{[m]}(t),\\
    		V^{[m]}(t,x)&=g_\delta^{[m]}(t,x),&&x\le b^{[m]}(t),\\
    		V^{[m]}(t,b^{[m]}(t))&=g_\delta^{[m]}(t,b^{[m]}(t)).
	\end{align*}
Whenever Theorem~\ref{thm:smooth-fit} applies,
	\begin{align*}
    		V_x^{[m]}(t,b^{[m]}(t))=\partial_xg_\delta^{[m]}(t,b^{[m]}(t)).
	\end{align*}
At a deadline $d_j$, equations \eqref{eq:qvi-trans-left}--\eqref{eq:qvi-trans-right} 
	replace ordinary time-continuous matching, and smooth fit is not imposed there.
\end{corollary}
\subsection{Localization and the martingale term in verification}
After localizing the generalized It\^o formula, we need a martingale
estimate to remove the localization and take expectations.
\begin{lemma}\label{lem:verification-martingale}
Fix a finite strip $[a,b]$ and a continuous candidate $v$.  
Suppose that, on the two sides of a continuous candidate boundary, 
	the spatial derivative exists and satisfies for some $C,q<\infty$,
	\begin{align}\label{eq:vx-growth}
    		|v_x(s,x)|\le C(1+|x|^q),\qquad a\le s<b,
	\end{align}
	with the same bound for the one-sided traces on the boundary.  
Then for every initial state $(t,x)$ with $a\le t<b$,
	\begin{align}\label{eq:verification-M}
    		M_u:=\int_0^u\e^{-rs}\sigma(X_{t+s})v_x(t+s,X_{t+s})\dd B_{t+s}, \qquad 0\le u\le b-t,
	\end{align}
	is a square-integrable martingale.  
In particular, $\E_{t,x}[M_\tau]=0$ for every stopping time $\tau\le b-t$.
\end{lemma}
\begin{proof}
By the linear-growth bound on $\sigma$ and \eqref{eq:vx-growth},
\begin{align*}
    |\sigma(y)v_x(s,y)|^2\le C'(1+|y|^{2q+2})
\end{align*}
for another constant $C'$.  
Hence the moment estimate \eqref{eq:moment} gives
	\begin{align*}
		\E_{t,x}\!\left[\int_0^{b-t}\e^{-2rs}|\sigma(X_{t+s})v_x(t+s,X_{t+s})|^2\dd s\right]
			&\le C'\int_0^{b-t}\E_{t,x}[1+|X_{t+s}|^{2q+2}]\dd s\\
			&<\infty.
	\end{align*}
Therefore \eqref{eq:verification-M} is an $L^2$ martingale.  
Optional sampling at bounded stopping times gives the last assertion.
\end{proof}

\begin{remark}[What localization still does]
Lemma~\ref{lem:verification-martingale} makes the stochastic integral a true martingale 
	globally on the finite strip.  Localization is nevertheless useful 
	when applying the generalized It\^o formula itself.  
Let $K_N\Subset I$ be compact intervals increasing to $I$ and define
	\begin{align}\label{eq:rhoN}
    		\rho_N:=\inf\{u\ge0:X_{t+u}\notin K_N\}\wedge(b-t).
	\end{align}
On $[0,\rho_N]$ all coefficients and local derivatives are bounded.  
Since the diffusion is nonexplosive and continuous, $\rho_N\uparrow b-t$ almost surely.  
Polynomial growth of $v$, together with \eqref{eq:moment}, 
	makes the stopped terminal values uniformly integrable, 
	so one may pass $N\to\infty$ after taking expectations.  
This is the localization--uniform-integrability step used explicitly below.
\end{remark}

\begin{lemma}\label{lem:verification-zero-occupation}
Let $[a,b_0]\subset[a,b)$ be a compact substrip, and let
	$c:[a,b_0]\to I^\circ$ be continuous and of bounded variation.  
Suppose
	\begin{align}\label{eq:verification-boundary-nondegenerate}
   		 \sigma(c(s))\neq0,\qquad a\le s\le b_0.
	\end{align}
Then, for every initial state $(t,x)$ with $a\le t\le b_0$,
	\begin{align}\label{eq:verification-zero-occupation}
    		\int_t^{b_0}\1_{\{X_s=c(s)\}}\dd s=0 \qquad\text{a.s.}
	\end{align}
\end{lemma}
\begin{proof}
Put $Y_s:=X_s-c(s)$.  
Since $c$ has bounded variation, $Y$ is a continuous semimartingale and
	\begin{align*}
    		\dd\langle Y\rangle_s=\sigma^2(X_s)\dd s.
	\end{align*}
The occupation-density formula gives
	\begin{align*}
    		\int_t^{b_0}\1_{\{Y_s=0\}}\dd\langle Y\rangle_s=0.
	\end{align*}
By continuity of $s\mapsto\sigma(c(s))$ and compactness of $[a,b_0]$, condition
	\eqref{eq:verification-boundary-nondegenerate} implies
	\begin{align*}
   		 \inf_{a\le s\le b_0}\sigma^2(c(s))>0.
	\end{align*}
On $\{Y_s=0\}$ one has $X_s=c(s)$, so the preceding two displays force
	\eqref{eq:verification-zero-occupation}.
\end{proof}
\subsection{Verification on one deadline strip}
Let $[a,b]$, $a<b$, be a closed time strip containing no element of $\mathcal D_m$ in $[a,b)$.  
The left endpoint is excluded as well because $V^{[m]}$ may jump to the right at a deadline, 
	whereas the candidates below are continuous on $[a,b]$.  
On a later strip $(d_j,d_{j-1}]$ the results are applied at the effective level $j$: 
	there $V^{[m]}=V^{[j]}$ by 
	Theorem~\ref{prop:stagewise}, and $d_j\notin\mathcal D_j$.  
Its right endpoint is either $T$ or a deadline $d_j\in\mathcal D_m$.  
Define the correct terminal/transmission value by
\begin{align}\label{eq:strip-terminal-value}
    \mathfrak T_b^{[m]}(x):=
    \begin{cases}
        g(x),& b=T,\\[1mm]\max\{g_\delta^{[m]}(b,x),V^{[j]}(b,x)\},
        & b=d_j\in\mathcal D_m.
    \end{cases}
\end{align}
At a deadline, the lower-level value in \eqref{eq:strip-terminal-value} is known 
	once the lower exercise levels have been verified.  
By Theorem~\ref{thm:deadline-transmission},
	\begin{align*}
    		\mathfrak T_b^{[m]}(x)=V^{[m]}(b,x).
	\end{align*}
Consequently, for $t\in[a,b)$ and $\Lambda:=b-t$, the exact stripwise dynamic program is
	\begin{align}\label{eq:verification-strip-dpp}
		V^{[m]}(t,x)&=\sup_{\nu\in\T^t_{[0,\Lambda]}}
		\E_{t,x}\!\Big[\e^{-r\nu}g_\delta^{[m]}(t+\nu,X_{t+\nu})\1_{\{\nu<\Lambda\}}\nonumber\\
		&\hspace{38mm}+\e^{-r\Lambda}\mathfrak T_b^{[m]}(X_b)\1_{\{\nu=\Lambda\}}\Big].
	\end{align}
Equation \eqref{eq:verification-strip-dpp} is the precise form of the phrase ``stop 
	before the deadline or continue optimally through it.''
\begin{theorem}[Verification on a deadline strip]\label{thm:verification}
Fix a strip $[a,b]$ as above and a level $m$.  
Assume that the lower-level values entering \eqref{eq:strip-terminal-value} are already known.  
Let
	\begin{align*}
    		c:[a,b)\longrightarrow I^\circ
	\end{align*}
	be continuous and of locally bounded variation, and let
	\begin{align*}
    		v:[a,b]\times I\longrightarrow[0,\infty)
	\end{align*}
	be continuous.  
Suppose the following conditions hold.
\begin{enumerate}[label=(\roman*)]
    \item \emph{Terminal/transmission condition:}
    		\begin{align}\label{eq:ver-terminal}
        		v(b,x)=\mathfrak T_b^{[m]}(x),\qquad x\in I.
    		\end{align}
   	No derivative regularity is required at $b$.
    \item \emph{Obstacle and candidate stopping region:}
    		\begin{align}\label{eq:ver-obstacle}
       		 	v(t,x)&\ge g_\delta^{[m]}(t,x),\\
        		v(t,x)&=g_\delta^{[m]}(t,x),\qquad x\le c(t),\quad a\le t<b. \notag
		\end{align}
    \item \emph{Piecewise classical regularity:} $v$ is $C^{1,2}$ on the open candidate continuation region
    		\begin{align*}
        		\mathcal C_c:=\{(t,x):a<t<b,\ x>c(t)\}
    		\end{align*}
    	and on the interior of the candidate stopping region, where it equals $g_\delta^{[m]}$.  
    	On every compact substrip $[a',b']\subset(a,b)$, the restrictions of $v$ to the two sides 
		of the curve admit $C^{1,2}$ extensions to the corresponding closures. 
	In particular, the one-sided traces of $v_t,v_x,v_{xx}$ exist and are continuous along the curve.  
	This is the classical regularity under which the local-time-space formula of 
		Peskir \cite{Peskir2005} applies directly.
    \item \emph{Generator inequalities:}
    	\begin{align}\label{eq:ver-generator}
        	(\partial_t+\Lcal-r)v&=0&&\text{on }\mathcal C_c,\\
        	(\partial_t+\Lcal-r)g_\delta^{[m]}&\le0&&\text{on the interior of }\{x<c(t)\}. \notag
	\end{align}
    \item \emph{Spatial fit along the candidate curve:} the one-sided traces exist and
    	\begin{align}\label{eq:ver-smooth}
        	v_x(t,c(t)+)=v_x(t,c(t)-)=\partial_xg_\delta^{[m]}(t,c(t)),\qquad a<t<b.
    	\end{align}
   	 This is exactly the condition that removes the boundary local-time term.
    \item \emph{Growth and martingale control:} for some $C,q<\infty$,
    	\begin{align}\label{eq:ver-growth}
        	|v(t,x)|+|v_x(t,x)|\le C(1+|x|^q)
   	\end{align}
    	on the strip, with the derivative interpreted piecewise and by its boundary trace.
    \item \emph{No positive-time occupation of the candidate curve:} on every compact substrip,
   	 \begin{align}\label{eq:ver-zero-occupation-assumption}
        		\int \1_{\{X_s=c(s)\}}\dd s=0 \qquad\text{a.s.}
   	 \end{align}
    	for the diffusion started from any point of the strip.  
    	A coefficient-level sufficient condition is
    	$\sigma(c(s))\neq0$ for all $a<s<b$; Lemma~\ref{lem:verification-zero-occupation} 
	then gives \eqref{eq:ver-zero-occupation-assumption} locally, which is all the proof uses.
\end{enumerate}
Then
	\begin{align}\label{eq:verification-equality}
    		v(t,x)=V^{[m]}(t,x), \qquad (t,x)\in[a,b]\times I.
	\end{align}
Moreover, the first hitting time of the candidate stopping region,
	\begin{align}\label{eq:candidate-hit}
    		\tau_c:=\inf\{u\in[0,b-t):X_{t+u}\le c(t+u)\}\wedge(b-t),
	\end{align}
	followed by optimal continuation from the terminal/transmission value 
	when $\tau_c=b-t$, attains the value in \eqref{eq:verification-strip-dpp}.

If, in addition, the true stopping set at every interior time has the threshold form 
	of Theorem~\ref{thm:threshold} and the candidate continuation inequality is strict,
	\begin{align}\label{eq:strict-candidate-continuation}
    		v(t,x)>g_\delta^{[m]}(t,x),\qquad x>c(t),\quad a<t<b,
	\end{align}
	then
	\begin{align}\label{eq:c-equals-b}
    		c(t)=b^{[m]}(t),\qquad a<t<b.
	\end{align}
\end{theorem}
\begin{proof}[Proof sketch]
Apply the local-time-space formula to the discounted candidate on compact substrips 
	and localized state intervals.  
Smooth fit removes the boundary local-time term, and zero occupation 
	of the candidate curve removes any ambiguity in the drift there.  
The martingale and growth estimates justify removing localization 
	and yield a genuine supermartingale.  
Obstacle domination and the terminal/transmission condition then 
	give $v\ge V^{[m]}$ by the stripwise DPP.

Up to the candidate hitting time the drift vanishes.  
The corresponding martingale equality and value matching give an admissible payoff 
	equal to $v$, hence $v\le V^{[m]}$.  
Finally, strict continuation above the candidate curve identifies that curve with the true threshold.  
The localization, uniform-integrability, and boundary-identification details are given 
	in Appendix~\ref{app:verification}.
\end{proof}

\begin{remark}[Value verification versus boundary identification]\label{rem:verification-boundary-id}
The equality $v=V^{[m]}$ is the substantive verification conclusion and does not require 
	the strict inequality \eqref{eq:strict-candidate-continuation}.  
Identifying a separately proposed curve $c$ with the true free boundary requires one more piece of information.  
The cleanest condition is precisely that the candidate continuation region be strict, 
	$v>g_\delta^{[m]}$ above $c$.

It is tempting to replace this condition by the stopping-side inequality
	\begin{align*}
   		(\partial_t+\Lcal-r)g_\delta^{[m]}<0.
	\end{align*}
By itself, however, that inequality is not enough to identify the curve from a single point of contact 
	inside the candidate continuation region.  
At a nonnegative interior minimum of $v-g_\delta^{[m]}$, the second-order term has 
	the sign that can compensate a strictly negative obstacle generator.  
A valid alternative therefore needs additional information, such as strict continuation proved probabilistically, 
	or a separate PDE comparison argument with hypotheses strong enough to rule out such interior contact.  
We do not hide that extra step inside the verification theorem.
\end{remark}
\subsection{Recursive verification across all deadlines}
\begin{corollary}\label{cor:global-verification}
Let $m<\infty$.  
Suppose a candidate family $v^{[0]},v^{[1]},\ldots,v^{[m]}$ is given with $v^{[0]}\equiv0$, 
	and define the candidate delayed obstacles by
	\begin{align}\label{eq:candidate-obstacle-family}
   		\widehat g_\delta^{[k]}(t,x):=g(x)+\1_{\{t+\delta\le T\}}
    		\E_{t,x}\!\left[ \e^{-r\delta}v^{[k-1]}(t+\delta,X_{t+\delta})\right].
	\end{align}
Assume for every $1\le k\le m$ that:
\begin{enumerate}[label=(\alph*)]
    \item the candidate is stagewise consistent with the lower effective levels on the later deadline strips;
    \item on the main strip $[0,d_{k-1}]$ whenever $d_{k-1}>0$, 
    		the pair $(v^{[k]},c^{[k]})$ satisfies the hypotheses of Theorem~\ref{thm:verification} 
		with $g_\delta^{[k]}$ replaced by $\widehat g_\delta^{[k]}$;
    \item at the first deadline of level $k$, whenever $d_{k-1}\ge0$,
   	 	\begin{align}\label{eq:candidate-transmission-family}
        		v^{[k]}(d_{k-1},x) =\max\{\widehat g_\delta^{[k]}(d_{k-1},x),
        		v^{[k-1]}(d_{k-1},x)\},
    		\end{align}
    		and $v^{[k]}(T,x)=g(x)$ on the final one-right strip.
\end{enumerate}
Then
	\begin{align*}
    		v^{[k]}(t,x)=V^{[k]}(t,x),\qquad 0\le k\le m,
	\end{align*}
	throughout their domains.  
Thus the stripwise candidate solutions are pasted by the max-type deadline transmission condition 
	into the unique value family selected by verification.
\end{corollary}
\begin{proof}
Proceed by induction on $k$.  
The case $k=0$ is trivial, and $k=1$ is the ordinary one-stop verification problem with terminal value $g$.  
Assume the conclusion through level $k-1$.  
Then the candidate obstacle \eqref{eq:candidate-obstacle-family} equals the true obstacle:
	\begin{align*}
    		\widehat g_\delta^{[k]}=g_\delta^{[k]}.
	\end{align*}
At $d_{k-1}$, condition \eqref{eq:candidate-transmission-family} therefore equals 
	the true transmission value from Theorem~\ref{thm:deadline-transmission}.  
Theorem~\ref{thm:verification} identifies $v^{[k]}$ with $V^{[k]}$ on the main strip.  
On every later strip, stagewise consistency reduces the candidate to a lower level, 
	while Theorem~\ref{prop:stagewise} reduces the true value to the same lower level.  
The induction hypothesis then gives equality there as well.

Only finitely many levels and deadlines occur because $m<\infty$.  
Repeating the argument completes the recursive pasting across the whole horizon.  
If $d_{k-1}=0$, the main strip reduces to the single time $0$, 
	where \eqref{eq:candidate-transmission-family} alone gives the claim.  
If $(k-1)\delta>T$, level $k$ has no nonempty main strip; 
	Theorem~\ref{prop:stagewise} reduces it everywhere to the largest feasible lower level, 
	and the conclusion follows directly from the induction hypothesis.
\end{proof}

\subsection{Early-stopping premium and deadline atoms}\label{sec:premium}
The premium consists of a continuous contribution from the stopping region
	and discrete contributions at feasibility deadlines.

Throughout this subsection we work at a fixed finite exercise level $m$.  
In addition to Assumptions~\ref{ass:basic}, \ref{ass:shape}, \ref{ass:R}, 
	and \ref{ass:classical-obstacle}, assume the nondegenerate threshold representation 
	of Theorem~\ref{thm:threshold} at every effective level up to $m$.  
On every open deadline strip assume that $b^{[k]}$ is continuous and locally of bounded variation, 
	that $V^{[k]}$ is $C^{1,2}$ on the continuation side, and that its derivatives extend continuously 
	to the boundary from that side.  
Assume also that smooth fit holds at every non-deadline boundary point (Theorem~\ref{thm:smooth-fit} 
	gives this under its local hypotheses (a)--(c); here it is simply assumed at every boundary point of 
	every open strip) and that
	\begin{align}\label{eq:premium-boundary-nondegenerate}
    		\sigma\big(b^{[k]}(s)\big)\neq0
	\end{align}
	for every boundary point on every open strip under consideration.  
These assumptions are stronger than those needed for the threshold and hitting-time theorems; 
	they are imposed only in this subsection in order to justify the local-time-space calculation.

Define the European-type terminal value
	\begin{align*}
    		v^E(t,x):=\E_{t,x}\!\left[\e^{-r(T-t)}g(X_T)\right].
	\end{align*}
On a regular time strip define the premium source
	\begin{align*}
    		Q^{[m]}(s,x):=(r-\partial_s-\Lcal)g_\delta^{[m]}(s,x).
	\end{align*}
Its values at the finitely many deterministic deadlines are irrelevant and may be fixed arbitrarily.  
Theorem~\ref{thm:QVI} implies that $Q^{[m]}\ge0$ in the interior of the stopping region; 
	under the stated classical obstacle regularity the same inequality holds up to the regular 
	part of the free boundary by continuity.

For later use, write
	\begin{align*}
    		\mathcal J_m^{>}(t)&:=\{j\in\{1,\ldots,m-1\}:t<d_j<T\},\\
    		\mathcal J_m^{=}(t)&:=\{j\in\{1,\ldots,m-1\}:t=d_j\}.
	\end{align*}
The second set contains at most one index.  
This notation avoids writing expectations at negative deadlines when $(m-1)\delta>T$.
\subsubsection{Two technical points: boundary occupation and the martingale term}
Lemma~\ref{lem:verification-zero-occupation} with $c=b^{[m]}$ on each compact substrip gives
	\begin{align*}
    		\int_a^b \1_{\{X_s=b^{[m]}(s)\}}\dd s=0 \qquad\text{a.s.}
	\end{align*}
	whenever the boundary is continuous and of bounded variation 
	and \eqref{eq:premium-boundary-nondegenerate} holds.  
Thus the premium calculation may use either $<$ or $\le$ in the stopping indicator, 
	and no second occupation-time argument is needed here.

The stochastic integral in the premium calculation is also a genuine martingale 
	under the standing spatial-Lipschitz estimates; 
	no separate ``mean-zero martingale term'' assumption is needed.
\begin{lemma}\label{lem:premium-martingale}
Under the assumptions of this section, the stochastic integral
	\begin{align}\label{eq:premium-M}
    		M_u :=\int_t^u \e^{-r(s-t)} \sigma(X_s)V_x^{[m]}(s,X_s)\dd B_s, \qquad t\le u\le T,
	\end{align}
	is a square-integrable martingale.  
In particular, $\E_{t,x}[M_T]=0$.
\end{lemma}
\begin{proof}
Lemma~\ref{lem:berm-estimates} gives a global spatial-Lipschitz constant 
	$L_m$ for $V^{[m]}(s,\cdot)$, uniform in $s$.  At every point where the spatial derivative exists,
	\begin{align*}
   		 |V_x^{[m]}(s,y)|\le L_m.
	\end{align*}
On the continuation and stopping interiors this follows directly from classical differentiability, 
	and on the regular free boundary it follows by smooth fit and continuity of the one-sided derivatives.  
The finitely many deadline times do not affect a time integral.  
Hence, using the linear-growth bound on $\sigma$ and the second-moment estimate \eqref{eq:moment},
	\begin{align*}
		\E_{t,x}\!\left[\int_t^T \e^{-2r(s-t)}\sigma^2(X_s) |V_x^{[m]}(s,X_s)|^2\dd s\right]
		&\le L_m^2\E_{t,x}\!\left[\int_t^T\sigma^2(X_s)\dd s\right]\\
		&\le C\int_t^T\E_{t,x}[1+|X_s|^2]\dd s<\infty.
	\end{align*}
The It\^o isometry therefore makes \eqref{eq:premium-M} a square-integrable martingale.
\end{proof}
\subsubsection{Stripwise It\^o formula and the deterministic atoms}
The expectation form requires no transition density.
\begin{theorem}[Early-stopping-premium representation with deadline atoms]\label{thm:premium}
Under the assumptions of this section, for every $(t,x)\in[0,T]\times I$,
	\begin{align}\label{eq:premium}
		V^{[m]}(t,x)&=v^E(t,x)+\E_{t,x}\!\left[\int_t^T \e^{-r(s-t)}Q^{[m]}(s,X_s)
			\1_{\{X_s\le b^{[m]}(s)\}}\dd s\right]\nonumber\\
			&\quad+\sum_{j\in\mathcal J_m^{>}(t)}\e^{-r(d_j-t)}
				\E_{t,x}\!\left[\Delta^{[j+1]}(X_{d_j})\right]
				+\sum_{j\in\mathcal J_m^{=}(t)}\Delta^{[j+1]}(x).
	\end{align}
The continuous premium and every deadline correction are nonnegative; 
	the European terminal value is also nonnegative by assumption.  
In particular, the premium integral is finite.
\end{theorem}
\begin{proof}
We give the proof in five steps.  
The bookkeeping at the deterministic deadlines is the only part that differs essentially 
	from the usual one-stop derivation.

\emph{Step 1: the drift on one open strip.}
Fix a compact interval $[a,b]$ strictly inside one open deadline strip.  
Apply the local-time-space formula of Peskir \cite{Peskir2005}, 
	or equivalently the piecewise generalized It\^o formula, to
	\begin{align*}
    		F_s:=\e^{-r(s-t)}V^{[m]}(s,X_s),\qquad a\le s\le b.
	\end{align*}
On the continuation side, the QVI gives
	\begin{align*}
    		(\partial_s+\Lcal-r)V^{[m]}=0.
	\end{align*}
On the stopping side, $V^{[m]}=g_\delta^{[m]}$, and therefore
	\begin{align*}
   		 (\partial_s+\Lcal-r)V^{[m]}=-Q^{[m]}.
	\end{align*}
The boundary local-time coefficient is the jump of the first spatial derivative across the curve.  
Smooth fit makes this jump zero.  
Lemma~\ref{lem:verification-zero-occupation} shows that the moving boundary itself has 
	zero Lebesgue occupation time.  
Hence
	\begin{align}\label{eq:premium-one-strip}
		F_b-F_a&=-\int_a^b\e^{-r(s-t)}Q^{[m]}(s,X_s)
   		\1_{\{X_s\le b^{[m]}(s)\}}\dd s +(M_b-M_a),
	\end{align}
	where $M$ is the martingale from Lemma~\ref{lem:premium-martingale}.  
The sign is worth noting: $Q^{[m]}=(r-\partial_s-\Lcal)g_\delta^{[m]}$, 
	so the discounted value has drift $-Q^{[m]}$ while the state is in the stopping region.

\emph{Step 2: approach every deadline from the two sides.}
Let $d_j\in(t,T)$ be a feasibility deadline encountered by the level-$m$ problem.  
Apply \eqref{eq:premium-one-strip} only on truncated intervals that stop at $d_j-\varepsilon$ 
	on the left and start at $d_j+\varepsilon$ on the right.  
Then let $\varepsilon\downarrow0$.  
Stripwise continuity gives
	\begin{align*}
    		V^{[m]}(d_j-,y)=V^{[m]}(d_j,y),
	\end{align*}
	whereas stagewise degeneration gives
	\begin{align*}
   		 V^{[m]}(d_j+,y)=V^{[j]}(d_j,y).
	\end{align*}
Consequently the right-hand jump of the discounted value process is
	\begin{align}\label{eq:discounted-deadline-jump}
		F_{d_j+}-F_{d_j}&=\e^{-r(d_j-t)} \big(V^{[m]}(d_j+,X_{d_j})-V^{[m]}(d_j,X_{d_j})\big)\\
			&=-\e^{-r(d_j-t)}\Delta^{[j+1]}(X_{d_j}). \notag
	\end{align}
Thus the pathwise process jumps \emph{downward} when time crosses a deadline from left to right, 
	while the premium representation contains the positive correction $+\Delta^{[j+1]}$ 
	after the identity is rearranged.

If the initial time itself is a deadline, say $t=d_j$, the first open strip begins to the right of $t$.  
Taking the initial right limit gives
	\begin{align*}
    		V^{[m]}(t+,x)=V^{[m]}(t,x)-\Delta^{[j+1]}(x),
	\end{align*}
	so exactly the same bookkeeping produces the last sum in \eqref{eq:premium}.  
This is why a deadline atom at the initial time must not be hidden inside a transition-density formula at lag zero.

\emph{Step 3: telescope the stripwise identities.}
There are only finitely many deadlines.  
Add \eqref{eq:premium-one-strip} over all open strips between $t$ and $T$ 
	and insert the deterministic jumps \eqref{eq:discounted-deadline-jump}.  
All ordinary interior endpoint values cancel.  
Since $V^{[m]}(T,\cdot)=g$, we obtain the pathwise identity
	\begin{align}\label{eq:premium-pathwise}
		\e^{-r(T-t)}g(X_T)-V^{[m]}(t,x)&=-\int_t^T\e^{-r(s-t)}Q^{[m]}(s,X_s)
  		\1_{\{X_s\le b^{[m]}(s)\}}\dd s\nonumber\\
		&\quad-\sum_{j\in\mathcal J_m^{>}(t)}\e^{-r(d_j-t)}\Delta^{[j+1]}(X_{d_j})
		-\sum_{j\in\mathcal J_m^{=}(t)}\Delta^{[j+1]}(x)+M_T.
	\end{align}
The finite set of deadline times has no effect on the Lebesgue integral, so $Q^{[m]}$ need not be defined there.

\emph{Step 4: justify expectation and remove spatial localization.}
The local-time-space formula may first be applied after stopping the diffusion on compact subsets of $I$.  
On the stopping region $Q^{[m]}\ge0$ by Theorem~\ref{thm:QVI}, 
	and the deadline jumps are nonnegative by Theorem~\ref{thm:deadline-transmission}.  
Hence the continuous premium terms increase monotonically as the spatial localization is removed.  
Tonelli's theorem and monotone convergence are therefore applicable 
	without assuming a priori absolute integrability of $Q^{[m]}$.  
Lemma~\ref{lem:premium-martingale} gives $\E_{t,x}[M_T]=0$.  
The terminal reward is integrable by the polynomial-growth assumption and the diffusion moment estimates.  
Taking expectations in \eqref{eq:premium-pathwise} and rearranging gives \eqref{eq:premium}.  
Since the left-hand side and the European term are finite and the deadline sum 
	contains only finitely many nonnegative terms, the nonnegative premium integral is finite 
	as a consequence of the identity.

\emph{Step 5: the sign check.}
Equation \eqref{eq:premium-pathwise} shows explicitly why all correction terms 
	enter \eqref{eq:premium} with a plus sign.  
Inside the stopping region the discounted value loses mass continuously at rate $Q^{[m]}$, 
	and at a deadline it loses the atom $\Delta^{[j+1]}$.  
Solving the terminal-to-initial identity for $V^{[m]}(t,x)$ adds both losses back to the European terminal value.  
This completes the proof.
\end{proof}
\subsubsection{Transition-density form and Fubini--Tonelli}
The expectation formula above is the primary statement.  
A density is needed only to rewrite the expectations as deterministic integrals.
\begin{corollary}\label{cor:premium-density}
Assume in addition that, for every $u>0$, the diffusion has a transition density $p(u;x,y)$ 
	with respect to Lebesgue measure on $I$:
	\begin{align*}
    		\PP_x(X_u\in\dd y)=p(u;x,y)\dd y.
	\end{align*}
Then
	\begin{align}\label{eq:premium-density}
		V^{[m]}(t,x)&=v^E(t,x)+\int_t^T\e^{-r(s-t)}\int_{I\cap(-\infty,b^{[m]}(s)]}
 		 Q^{[m]}(s,y)p(s-t;x,y)\dd y\dd s\nonumber\\
			&\quad+\sum_{j\in\mathcal J_m^{>}(t)}\e^{-r(d_j-t)}
			\int_I\Delta^{[j+1]}(y)p(d_j-t;x,y)\dd y+\sum_{j\in\mathcal J_m^{=}(t)}\Delta^{[j+1]}(x).
	\end{align}
In the double integral the value of the integrand at $s=t$ may be chosen arbitrarily, 
	since this single time has zero Lebesgue measure.  
No density at lag zero is used.
\end{corollary}
\begin{proof}
The continuous premium integrand in \eqref{eq:premium} is nonnegative.  
Tonelli's theorem therefore gives
	\begin{align*}
		&\E_{t,x}\!\left[\int_t^T \e^{-r(s-t)}Q^{[m]}(s,X_s)\1_{\{X_s\le b^{[m]}(s)\}}\dd s\right]\\
		&\qquad=\int_t^T\e^{-r(s-t)}\E_{t,x}\!\left[Q^{[m]}(s,X_s)\1_{\{X_s\le b^{[m]}(s)\}}\right]\dd s\\
		&\qquad=\int_t^T\e^{-r(s-t)}\int_{I\cap(-\infty,b^{[m]}(s)]}Q^{[m]}(s,y)p(s-t;x,y)\dd y\dd s.
	\end{align*}
For $j\in\mathcal J_m^{>}(t)$ the lag $d_j-t$ is strictly positive, so the transition density gives
	\begin{align*}
		\E_{t,x}[\Delta^{[j+1]}(X_{d_j})]=\int_I\Delta^{[j+1]}(y)p(d_j-t;x,y)\dd y.
	\end{align*}
When $t=d_j$, however, $X_{d_j}=x$ deterministically under $\PP_{t,x}$, 
	and the contribution is $\Delta^{[j+1]}(x)$.  
This explains the separate last sum in \eqref{eq:premium-density} and avoids 
	the meaningless notation $p(0;x,y)$ as an ordinary density.
\end{proof}

\begin{remark}[Deadline atoms as a measure-valued premium source]\label{rem:premium-measure}
The representation can be summarized by viewing the early-stopping source as the positive time--state measure
	\begin{align*}
		\nu^{[m]}(\dd s,\dd y)&:=Q^{[m]}(s,y)\1_{\{y\le b^{[m]}(s)\}}\dd s\,\dd y\\
			&\quad+\sum_{j=1}^{m-1}\1_{\{0\le d_j<T\}}
			\Delta^{[j+1]}(y)\,\delta_{d_j}(\dd s)\dd y.
	\end{align*}
The first part is absolutely continuous in time and the second is atomic in time.  
Formula \eqref{eq:premium} is the stochastic potential of this source, 
	with the initial-time atom interpreted by direct evaluation.  
This makes clear why a derivation that silently enforces time continuity 
	at $d_j$ necessarily loses a positive part of the premium.
\end{remark}
\subsubsection{Boundary equation}
At an ordinary boundary point, value matching turns the premium representation into an integral equation.  
We record the equation explicitly because the deterministic atoms survive the substitution.
\begin{corollary}\label{cor:boundary-equation-general}
Assume the hypotheses of Corollary~\ref{cor:premium-density}.  
Let $t<T$ be a non-deadline time at which the regular boundary conditions hold, and put $b=b^{[m]}(t)$.  
Then
	\begin{align}\label{eq:boundary-volterra-general}
		g_\delta^{[m]}(t,b)&=v^E(t,b)+\int_t^T\e^{-r(s-t)}
  			\int_{I\cap(-\infty,b^{[m]}(s)]}
  		Q^{[m]}(s,y)p(s-t;b,y)\dd y\dd s\nonumber\\
			&\quad+\sum_{j\in\mathcal J_m^{>}(t)}\e^{-r(d_j-t)}
			\int_I\Delta^{[j+1]}(y)p(d_j-t;b,y)\dd y.
	\end{align}
The equation is recursive because both $g_\delta^{[m]}$ and $Q^{[m]}$ contain 
	the delayed lower-level value $V^{[m-1]}$.  
The final sum is part of the equation, not an optional correction.
\end{corollary}
\begin{proof}
At a non-deadline boundary point, value matching gives
	\begin{align*}
    		V^{[m]}(t,b^{[m]}(t))=g_\delta^{[m]}(t,b^{[m]}(t)).
	\end{align*}
Substitute $x=b^{[m]}(t)$ into \eqref{eq:premium-density}.  
Because $t$ is not a deadline, $\mathcal J_m^{=}(t)$ is empty, giving \eqref{eq:boundary-volterra-general}.
\end{proof}

\section{Example: multiple-exercise American puts under geometric Brownian motion}
\label{sec:GBM-example}
Consider the risk-neutral model without dividends
	\begin{align*}
		 \dd X_s=rX_s\dd s+\varsigma X_s\dd B_s,\qquad
 		I=(0,\infty),\quad r>0,\quad\varsigma>0,\quad g(x)=(K-x)^+,\quad K>0.
	\end{align*}
There are at most $m<\infty$ optional exercise rights, separated by
	$\delta>0$, with common maturity $T$. 
The reward is received at each exercise; this is not a contract requiring all rights to be used.

\subsection{Verification of the probabilistic and geometric hypotheses}
The coefficients $\mu(x)=rx$ and $\sigma(x)=\varsigma x$ extend to
	globally Lipschitz functions of linear growth on $\R$, and
	\begin{align*}
 		X_{t+u}^{t,x}=x\exp\{(r-\varsigma^2/2)u+\varsigma(B_{t+u}-B_t)\}>0.
	\end{align*}
Thus Assumption~\ref{ass:basic} holds. 
The reward is bounded by $K$, nonnegative, nonincreasing, convex and $1$-Lipschitz, so
	Assumption~\ref{ass:shape} holds. 
Multiplication by a positive random factor preserves convexity under the transition operator, 
	verifying the convexity-preservation input as well. If $X_u^x=xR_u$, then
	\begin{align*}
		 \E[\e^{-ru}R_u]=1,\qquad
			\e^{-ru}(X_u^x-X_u^y)=(x-y)\e^{-ru}R_u\quad(x>y).
	\end{align*}
This verifies discounted spatial contraction, Assumption~\ref{ass:DSC},
	with equality. 
All bounded-reward class-$(D)$ requirements follow from $0\le V^{[k]}\le kK$.

By Lemma~\ref{lem:NEK} and Theorem~\ref{prop:simultaneous-put-induction}, the exercise premiums vanish at and above the kink and are
	nonincreasing on every aligned grid, so the correction monotonicity used in the lower-slope transfer holds. 
The remaining model-specific geometric fact is strict noncontact at and above the kink in continuous time,
	\begin{align*}
 		\Gamma^{[k]}(s,x)>0\quad(s<T,\ x\ge K).
	\end{align*}
It follows from the strict waiting-loss argument for this optional-right Black--Scholes contract in the
	companion analysis~\cite{AnoPut}, as explained in Remark~\ref{rem:BS-SC}. 
Nonemptiness of the stopping interval follows from
	the one-right American-put stopping interval and nesting of the stopping sets. 
Consequently the continuous-time lower-slope criterion, stopping
	nonemptiness and strict noncontact required for the threshold conclusion
	of Theorem~\ref{thm:optimal-threshold-put} hold, using this explicitly
	identified companion result; equivalently apply
Corollary~\ref{cor:put-type-simultaneous} and Theorem~\ref{thm:optimal-hitting}. 
In particular, this application does not infer stopping geometry merely from
	monotonicity or convexity of $g$.
\subsection{The optimal stopping rule and the complete exercise sequence}
For $s<T$ there is a unique boundary $0<b^{[k]}(s)<K$ such that
	\begin{align*}
		 V^{[k]}(s,x)=g_\delta^{[k]}(s,x)
			 \quad\Longleftrightarrow\quad x\le b^{[k]}(s),\qquad
			 b^{[k-1]}(s)\le b^{[k]}(s).
	\end{align*}
Starting at $(t,x)$ with $m$ rights, the optimal first relative stopping time is
	\begin{align}\label{eq:GBM-example-first}
 		\tau_*^{[m]}(t,x)=\inf\{u\in[0,T-t):X_{t+u}^{t,x}\le b^{[m]}(t+u)\}\wedge(T-t),
		 \qquad\inf\varnothing=+\infty.
	\end{align}
Equivalently, the first absolute exercise time is
	$\vartheta_1=t+\tau_*^{[m]}(t,x)$. 
After exercising at $\vartheta_i$, if $\vartheta_i+\delta\le T$ and rights remain, set
	\begin{align}\label{eq:GBM-example-sequence}
 		\vartheta_{i+1}=\inf\{s\in[\vartheta_i+\delta,T):
                   X_s\le b^{[m-i]}(s)\}\wedge T.
	\end{align}
Otherwise no further exercise is made and the unused rights expire.
Theorems~\ref{thm:optimal-hitting} and \ref{thm:optimal-threshold-put},
	together with Corollary~\ref{cor:optimal-sequence}, give
	\begin{align*}
		 V^{[m]}(t,x)&=\E_{t,x}\left[\e^{-r\tau_*^{[m]}}
       			\left((K-X_{t+\tau_*^{[m]}})^+
       			+\Psi_\delta^{[m-1]}(t+\tau_*^{[m]},X_{t+\tau_*^{[m]}})\right)\right]\\
 		&=\E_{t,x}\left[\sum_{i:\,\vartheta_i\le T}
          		\e^{-r(\vartheta_i-t)}(K-X_{\vartheta_i})^+\right].
	\end{align*}
Only the recursively constructed exercise times are included in the sum.
At $d_j=T-j\delta$, use the boundary of the actual deadline contact set, not its right limit. 
Stagewise reduction applies on the later strips. 
If no earlier contact occurs, exercise is at $T$, where the delayed term vanishes. 
These optimality statements require no boundary
	Lipschitz regularity or classical verification theorem.

\begin{figure}[htbp]
  \centering
  \includegraphics[width=0.70\textwidth]
   	 {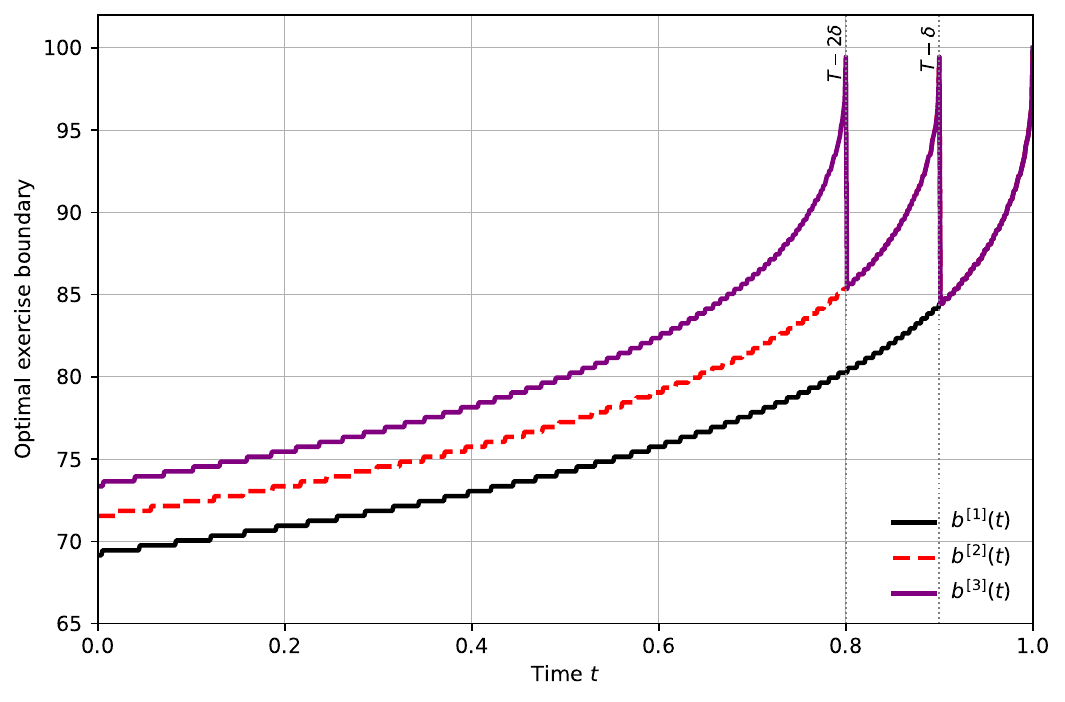}
  \caption{Optimal exercise boundaries
    	$b^{[k]}(t)$ for $k=1,2,3$
   	 in the multiple-exercise American put example under geometric Brownian motion,
    	with $K=100$, $T=1$, $r=0.05$, $\varsigma=0.30$ and $\delta=0.1$.
   	The figure illustrates the ordering of the boundaries and the feasibility deadlines.
    	Source: Ano~\cite{AnoPut}.}
  \label{fig:GBM-put-boundaries-m123}
\end{figure}

Figure~\ref{fig:GBM-put-boundaries-m123} shows the three boundaries for one parameter set, including their
	downward jumps immediately after the feasibility deadlines.

\subsection{Verification of the analytic assumptions and boundary regularity}
The Lamperti coordinate $z=\varsigma^{-1}\log x$ has constant drift
	$a=r/\varsigma-\varsigma/2$. 
Its discounted Gaussian kernel is
	\begin{align*}
 		K_\delta(z,y)=\frac{\e^{-r\delta}}{\sqrt{2\pi\delta}}
       		\exp\left[-\frac{(y-z-a\delta)^2}{2\delta}\right].
	\end{align*}
It has full discounted mass and all the fixed-lag kernel bounds in
	Assumption~\ref{ass:weak-kernel-new}; in particular the strict kernel
	bound holds with $\kappa_\delta=K_\delta$. 
On the lower reward interval $I_-=(0,K)$,
	\begin{align*}
 		A(z)=((r-\Lcal)g)(\xi(z))=rK,
	\end{align*}
	which is bounded, positive, nonincreasing and smooth. 
The kink at $K$ does not belong to this local smooth-reward interval. 
The short-opportunity bound is also explicit: positivity and Jensen's inequality give
	\begin{align*}
 		g(x)-\Ps_hg(x)\le K(1-\e^{-rh})\le rKh.
	\end{align*}
The companion weak delayed-value theorem~\cite{AnoPut} supplies the
	bounded weak sources and weak semigroup commutation away from deadlines;
	the corresponding source bounds can be chosen as
	$rK\sum_{i=0}^{k-1}\e^{-ri\delta}$.

The remaining finite-level inputs can be verified using the independent
        Black--Scholes argument in \cite[Theorems~5.18 and 5.20,
        Appendices~B.1--B.2]{AnoPut}. 
This is a model-specific result, not an application of the conditional general-diffusion 
        theorem being verified.
\begin{enumerate}[label=(\roman*)]
        \item \emph{Full boundary bands and monotone excess.}
		The inequalities $0<b^{[1]}\le b^{[k]}<K$, continuity of $b^{[1]}$,
		and upper semicontinuity of $b^{[k]}$ give, on each compact time interval,
		constants $0<\underline b<b^{[k]}(s)<\overline b<K$.
		The upper semicontinuity follows from continuity of the contact gap and
		strict positivity in continuation.
		Compactness makes the upper bound uniform. 
		Choose the entire interval $[t_-,t_2]$ before fixing the band.
		The lower-slope comparison on $(0,K)$ gives spatial monotonicity of
		$w_k$, so the full-band and monotone-gap hypotheses hold.
        \item \emph{Independent boundary and delayed-value regularity.}
		The cited Theorem~5.20 proves, for every finite level,
		\begin{align*}
			 b^{[k]}\in C^{0,1}_{\rm loc}((0,d_{k-1})),\qquad
 			\Psi_\delta^{[k]}\in C^{1,2}\quad\hbox{on open delayed strips},
		\end{align*}
			and propagates the time-Lipschitz delayed-source bounds. Its proof uses
			the constant-coefficient positive-level argument of its Theorem~5.18,
			rather than presupposing higher-level boundary regularity.
		Specifically, Appendix~B.1, Step~2 estimates the expectation of
			\emph{time-integrated} mollified curvature measures. 
		If the conditioning time is separated from the integration interval by $v_0>0$, 
			the Gaussian density bound gives an upper bound of the form
		\begin{align*}
 			h\left(\|q\|_\infty+
      			 \frac{\nu_{\rm tot}}{\varsigma\sqrt{2\pi v_0}}\right)\PP(A')
		\end{align*}
		in its log-price coordinate. 
		Uniform convergence of the mollified terminal functions then passes 
			the increment inequality to the limit.
		This does not require uniform integrability of the random terminal
			generators discussed in Example~\ref{ex:UI-new}.
        \item \emph{Localized time comparison.}
		The independently established local Lipschitz boundary satisfies
		Lemma~\ref{lem:sqrt-green}; hence the capped contact times vanish.
		The weak-source and delayed-source inputs now allow
			Corollary~\ref{cor:recursive-time-contact} to give $(w_k)_t\to0$ and
		Assumption~\ref{ass:local-time-comparison}. 
		There is no circularity:
			the boundary regularity used here comes from the separately proved 
			model-specific theorem, not from the present general level-set theorem.
		Together with the explicit checks above, this verifies all inputs of
		Theorem~\ref{thm:finite-regularity-new} in this Black--Scholes example.
\end{enumerate}

One can also make the boundary traces explicit. 
Write $G_k=g_\delta^{[k]}$, $b=b^{[k]}(t)$ and
	$S_k=rK+\Lambda_\delta^{[k-1]}$. 
The temporal contact just proved and spatial smooth fit (also \cite[Theorem~5.24]{AnoPut}) give, 
	locally on open strips,
	\begin{align*}
 		V_t^{[k]}(t,b+)&=(G_k)_t(t,b),\\
 		V_x^{[k]}(t,b+)&=(G_k)_x(t,b),\\
 		V_{xx}^{[k]}(t,b+)&=(G_k)_{xx}(t,b)+\frac{2S_k(t,b)}{\varsigma^2b^2}.
	\end{align*}
Here the limits are joint continuation-side limits. 
The last identity follows by solving the continuation PDE for $V_{xx}^{[k]}$ and using
	$(\partial_t+\Lcal-r)G_k=-S_k$. 
All quantities on its right are continuous locally along the boundary. 
On the stopping side the traces are the derivatives of $G_k$. 
Thus the second spatial derivative generally has a nonzero jump; 
	verification does not require equality of the two second-derivative traces.

Consequently smooth fit and the classical stripwise quasi-variational inequality 
	and free-boundary formulation hold in this
	example, consistently with \cite[Theorems~6.1--6.2]{AnoPut}. 
For the actual value--boundary pair, the other local checks in
	Theorem~\ref{thm:verification} are value matching, the deadline
	transmission, the displayed generator inequalities, local bounded
	variation of $b$, bounded value and spatial derivative
	($0\le V^{[k]}\le kK$, $|V_x^{[k]}|\le k$), and zero time occupation
	of the curve since $\varsigma b>0$. 
The preceding one-sided traces provide the local closure regularity on open substrips. 
Terminal deadline derivatives are neither used nor asserted. 
An arbitrary candidate pair must still satisfy the hypotheses of a verification
	theorem; in particular, the nondecreasing-candidate hypothesis in
	\cite[Theorem~6.3]{AnoPut} is not a conclusion that the true
	multiple-right boundary is time monotone. 
The present verification theorem uses local bounded variation instead.

Thus the Black--Scholes example realizes the probabilistic, geometric
	and finite-level analytic conclusions of the present theory, and the
	optimal sequence is precisely \eqref{eq:GBM-example-first}--\eqref{eq:GBM-example-sequence}.
This verification uses the cited independent Black--Scholes regularity
	proof; it does not make the general-diffusion hypotheses automatic.

\section{Discussion and concluding remarks}\label{sec:discussion}
The table lists the assumptions for each conclusion.

\begin{center}
\begin{tabular}{p{0.43\textwidth}p{0.47\textwidth}}
\toprule
Conclusion & Assumptions beyond Assumption~\ref{ass:basic} \\
\midrule
Recursive one-stop formulation; feasibility deadlines; stagewise degeneration & none \\
Spatial monotonicity, linear growth, Lipschitz and stripwise time regularity & 
	Assumption~\ref{ass:shape}; order preservation itself follows from one-dimensional pathwise uniqueness \\
Deadline-aligned Bermudan convergence; direct--recursive equivalence & 
	Assumption~\ref{ass:shape}; no single-crossing or PDE regularity \\
Marginal-right supermartingale; nesting of stopping sets & Assumption~\ref{ass:shape}; 
	no boundary geometry assumption \\
Convexity & Assumption~\ref{ass:convexity} in addition to Assumption~\ref{ass:shape} \\
One-sided stopping boundary & sign single crossing; sufficient routes include Theorem~\ref{prop:slope-SC}, Theorem~\ref{thm:berm-slope-transfer}, and the put-type corollaries \\
Optimal first-contact rule & Assumption~\ref{ass:shape}; the boundary-hitting representation 
	additionally requires threshold geometry \\
Smooth fit & local threshold geometry, $\sigma(b)\neq0$, the one-sided linear bound 
	\eqref{eq:local-boundary-no-down} (in particular local Lipschitz continuity), 
	and local $C^1$ obstacle regularity \\
Finite-level boundary and delayed-value regularity & 
	Theorem~\ref{thm:finite-regularity-new}: weak sources, quantitative kernel bounds, 
	full local bands, monotone excess, a regular one-right base, and localized time comparison \\
Classical QVI and verification & Assumptions~\ref{ass:R}, \ref{ass:classical-obstacle}, 
	plus the regularity stated in Theorem~\ref{thm:verification}; 
	the finite-level theorem supplies delayed and continuation regularity \\
Premium representation & stripwise classical regularity, smooth fit, locally BV boundary, 
	and boundary nondegeneracy; a transition density is needed only for the kernel form \\
\bottomrule
\end{tabular}
\end{center}

Two issues remain when extending the Black--Scholes example to other diffusions. 
First, the lower-slope estimate of Theorem~\ref{thm:berm-slope-transfer}
	must be compared with the payoff slope. For puts, discounted
	spatial contraction gives the correction monotonicity, and it remains to exclude
	contact at and above the strike.
Second, the fixed lag smooths the delayed value in space under the kernel
	hypotheses, while time regularity depends on the behavior near deadlines.
Example~\ref{ex:UI-new} shows why a first-moment bound alone is insufficient.
A useful next step is to identify conditions on the diffusion coefficients
	and reward that imply the localized time comparison in
	Section~\ref{sec:finite-regularity}.

\section*{Acknowledgments}
This work was supported by the Research Institute for Mathematical Sciences,
    	an International Joint Usage/Research Center located in Kyoto University.
During the preparation of this manuscript, the author used
        ChatGPT-6 (OpenAI) to assist with English-language editing 
        and supplementary checks of the exposition and mathematical consistency.
In particular, the proof strategy and detailed argument for
        the finite-right regularity induction in
        Section~\ref{sec:finite-regularity}
        were developed through iterative discussions between
        the author and ChatGPT-6.
The author independently reviewed and verified all mathematical
	arguments and assumes full responsibility for their correctness
	and for the final content of the manuscript.

\appendix
\numberwithin{equation}{section}
\section{Convergence of the aligned Bermudan scheme}\label{app:berm-convergence}
\begin{proof}[Proof of Theorem~\ref{thm:berm-convergence}]
We proceed by induction on $k$.  
The case $k=0$ is trivial, so assume that
	\begin{align}\label{eq:J-induction}
    		J_{k-1}(h)\longrightarrow0.
	\end{align}
The proof has three steps.

\emph{Step 1: compare the discrete and continuous stopping rewards at the grid nodes.}
If $n+N>M$, then both $\Psi_n^{[k-1],h}$ and $\Psi_\delta^{[k-1]}(t_n,\cdot)$
	are zero by \eqref{eq:feasibility-equivalence-grid}.  
If $n+N\le M$, then 
	\begin{align*}
		|\Psi_n^{[k-1],h}(x)-\Psi_\delta^{[k-1]}(t_n,x)| 
		&=\left|\Ps_\delta\!\left(V_{n+N}^{[k-1],h}-V^{[k-1]}(t_{n+N},\cdot)\right)(x)
			\right|\nonumber\\
		&\le J_{k-1}(h)\,\Ps_\delta\omega(x).
	\end{align*}
By \eqref{eq:weight-moment}, there is $C_0<\infty$, independent of $h,n,x$, such that
	\begin{align}\label{eq:semigroup-weight}
   		\Ps_u\omega(x)\le C_0\omega(x),\qquad 0\le u\le T.
	\end{align}
Hence
	\begin{align}\label{eq:obstacle-error}
    		|g_n^{[k],h}(x)-g_\delta^{[k]}(t_n,x)| \le C_0J_{k-1}(h)\omega(x)
	\end{align}
	for every $n$ and $x$.

By backward induction in $n$, the recursion \eqref{eq:berm-recursion} is exactly 
	the one-stop Bermudan dynamic program with grid reward $g_n^{[k],h}$.  
Let $\widehat V_n^{[k],h}(x)$ denote the analogous Bermudan value obtained 
	by restricting stopping to the grid $\{t_n,t_{n+1},\ldots,T\}$ 
	but using the \emph{continuous} stopping reward $g_\delta^{[k]}$ at those nodes.  
More explicitly,
	\begin{align}\label{eq:Vhat}
   		 \widehat V_n^{[k],h}(x):=\sup_{\tau\in\T^{n,h}}
      		\E_x\!\left[\e^{-r\tau}g_\delta^{[k]}(t_n+\tau,X_\tau)\right],
	\end{align}
	where $\T^{n,h}$ is the set of stopping times taking values in
	$\{0,h,\ldots,(M-n)h\}$ for the sampled filtration.  
For any such $\tau$, \eqref{eq:obstacle-error} gives
	\begin{align*}
		\E_x\!\left[\e^{-r\tau}|g_{n+\tau/h}^{[k],h}(X_\tau)
 			-g_\delta^{[k]}(t_n+\tau,X_\tau)|\right]
		\le C_0J_{k-1}(h)\E_x[\e^{-r\tau}\omega(X_\tau)].
	\end{align*}
Since $\tau\le T-t_n$ and $\omega(y)=1+|y|$,
	\begin{align*}
    		\E_x[\e^{-r\tau}\omega(X_\tau)]\le \E_x\!\left[1+\sup_{0\le u\le T}|X_u|\right]
    		\le C_1\omega(x)
	\end{align*}
	by \eqref{eq:weight-moment}.  
Hence the reward error is bounded by
	$C_0C_1J_{k-1}(h)\omega(x)$ uniformly over all grid-valued stopping times.
Taking the supremum over grid-valued stopping times in both problems yields
	\begin{align}\label{eq:V-Vhat}
   		 |V_n^{[k],h}(x)-\widehat V_n^{[k],h}(x)|\le C_2J_{k-1}(h)\omega(x),\qquad C_2:=C_0C_1.
	\end{align}

\emph{Step 2: compare the continuous problem with its grid restriction.}
Because every grid-valued stopping time is also admissible in continuous time,
	\begin{align}\label{eq:Vhat-lower}
    		\widehat V_n^{[k],h}(x)\le V^{[k]}(t_n,x).
	\end{align}
For the reverse comparison, fix $\varepsilon>0$ and choose 
	an $\varepsilon$-optimal stopping time $\tau$ for $V^{[k]}(t_n,x)$:
	\begin{align}\label{eq:eps-opt}
    		V^{[k]}(t_n,x) \le \E_x\!\left[\e^{-r\tau}g_\delta^{[k]}(t_n+\tau,X_\tau)
    			\right]+\varepsilon.
	\end{align}
Round $\tau$ upward to the next grid point,
	\begin{align*}
    		\tau_h:=h\left\lceil\frac{\tau}{h}\right\rceil.
	\end{align*}
Then $\tau_h\in\T^{n,h}$, because for every integer $j$,
	\begin{align*}
   		 \{\tau_h\le jh\}=\{\tau\le jh\}\in\F_{t_n+jh},
	\end{align*}
	and
	\begin{align*}
    		0\le\tau_h-\tau\le h.
	\end{align*}
The deadline alignment is used now.  
Because every feasibility deadline is itself a grid point, upward rounding cannot cross a deadline 
	into the next right-closed strip.  
If $t_n+\tau$ is a deadline, then $\tau_h=\tau$; if it lies strictly before a deadline 
	but within one mesh interval of it, $\tau_h$ equals that deadline, 
	which is the right endpoint of the same strip; and if it lies strictly to the right, 
	the next grid point remains on that side.  
Thus $t_n+\tau$ and $t_n+\tau_h$ always lie in the same right-closed deadline strip.  
Therefore Lemma~\ref{lem:berm-estimates} applies to the stopping reward at these two times.

Write $G_u:=g_\delta^{[k]}(u,\cdot)$.  
By the triangle inequality,
	\begin{align*}
		\left|\e^{-r\tau}G_{t_n+\tau}(X_\tau)-\e^{-r\tau_h}G_{t_n+\tau_h}(X_{\tau_h})
			\right|
		&\le|\e^{-r\tau}-\e^{-r\tau_h}|\,G_{t_n+\tau}(X_\tau)\\
		&\qquad+\e^{-r\tau_h}|G_{t_n+\tau}(X_\tau)-G_{t_n+\tau_h}(X_\tau)|\nonumber\\
		&\qquad+\e^{-r\tau_h}|G_{t_n+\tau_h}(X_\tau)-G_{t_n+\tau_h}(X_{\tau_h})|.\nonumber
	\end{align*}
The first term has expectation at most $C\omega(x)h$ by \eqref{eq:linear-growth-k}, 
	\eqref{eq:weight-moment}, and $|\e^{-ra}-\e^{-rb}|\le r|a-b|$.  
The second has expectation at most $C\omega(x)h^{1/2}$ by \eqref{eq:obstacle-time-holder-k} 
	and \eqref{eq:weight-moment}.  
For the third, \eqref{eq:space-lip-k}, the strong Markov property at $\tau$, 
	and \eqref{eq:stopping-increment} give
	\begin{align*}
    		\E_x[|X_{\tau_h}-X_\tau|]&\le C h^{1/2}\E_x[\omega(X_\tau)]
   		\le C\omega(x)h^{1/2}.
	\end{align*}
Consequently, after enlarging the constant and using $h\le h^{1/2}$ for $h\le1$,
	\begin{align}\label{eq:rounding-error}
    		\E_x\!\left[\left|\e^{-r\tau}g_\delta^{[k]}(t_n+\tau,X_\tau)
    			-\e^{-r\tau_h}g_\delta^{[k]}(t_n+\tau_h,X_{\tau_h})\right|\right]
    			\le C_k'\omega(x)h^{1/2},
	\end{align}
	where $C_k'$ is independent of $n,x,\tau$ and $h$.

Since $\tau_h$ is admissible for \eqref{eq:Vhat}, \eqref{eq:eps-opt} and \eqref{eq:rounding-error} give
	\begin{align*}
    		V^{[k]}(t_n,x)\le \widehat V_n^{[k],h}(x)+C_k'\omega(x)h^{1/2}+\varepsilon.
	\end{align*}
Letting $\varepsilon\downarrow0$ and combining with \eqref{eq:Vhat-lower},
	\begin{align}\label{eq:grid-restriction-error}
    		0\le V^{[k]}(t_n,x)-\widehat V_n^{[k],h}(x)\le C_k'\omega(x)h^{1/2}.
	\end{align}

\emph{Step 3: close the induction.}
From \eqref{eq:V-Vhat} and \eqref{eq:grid-restriction-error},
	\begin{align*}
    		J_k(h)\le C_2J_{k-1}(h)+C_k'h^{1/2}.
	\end{align*}
By the induction hypothesis \eqref{eq:J-induction}, the right-hand side tends to zero.  
Thus $J_k(h)\to0$, and induction on $k$ proves \eqref{eq:Jk-convergence} for every finite level.

The delayed-value convergence follows from the calculation in Step 1:
	\begin{align*}
    		\sup_{n,x}\frac{|\Psi_n^{[k-1],h}(x)-\Psi_\delta^{[k-1]}(t_n,x)|}{\omega(x)}
   		 \le C_0J_{k-1}(h)\longrightarrow0.
	\end{align*}
Finally,
	\begin{align*}
    		f_n^{[k],h}-f_\delta^{[k]}(t_n,\cdot)= \big(V_n^{[k],h}-V^{[k]}(t_n,\cdot)\big)-
    		\big(\Psi_n^{[k-1],h}-\Psi_\delta^{[k-1]}(t_n,\cdot)\big),
	\end{align*}
	so \eqref{eq:f-weighted-conv} follows by the triangle inequality.  
The initial-node and local-uniform statements are immediate.
\end{proof}

\section{Optimal first stopping time across deadlines}\label{app:optimal-hitting}
\begin{proof}[Proof of Theorem~\ref{thm:optimal-hitting}]
We give the proof in five steps.

\medskip
\noindent\emph{Step 1: reduction to the effective exercise level.}
Set
	\begin{align*}
    		k:=q_m(t)=\min\{m,q(t)\}.
	\end{align*}
If $k<m$, Theorem~\ref{prop:stagewise} and Lemma~\ref{lem:stagewise-obstacle} identify 
	both the value and the obstacle of the nominal $m$-right problem with those of the $k$-right 
	problem throughout the strip containing $t$ and, after each later deadline, 
	with the corresponding lower effective level.  
Thus it is enough to prove the theorem for a problem that starts with exactly $k$ effective rights.  
We proceed by induction on $k$.

For $k=1$, the reward process is continuous and Theorem~\ref{prop:snell} gives 
	the minimal optimal first-contact time.  Hence the theorem holds at level one.

Assume now that the theorem is true for every level $1,\ldots,k-1$ and every deterministic initial state.  
We prove it at level $k$.

\medskip
\noindent\emph{Step 2: start strictly before the next deadline.}
Suppose first that
	\begin{align*}
    		t<d_{k-1}=:d,\qquad \Lambda:=d-t>0.
	\end{align*}
Let $\eta$ be the stripwise contact time \eqref{eq:strip-contact-time}.  
Lemma~\ref{lem:strip-snell-flat} gives
	\begin{align}\label{eq:hitting-step2}
		V^{[k]}(t,x)=\E_{t,x}\!\left[\e^{-r\eta}g_\delta^{[k]}(t+\eta,X_{t+\eta})
			\1_{\{\eta<\Lambda\}}\right]
			+\E_{t,x}\!\left[\e^{-r\Lambda}V^{[k]}(d,X_d)\1_{\{\eta=\Lambda\}}\right].
	\end{align}
Thus all that remains is to identify the value on the event that the path reaches the deadline before contact.

\medskip
\noindent\emph{Step 3: split the deadline event into stop and continue branches.}
On $\{\eta=\Lambda\}$ put $Y:=X_d$.  Theorem~\ref{thm:deadline-transmission}, used with $j=k-1$, gives
	\begin{align}\label{eq:deadline-k-split}
    		V^{[k]}(d,Y)=\max\big\{g_\delta^{[k]}(d,Y),\,V^{[k-1]}(d,Y)\big\}.
	\end{align}
Define the two $\F_d$-measurable events
	\begin{align*}
    		A_{\mathrm{stop}}&:=\{\eta=\Lambda\}\cap\{V^{[k]}(d,Y)=g_\delta^{[k]}(d,Y)\},\\
    		A_{\mathrm{cont}}&:=\{\eta=\Lambda\}\cap\{V^{[k]}(d,Y)>g_\delta^{[k]}(d,Y)\}.
	\end{align*}
They partition $\{\eta=\Lambda\}$.  On $A_{\mathrm{stop}}$, the global contact set is reached exactly 
	at the deadline, so stopping at time $\Lambda$ realizes the value appearing in \eqref{eq:hitting-step2}.  
Notice that ties between the two branches of \eqref{eq:deadline-k-split} belong to $A_{\mathrm{stop}}$; 
	immediate stopping is then already optimal.

On $A_{\mathrm{cont}}$, the maximum in \eqref{eq:deadline-k-split} is attained by the continuation branch, 
	and hence
	\begin{align}\label{eq:deadline-lower-value}
    		V^{[k]}(d,Y)=V^{[k-1]}(d,Y).
	\end{align}
Moreover $Y\notin\Sset_d^{[k]}$.  
Theorem~\ref{thm:set-nesting} gives
	\begin{align*}
    		\Sset_d^{[k-1]}\subseteq\Sset_d^{[k]},
	\end{align*}
	so that, on $A_{\mathrm{cont}}$,
	\begin{align}\label{eq:not-lower-contact}
    		Y\notin\Sset_d^{[k-1]}.
	\end{align}
Thus the lower-level problem does not stop immediately on this branch.

\medskip
\noindent\emph{Step 4: restart on the continuation branch and identify the global first contact.}
Let
	\begin{align}\label{eq:lower-contact-after-deadline}
    		\theta:=\inf\big\{u\in[0,T-d]:V^{[k-1]}(d+u,X_{d+u})=g_\delta^{[k-1]}(d+u,X_{d+u})\big\}.
	\end{align}
By the induction hypothesis, for every deterministic state $y$ the corresponding 
	lower-level first-contact time is optimal.  
The value and obstacle are Borel functions and the first-contact time is a measurable functional 
	of the initial state and the post-$d$ Brownian increments.  
Conditioning on $\F_d$ therefore extends the deterministic-state induction identity 
	to the random state $Y=X_d$ (freezing argument, Remark~\ref{rem:restart}): 
	$\theta$ is an optimal first stopping time for the $(k-1)$-right problem started from $(d,Y)$, and
	\begin{align}\label{eq:induction-at-deadline}
    		V^{[k-1]}(d,Y)=\E\!\left[\e^{-r\theta}g_\delta^{[k-1]}(d+\theta,X_{d+\theta})
    			\,\middle|\,\F_d\right] \qquad\text{a.s.}
	\end{align}
On $A_{\mathrm{cont}}$, \eqref{eq:not-lower-contact} gives a strictly positive lower-level gap at $(d,Y)$.  
The time $d=d_{k-1}$ is not a feasibility deadline of the level-$(k-1)$ problem, 
	so the lower-level value and obstacle are jointly continuous in a right-neighborhood of $d$.  
Path continuity of $X$ therefore implies $\theta>0$ on $A_{\mathrm{cont}}$.  
For every strictly positive time immediately to the right of $d=d_{k-1}$, 
	Lemma~\ref{lem:stagewise-obstacle} and Theorem~\ref{prop:stagewise} give
	\begin{align}\label{eq:right-of-deadline-identification}
    		V^{[k]}(d+u,\cdot)=V^{[k-1]}(d+u,\cdot),\qquad
    		g_\delta^{[k]}(d+u,\cdot)=g_\delta^{[k-1]}(d+u,\cdot)
	\end{align}
	until the next deadline, after which the same statement applies recursively at the next lower level.  
Hence the lower-level contact time $\theta$ in \eqref{eq:lower-contact-after-deadline}, 
	including its own subsequent deadline transmissions supplied by the induction hypothesis, 
	is exactly the first global level-$k$ contact time after $d$ on $A_{\mathrm{cont}}$.

Applying the strong Markov property at the deterministic time $d$ 
	and using \eqref{eq:deadline-lower-value}--\eqref{eq:induction-at-deadline}, 
	we obtain on $A_{\mathrm{cont}}$
	\begin{align}\label{eq:continue-conditional}
		V^{[k]}(d,Y)&=\E\!\left[\e^{-r\theta}g_\delta^{[k]}(d+\theta,X_{d+\theta})\mid\F_d\right].
	\end{align}
Substituting \eqref{eq:continue-conditional} into the second term of \eqref{eq:hitting-step2}, 
	while using immediate value matching on $A_{\mathrm{stop}}$, and then applying the tower property gives
	\begin{align}
		V^{[k]}(t,x)&=\E_{t,x}\!\left[\e^{-r\widehat\tau}g_\delta^{[k]}(t+\widehat\tau,X_{t+\widehat\tau})
		\right],\label{eq:pasted-contact-value}
	\end{align}
	where the pasted time is
	\begin{align*}
		\widehat\tau:=
			\begin{cases}
				\eta,&\eta<\Lambda,\\
				\Lambda,&A_{\mathrm{stop}},\\
				\Lambda+\theta,&A_{\mathrm{cont}}.
			\end{cases}
	\end{align*}
The first two branches are stopping times.  
On the third branch, $A_{\mathrm{cont}}\in\F_d$ and $\Lambda+\theta$ is a stopping time 
	obtained by shifting the lower-level stopping time by the deterministic time $\Lambda$.  
The standard pasting lemma for stopping times therefore shows that $\widehat\tau$ is a stopping time.

By construction there is no level-$k$ contact before $\eta$; on $A_{\mathrm{stop}}$ 
	contact occurs at $d$; and on $A_{\mathrm{cont}}$ the identities 
	\eqref{eq:right-of-deadline-identification} show that no level-$k$ contact occurs 
	between $d$ and the lower-level first contact.  
Consequently
	\begin{align}\label{eq:pasted-equals-first-contact}
    		\widehat\tau=\tau_t^{[k]*}\qquad\text{a.s.}
	\end{align}
Equations \eqref{eq:pasted-contact-value} and \eqref{eq:pasted-equals-first-contact} 
	prove \eqref{eq:optimal-contact-value} when $t<d_{k-1}$.

\medskip
\noindent\emph{Step 5: starting at a deadline.}
Suppose now that $t=d_{k-1}$.  There is no positive-length level-$k$ strip before the deadline.  
The transmission identity reads
	\begin{align*}
    		V^{[k]}(t,x)=\max\big\{g_\delta^{[k]}(t,x),V^{[k-1]}(t,x)\big\}.
	\end{align*}
If equality holds with the stopping reward, then $\tau_t^{[k]*}=0$ and immediate stopping is optimal.  If
	\begin{align*}
    		V^{[k]}(t,x)>g_\delta^{[k]}(t,x),
	\end{align*}
	then $V^{[k]}(t,x)=V^{[k-1]}(t,x)$ and $x\notin\Sset_t^{[k]}$.  
By stopping-set nesting, $x\notin\Sset_t^{[k-1]}$ as well.  
The induction hypothesis therefore applies from the same calendar time $t$ with one fewer effective right, and Lemma~\ref{lem:stagewise-obstacle} identifies that lower-level first contact with the first future level-$k$ contact.  
This proves the theorem when the initial state lies exactly on a feasibility deadline.

The induction on $k$ is complete.  
Since there are only finitely many effective rights, the pasting procedure crosses at most finitely many deadlines.  
It follows at the same time that the globally defined first-contact time \eqref{eq:first-contact} is a stopping time.

Finally, under the threshold representation of Theorem~\ref{thm:threshold} 
	and Remark~\ref{rem:extended-boundary}, contact at every calendar time is equivalent to
	\begin{align*}
    		X_{t+u}\le b^{[m]}(t+u).
	\end{align*}
At a deadline the boundary is defined by the left-value contact set selected by the transmission condition; 
	immediately to its right, stagewise degeneration uses the lower-level boundary.  
Therefore \eqref{eq:first-contact} and \eqref{eq:boundary-hitting} are the same random time.  
Since the stopping-time property has already been proved by the stripwise construction, 
	no independent continuity assumption on the boundary is needed for this identification.
\end{proof}

\section{Verification on a deadline strip}\label{app:verification}
\begin{proof}[Proof of Theorem~\ref{thm:verification}]
The proof is divided into the four logical steps that are often compressed in verification arguments.

\emph{Step 0: localization, generalized It\^o formula, and the true martingale term.}
Fix $(t,x)\in[a,b)\times I$ and put $\Lambda=b-t$.  Let $K_N\Subset I$ increase to $I$, 
	let $\rho_N$ be as in \eqref{eq:rhoN}, and fix $0<\varepsilon<\Lambda$.  Set
	\begin{align*}
    		\Lambda_\varepsilon:=\Lambda-\varepsilon.
	\end{align*}
For a bounded stopping time $\theta\le \Lambda$, apply the local-time-space formula of Peskir \cite{Peskir2005}, 
	or the equivalent piecewise generalized It\^o formula, to
	\begin{align*}
    		\e^{-ru}v(t+u,X_{t+u})
	\end{align*}
	up to
	\begin{align*}
    		\theta_{N,\varepsilon}:=\theta\wedge\rho_N\wedge \Lambda_\varepsilon.
	\end{align*}
The candidate curve is continuous and locally of bounded variation, and condition (iii) gives 
	the two-sided $C^{1,2}$ closure regularity required by the local-time-space formula.  
Its local-time term is proportional to
	\begin{align*}
    		v_x(s,c(s)+)-v_x(s,c(s)-),
	\end{align*}
	which vanishes by \eqref{eq:ver-smooth}.  
The formula also distinguishes the two open sides of the curve in the ordinary drift.  
Condition (vii) shows that the set of times at which $X_{t+u}=c(t+u)$ has zero Lebesgue measure; hence the values assigned to the drift on the curve itself are irrelevant.  We therefore obtain
\begin{align}\label{eq:ver-ito-localized}
&\e^{-r\theta_{N,\varepsilon}}
 v(t+\theta_{N,\varepsilon},X_{t+\theta_{N,\varepsilon}})-v(t,x)\nonumber\\
&\quad=
\int_0^{\theta_{N,\varepsilon}}\e^{-ru}
(\partial_t+\Lcal-r)v(t+u,X_{t+u})\dd u
+M_{\theta_{N,\varepsilon}},
\end{align}
where $M$ is the stochastic integral in Lemma~\ref{lem:verification-martingale}.  
On the localized compact set it is square integrable; under \eqref{eq:ver-growth}, 
	Lemma~\ref{lem:verification-martingale} shows that $M$ is a true $L^2$ martingale on the whole finite strip.  
Hence
	\begin{align*}
    		\E_{t,x}[M_{\theta_{N,\varepsilon}}]=0.
	\end{align*}
By \eqref{eq:ver-generator}, the drift in \eqref{eq:ver-ito-localized} is zero on the candidate continuation side 
	and nonpositive on the candidate stopping side.  
By \eqref{eq:ver-zero-occupation-assumption}, no additional $\dd u$ contribution is carried by the curve itself.  
Taking expectations gives
\begin{align}\label{eq:ver-super-local}
    \E_{t,x}\!\left[\e^{-r\theta_{N,\varepsilon}}
    v(t+\theta_{N,\varepsilon},X_{t+\theta_{N,\varepsilon}})\right]\le v(t,x).
\end{align}
If $t=a$, condition (iii) gives closure regularity only on compact substrips of $(a,b)$.  
In that case the formula is applied from $a+\varepsilon'$ to $a+(\theta_{N,\varepsilon}\vee\varepsilon')$ with 
	$0<\varepsilon'<\Lambda_\varepsilon$, and $\varepsilon'\downarrow0$; continuity of $v$ on $[a,b]\times I$ and 
	the growth bound \eqref{eq:ver-growth} give \eqref{eq:ver-super-local} for $t=a$ as well.  
The same limit is used in Step~2.

We now remove the localization.  
Nonexplosion and path continuity give $\rho_N\uparrow \Lambda$ almost surely.  
By \eqref{eq:ver-growth} and the moment estimate \eqref{eq:moment}, choose $p>1$ large enough that
	\begin{align*}
		\sup_N\E_{t,x}\!\left[\left|v(t+\theta_{N,\varepsilon},X_{t+\theta_{N,\varepsilon}})\right|^p
		\right]<\infty.
	\end{align*}
Thus the terminal values are uniformly integrable.  
Letting $N\to\infty$ in \eqref{eq:ver-super-local}, and then letting $\varepsilon\downarrow0$ 
	using continuity of $v$, boundedness of the discount factor, 
	and the same uniform-integrability argument, yields for every $\theta\le \Lambda$,
\begin{align}\label{eq:candidate-supermartingale}
    \E_{t,x}\!\left[\e^{-r\theta}v(t+\theta,X_{t+\theta}) \right]\le v(t,x).
\end{align}
Thus the discounted candidate is a genuine supermartingale on the whole strip, not merely a localized one.

\emph{Step 1: $v\ge V^{[m]}$.}
Take an arbitrary $\nu\in\T^t_{[0,\Lambda]}$.  
Define the stripwise reward
	\begin{align*}
		R_\nu:=g_\delta^{[m]}(t+\nu,X_{t+\nu})\1_{\{\nu<\Lambda\}}
 		+\mathfrak T_b^{[m]}(X_b)\1_{\{\nu=\Lambda\}}.
	\end{align*}
By \eqref{eq:ver-obstacle} and \eqref{eq:ver-terminal},
	\begin{align*}
    		R_\nu\le v(t+\nu,X_{t+\nu}) \qquad\text{a.s.}
	\end{align*}
	where, on $\{\nu=\Lambda\}$, the right-hand side is $v(b,X_b)$.  
Therefore \eqref{eq:candidate-supermartingale} gives
	\begin{align*}
		\E_{t,x}[\e^{-r\nu}R_\nu]&\le\E_{t,x}\!\left[\e^{-r\nu}v(t+\nu,X_{t+\nu})\right]\\
		&\le v(t,x).
	\end{align*}
Taking the supremum over $\nu$ in the exact stripwise DPP \eqref{eq:verification-strip-dpp} yields
	\begin{align}\label{eq:V-le-v}
    		V^{[m]}(t,x)\le v(t,x).
	\end{align}

\emph{Step 2: $v\le V^{[m]}$.}
If $x\le c(t)$, then $\tau_c=0$ and \eqref{eq:ver-obstacle} gives
	\begin{align*}
    		v(t,x)=g_\delta^{[m]}(t,x)\le V^{[m]}(t,x),
	\end{align*}
	so assume $x>c(t)$.  
Because $X$ and $c$ are continuous, $\tau_c$ in \eqref{eq:candidate-hit} is a stopping time.  
Before $\tau_c$ the path remains in the candidate continuation region.  
Hence ordinary It\^o's formula may be applied there without crossing the curve, and the drift is identically zero.  
Applying the same localization as in Step 0 to
	\begin{align*}
    		\tau_c\wedge\rho_N\wedge \Lambda_\varepsilon
	\end{align*}
	and using Lemma~\ref{lem:verification-martingale} gives
	\begin{align*}
    		v(t,x)=\E_{t,x}\!\left[\e^{-r(\tau_c\wedge\rho_N\wedge \Lambda_\varepsilon)}
    		v(t+\tau_c\wedge\rho_N\wedge \Lambda_\varepsilon,
    		X_{t+\tau_c\wedge\rho_N\wedge \Lambda_\varepsilon})\right].
	\end{align*}
The uniform-integrability argument of Step 0 permits first $N\to\infty$ and then $\varepsilon\downarrow0$, 
	so
	\begin{align}\label{eq:candidate-martingale-hit}
    		v(t,x)=\E_{t,x}\!\left[\e^{-r\tau_c}v(t+\tau_c,X_{t+\tau_c})\right].
	\end{align}
On $\{\tau_c<\Lambda\}$, continuity of $X-c$ implies first contact with the closed candidate stopping region, 
	and \eqref{eq:ver-obstacle} gives
	\begin{align*}
    		v(t+\tau_c,X_{t+\tau_c})=g_\delta^{[m]}(t+\tau_c,X_{t+\tau_c}).
	\end{align*}
On $\{\tau_c=\Lambda\}$, the terminal condition gives
	\begin{align*}
    		v(b,X_b)=\mathfrak T_b^{[m]}(X_b).
	\end{align*}
Therefore the right-hand side of \eqref{eq:candidate-martingale-hit} is exactly the strip-DPP payoff 
	in \eqref{eq:verification-strip-dpp} produced by the admissible choice $\nu=\tau_c$.  
Since $V^{[m]}$ is the supremum over all such choices,
	\begin{align}\label{eq:v-le-V}
    		v(t,x)\le V^{[m]}(t,x).
	\end{align}
Combining \eqref{eq:V-le-v} and \eqref{eq:v-le-V} proves \eqref{eq:verification-equality}.  
The same argument shows that $\tau_c$, with optimal continuation 
	through $\mathfrak T_b^{[m]}$ on the endpoint event, attains the value.

\emph{Step 3: identification of the candidate boundary under strict continuation.}
Assume now that the true stopping set is the lower interval determined 
	by $b^{[m]}$ and that \eqref{eq:strict-candidate-continuation} holds.  
Since $v=V^{[m]}$ and $v=g_\delta^{[m]}$ for $x\le c(t)$, 
	every candidate stopping point is a true stopping point.  
Hence
	\begin{align}\label{eq:c-le-b}
    		c(t)\le b^{[m]}(t),\qquad a<t<b.
	\end{align}
Conversely, if $x>c(t)$, the strict candidate-continuation condition and $v=V^{[m]}$ give
	\begin{align*}
    		V^{[m]}(t,x)=v(t,x)>g_\delta^{[m]}(t,x),
	\end{align*}
	so $x$ belongs to the true continuation region.  
Therefore no point strictly above $c(t)$ can lie in the true stopping set, and hence
	\begin{align*}
    		b^{[m]}(t)\le c(t).
	\end{align*}
Together with \eqref{eq:c-le-b}, this proves \eqref{eq:c-equals-b}.
\end{proof}


\bigskip
\noindent Katsunori Ano\\
Department of Human-centered Data Science\\
Bunkyo Gakuin University\\
Tokyo, Japan\\
E-mail: \texttt{k-ano@bgu.ac.jp}

\end{document}